\pdfoutput=1
\documentclass[11pt,reqno]{amsart}
\usepackage[T1]{fontenc}
\usepackage{lmodern}
\usepackage{amsmath,amssymb,amsthm,mathtools}
\usepackage{mathrsfs}
\usepackage{booktabs,longtable,array}
\usepackage[margin=30mm]{geometry}
\usepackage[expansion=false]{microtype}
\usepackage[hidelinks]{hyperref}
\newtheorem{maintheorem}{Theorem}

\newtheorem{theorem}{Theorem}[section]
\newtheorem{lemma}[theorem]{Lemma}
\newtheorem{proposition}[theorem]{Proposition}
\newtheorem{corollary}[theorem]{Corollary}

\newtheorem*{rankpacking}{Packing estimate}
\newtheorem*{rankcount}{Corollary (separated centers)}
\newtheorem*{stratanull}{Corollary (nullity on each stratum)}
\theoremstyle{definition}
\newtheorem{definition}[theorem]{Definition}
\theoremstyle{remark}
\newtheorem{remark}[theorem]{Remark}
\DeclareMathOperator{\Ric}{Ric}
\DeclareMathOperator{\Hess}{Hess}
\DeclareMathOperator{\Vol}{Vol}
\DeclareMathOperator{\diam}{diam}
\DeclareMathOperator{\tr}{tr}
\DeclareMathOperator{\Tan}{Tan}

\DeclareMathOperator{\supp}{supp}
\DeclareMathOperator{\rank}{rank}
\DeclareMathOperator{\divg}{div}
\newcommand{\R}{\mathbb R}
\newcommand{\HH}{\mathcal H}
\newcommand{\dimH}{\dim_{\mathrm{H}}}
\newcommand{\dGH}{d_{\mathrm{GH}}}
\newcommand{\pGH}{\mathrm{pGH}}
\providecommand{\fint}{\mathchoice{\mathop{\textstyle\int}\!\!\!\!\!-}{\mathop{\textstyle\int}\!\!\!\!-}{\mathop{\scriptstyle\int}\!\!\!-}{\mathop{\scriptscriptstyle\int}\!\!-}}
\numberwithin{equation}{section}
\allowdisplaybreaks[2]
\title[Mixed tangent cone sets]{Maximal Hausdorff Dimension and\\
Critical Regularity of Mixed Tangent Cone Sets\\
in Noncollapsed Ricci Limit Spaces}

\author{Xin Hu}
\address{Xin Hu, School of Mathematical Sciences, Capital Normal University, 105 West Third Ring Road North, Haidian District, Beijing, 100048, China}
\email{huxinhn@foxmail.com}

\author{Zhelei Huang}
\address{Zhelei Huang, School of Mathematical Sciences, Capital Normal University, 105 West Third Ring Road North, Haidian District, Beijing, 100048, China}
\email{2260501005@cnu.edu.cn}

\author{Yutong Liu}
\address{Yutong Liu, School of Mathematical Sciences, Capital Normal University, 105 West Third Ring Road North, Haidian District, Beijing, 100048, China}
\email{2240502084@cnu.edu.cn}

\date{}
\subjclass[2020]{Primary 53C21, 53C23; Secondary 28A78, 28A80}

\keywords{Ricci curvature, tangent cones, quantitative stratification,
  Hausdorff measure, metric cones}
\hypersetup{
  pdftitle={Maximal Hausdorff Dimension and Critical Regularity of Mixed Tangent Cone Sets in Noncollapsed Ricci Limit Spaces},
  pdfauthor={Xin Hu, Zhelei Huang, Yutong Liu},
  pdfsubject={2020 Mathematics Subject Classification: 53C21, 53C23, 28A78, 28A80},
  pdfkeywords={Ricci curvature, tangent cones, quantitative stratification, Hausdorff measure, metric cones}
}
\begin{document}
\begin{abstract}
For every $n\ge4$ we construct a noncollapsed Gromov--Hausdorff limit
of smooth metrics with positive Ricci curvature on $S^n$. At each point
of a compact set of maximal Hausdorff dimension $n-2$, one tangent cone
splits $\R^{n-2}$ and another contains no line. This settles the
remaining cases $0\le k\le n-4$ of Naber's Conjecture~2.16 in the
negative. The authors previously settled the case $k=n-3$ for $n\ge3$.
In the three-dimensional construction, we show that the same continuous
one-parameter family of pairwise nonisometric tangent cones joins the
two models at every point of the mixed set.

The set where $\R^q$-splitting depends on the tangent cone is null
for $s$-Ahlfors regular measures with $s>q-1$ and meets countably
$q$-rectifiable sets in zero $\HH^q$-measure. We prove sharp dimension
bounds for prescribed upper frequencies of non-splitting scales and
further bounds for slow recovery. A packing estimate for disjoint
non-splitting balls of varying radii yields a universal vanishing criterion
for Hausdorff gauges at dimension $n-2$. For comparable last bad radii
in $(h/2,h]$ and a volume ratio gap at scale $h/10$, smooth examples
in $B_R$ show that the factor $(1+\log(R/h))^{-1}$ is optimal
without a rank restriction. Under a quantitative rank-$q$ constraint
with $1\le q<n-2$, the maximal cardinality is of order~$(R/h)^q$.
\end{abstract}
\maketitle
\setcounter{tocdepth}{1}
\tableofcontents
% ----- sections/sec1_intro -----
\section{Introduction and main results}\label{sec:intro}

Two tangent cones at the same point of a Ricci limit space can have
different Euclidean splitting ranks. We study the size of the set of
such points and the behavior of splitting at the intervening scales.

Fix an integer $n\ge3$ and $\Lambda\ge0$. Let $(X,d,x_0)$ be a
pointed Gromov--Hausdorff limit of complete
boundaryless Riemannian manifolds $(M_i^n,g_i,x_i)$ satisfying
\begin{equation}\label{intro:setting}
 \Ric_{g_i}\ge-\Lambda g_i,\qquad
 \Vol_{g_i}(B_1(x_i))\ge v>0.
\end{equation}
The constants $\Lambda$ and $v$ are independent of $i$. We use the
Hausdorff measure normalization for which $\HH^n$ is Riemannian volume.
We define $M_q$, $d_q$ and $d_q^{\mathrm{cone}}$ for all integers
$q\ge1$. Unless otherwise indicated, our results concern the range
\[
 p=n-2,\qquad 1\le q\le p,\qquad k=q-1.
\]
Thus $p$ is the dimension bound for the top singular stratum.

By the metric cone theorem of Cheeger and Colding \cite{CC96,CC97},
each tangent cone of $X$ is a metric cone. At a fixed point, volume
convergence \cite{CC97,Colding97} gives the same volume for the unit
ball in every tangent cone, so all the links have the same
$(n-1)$-dimensional Hausdorff measure. Define
\begin{align*}
 S^j(X)&=\{x\in X:\text{no tangent cone at $x$ splits $\R^{j+1}$}\},\\
 M_q(X)&=\{x\in X:\text{some tangent cone at $x$ splits $\R^q$ and
 some tangent cone at $x$ does not}\}.
\end{align*}
Cheeger and Colding proved that $\dimH S^j\le j$ and
$S^{n-1}=S^{n-2}$ \cite{CC97}. By volume rigidity, a point with one Euclidean
tangent cone has only Euclidean tangent cones \cite{CC97,Colding97}. In particular,
\begin{equation}\label{intro:endpoint}
 M_{n-1}=M_n=\varnothing.
\end{equation}
Cheeger, Jiang, and Naber \cite[Theorems~1.12 and~1.15]{CJN21}
proved that $S^j$ is countably $j$-rectifiable and that at
$\HH^j$-almost every point of $S^j$ every tangent cone splits
$\R^j$. On the top stratum $S^p$ the tangent cone is in fact
unique at $\HH^p$-almost every point. In particular,
\begin{equation}\label{intro:classical-bound}
 \dimH M_q\le p,\qquad \HH^p(M_q)=0.
\end{equation}
Indeed, since $S^{n-1}=S^p$, every point outside $S^p$ has only
Euclidean tangent cones, while outside an $\HH^p$-null subset of $S^p$
every tangent cone splits $\R^p$ and hence splits $\R^q$.
For a proof of the vanishing statement by packing at each rank,
see \eqref{pack:null} below.

At a singular point the tangent cone need not be unique. By varying
the metric on the link $S^3$, Cheeger and Colding
\cite[Example~8.41]{CC97} realized a one-parameter family of tangent
cones at a single point of a four-dimensional noncollapsed limit. Colding and Naber \cite[Theorem~1.3]{CN12} proved that along
the interior of a limit minimizing geodesic the unit balls in tangent
cones obtained from a common rescaling sequence vary H\"older
continuously. At a fixed point, changing the sequence can change even
the dimension of the maximal Euclidean factor. For each $n\ge3$,
Colding and Naber \cite[Theorem~1.2]{CN13} realized every splitting
rank $0,\ldots,n-2$ at a single point of an $n$-dimensional limit.

How large can the set of points with more than one tangent cone be?
Colding and Naber \cite[Conjecture~1.1]{CN13} proposed the upper bound
$n-3$ for its Hausdorff dimension. Naber
\cite[Conjectures~2.7 and~2.16]{Naber20} formulated a refinement
in terms of splitting. Outside $S^k$ at least one tangent cone
splits $\R^{k+1}$. Conjecture~2.16 asks whether, outside a set of
Hausdorff dimension at most $k$, \emph{every} tangent cone splits
$\R^{k+1}$. For $q=k+1$ the smallest possible exceptional set is
$S^{q-1}\sqcup M_q$. Since $\dimH S^{q-1}\le q-1$, this amounts to
$\dimH M_q\le q-1$ for $1\le q\le n-2$. The endpoint $k=n-2$
follows from \eqref{intro:endpoint} and the classical singular-set bound.

In \cite[Theorem~1.1 and Corollary~8.1]{HHL}, we
constructed a noncollapsed limit $X^3$ of metrics with positive
Ricci curvature on $S^3$ for which $E=M_1(X^3)$ is a compact Cantor set with
$\dimH E=1$ and $\HH^1(E)=0$. At every point of $E$, one tangent cone
is a cone over a round two-sphere of radius less than one, and another
is the product of a line and a flat two-dimensional cone. Taking the
product with a flat torus \cite[Corollary~9.1]{HHL} gives a set
$E\times\mathbb T^{n-3}$ of dimension $n-2$ on which the two ranks
are $n-3$ and $n-2$. These examples disprove Conjecture~2.16 for
$k=n-3$. Since cones of different ranks cannot be isometric, they
also disprove the proposed $n-3$ bound for nonuniqueness.

For $n\ge4$ the torus contributes a factor $\R^{n-3}$ to every
tangent cone, so $M_q=\varnothing$ for $q\le n-3$ in these products.
The product metrics also have zero Ricci curvature in the torus
directions. This leaves open whether the ranks zero and $n-2$ can
occur together on a set of dimension $n-2$ in a limit of metrics
with positive Ricci curvature on $S^n$.

For each $n\ge4$ we construct such a limit using hypersurface graphs.
A single compact set realizes the dimension bound in
\eqref{intro:classical-bound} for every $q$. We include the
three-dimensional case of \cite{HHL} in Theorem~\ref{theorem:A}
to state the result in all dimensions.

\begin{maintheorem}\label{theorem:A}
For every integer $n\ge3$ there are smooth metrics $g_N$ on $S^n$,
constants $D,v_*>0$, and a compact Gromov--Hausdorff limit $X^n$ such
that
\[
 \Ric_{g_N}>0,\quad \diam(S^n,g_N)\le D,\quad
 \inf_{N,y\in S^n}\Vol_{g_N}(B_1(y))\ge v_*.
\]
There exist $a\in(0,1)$ and a compact set $E\subset X$ satisfying
\[
 E\subset\bigcap_{q=1}^{p}M_q(X),\qquad
 \dimH E=\dimH M_q(X)=p\quad(1\le q\le p).
\]
For every $x\in E$, the set $\Tan(X,x)$ contains the two pointed cones
\begin{equation}\label{intro:two-cones}
 \R^p\times C(S^1_{2\pi a}),\qquad
 C\bigl(S^{n-1}(a^{1/(n-1)})\bigr).
\end{equation}
Here $S^1_{2\pi a}$ has circumference $2\pi a$, and $S^m(c)$ is the
round sphere of radius $c$. When $n=3$, the approximating metrics can
carry a semifree untwisted isometric circle action.
\end{maintheorem}

Together with \eqref{intro:classical-bound}, Theorem~\ref{theorem:A} gives
\[
 \max_X\dimH M_q(X)=p>q-1\qquad(1\le q\le p).
\]
This disproves Naber's Conjecture~2.16 for every $n\ge3$ and
$0\le k\le n-3$.

The two cones in \eqref{intro:two-cones} are both homeomorphic to
$\R^n$. In dimension four, Bru\`e, Pigati, and Semola
\cite[Theorem~1.1]{BPS26} proved that all tangent cones at a fixed
point of a noncollapsed Ricci limit have homeomorphic links. Here
the two links are homeomorphic to $S^3$, although the splitting
ranks are two and zero.

In dimension three we study the scales between the two sequences
of radii in \cite[Proposition~6.1]{HHL}.
Proposition~\ref{three:intermediate-cones} gives a continuous family
of tangent cones $C(Z_B)$ joining the two cones in \eqref{intro:two-cones}.
For each $B\in[a,1]$, a single sequence of radii yields $C(Z_B)$
simultaneously at every point of $E$. The links have constant area
$4\pi a$ and strictly decreasing diameter $\pi\sqrt{a/B}$, so the cones
are pairwise nonisometric.
Varying the spacing and the lengths of the necks and collars also
gives control of Hausdorff gauges and the frequency of bad scales.

\begin{remark}\label{intro:positive-ricci}
For $n\ge4$, Lemma~\ref{high:positive-approximation} gives approximations
with strictly positive Ricci curvature and the same noncollapsed limit.
For $n=3$, the Ricci flow argument in Remark~\ref{three:positive-ricci}
does so while preserving the circle action.
\end{remark}

The preceding examples also raise a question about scales.
Cheeger and Naber \cite{ChN13} introduced quantitative stratification.
In the notation of \cite[Definition~1.5]{CJN21}, the local quantitative stratum
$S^j_{\varepsilon,r}$ consists of points $x$ for which, at every
scale $r\le s<1$, the ball $B_s(x)$ has Gromov--Hausdorff distance
at least $\varepsilon s$ from every radius-$s$ ball centered at
the vertex of a cone splitting $\R^{j+1}$. Cheeger, Jiang, and Naber
\cite[Theorem~1.7]{CJN21} proved the sharp local volume bound
$Cr^{n-j}$ for its $r$-neighborhood. At a point of $M_q$, the
pointed rescalings converge along one sequence of scales to a cone
splitting $\R^q$ and along another to a cone without this splitting.
How frequently can approximate splitting fail, and how long can it
take to recover?

In the three-dimensional example of \cite[Proposition~7.1]{HHL},
$E$ has zero measure for every gauge $r(1+\log(1/r))^A$, $A\ge0$.
Which improvements on $\HH^p(M_q)=0$ hold for all spaces satisfying
\eqref{intro:setting}?
Theorem~\ref{theorem:B} bounds the sum of the $p$th powers of the radii
of disjoint balls on which $\R^p$-splitting fails quantitatively.
This leads to a vanishing criterion for Hausdorff gauges.
Theorem~\ref{theorem:C} bounds the dimension of the sets where splitting
fails frequently or recovers slowly and gives vanishing results for
Ahlfors regular measures and rectifiable sets.

To quantify splitting, let $d_q(x,r)$ be the pointed
Gromov--Hausdorff distance from $(\overline B_r(x),r^{-1}d,x)$ to the
closed unit ball in $\R^q\times W$, taking the infimum over proper pointed
length spaces $(W,w)$. Restricting $(W,w)$ to $(C(Y),o)$ with
$o$ the cone vertex gives $d_q^{\mathrm{cone}}(x,r)$. Put
\[
 \mathcal V_r(x)=\frac{\HH^n(B_r(x))}{V_{-\Lambda/(n-1)}^n(r)},
 \qquad \Theta(x)=\lim_{r\downarrow0}\mathcal V_r(x),
\]
where the denominator is the model-space ball volume.
At an observation radius $R$ we use the scale-invariant local bound
\begin{equation}\label{intro:scale-volume}
 \HH^n(B_R(z))\ge v_* R^n
\end{equation}
at every selected center $z$. On a bounded part of a fixed space
satisfying \eqref{intro:setting} this holds with a common $v_*>0$
at sufficiently small radii by volume comparison. In statements
uniform over spaces and radii we impose it at the indicated scale.

A Hausdorff gauge near zero is a nondecreasing $g\colon[0,r_0]\to[0,\infty)$
with $g(0)=\lim_{r\downarrow0}g(r)=0$ and $g(r)>0$ for $r>0$.
Extend $g$ constantly beyond $r_0$. Using countable covers and no
normalization factor, set
\[
 \HH^g_\delta(A)=\inf\Bigl\{\sum_i g(\diam U_i):
 A\subseteq\bigcup_i U_i,\ \diam U_i\le\delta\Bigr\},
 \qquad \HH^g(A)=\lim_{\delta\downarrow0}\HH^g_\delta(A).
\]

\begin{maintheorem}\label{theorem:B}
Let $q=p=n-2$. Fix a local noncollapsing bound $v_*>0$ and
$\sigma,\delta>0$. There exist $c_*,c_0,C>0$, depending only on
$n,v_*,\sigma,\delta$, with the following property. Suppose
$G\subset B_R(y)$, \eqref{intro:scale-volume} holds on $G$, and,
for every $z\in G$,
\[
 \Theta(z)\le1-\sigma,\qquad
 \Theta(z)-\mathcal V_{16R}(z)\le\nu,
 \qquad \nu+\Lambda R^2\le c_*.
\]
Every nonempty finite disjoint family $\{B_{h_z}(z):z\in F\}$, $F\subset G$,
with $d_q(z,h_z)\ge\delta$ and $h_+=\max_{z\in F}h_z\le c_0R$, satisfies
\begin{equation}\label{intro:heterogeneous}
 \sum_{z\in F}h_z^q\le\frac{CR^q}{1+\log(R/h_+)}.
\end{equation}
Consequently, if $\Phi\ge1$ is eventually nondecreasing and
$g(r)=r^q\Phi(\log(1/r))$ is a Hausdorff gauge near zero, then
\begin{equation}\label{intro:gauge-zero}
 \int_1^\infty\frac{\Phi(u)}{u^2}\,du<\infty
 \quad\Longrightarrow\quad \HH^g(M_q(X))=0.
\end{equation}
\end{maintheorem}

\begin{remark}\label{intro:budget-remark}
For $q=n-2$, let $E_q^{\mathrm{prod}}=E_{\rm row}\times\mathbb T^{q-1}$, where
$E_{\rm row}$ is the three-dimensional address set of
Section~\ref{sec:three}. Suppose $\mathcal L\ge1$ is eventually
nondecreasing and doubling and that
\[
 g_{\mathcal L}(r)=r^q\exp(x^2\mathcal L(x)),\qquad
 x=\log\log(1/r),
\]
is a continuous Hausdorff gauge. Impose the parameter constraints
\eqref{three:budget}. In particular, $T_i=C_0(J_i+J_i^2)/b_i$,
and the slope losses and matching errors are summable.
By Proposition~\ref{three:gauge-budget} and the ensuing product
argument, there exist admissible parameters with
$\HH^{g_{\mathcal L}}(E_q^{\mathrm{prod}})>0$ if and only if
\begin{equation}\label{intro:construction-gauge}
 \int^\infty\frac{dx}{x\mathcal L(x)}<\infty.
\end{equation}
\end{remark}

Corollary~\ref{reg:all-rank-gauge} extends the universal criterion
\eqref{intro:gauge-zero} to every $M_q(X)$, $1\le q\le p$, with the
same exponent $p$ in the gauge. For example, all these sets have zero
$g$-measure for
\[
 g(r)=r^p\frac{\log(1/r)}{(1+\log\log(1/r))^{1+\eta}},\qquad\eta>0.
\]

To measure the frequency of failure at a point, call the dyadic
shell $j$ $(q,b)$-bad at $x$ if
$d_q(x,s)\ge b$ for some $s\in[2^{-j-1},2^{-j}]$. Write
\[
 \mathcal B_{q,b}(\theta)=\left\{x:
 \limsup_{J\to\infty}\frac{\#\{1\le j\le J:
        j\text{ is $(q,b)$-bad at }x\}}{J}\ge\theta\right\}.
\]
Let $\ell(x)$ denote the largest Euclidean splitting rank of a
tangent cone at $x$. To define slow recovery, fix $\delta>0$ and
any $K\ge1$, then choose $0<\kappa<\delta/(4K)$.
Restrict attention to points $x\in M_q$ with
$\limsup_{r\downarrow0}d_q(x,r)\ge2\delta$. Call a starting scale
$S>0$ admissible if $d_q(x,S)<K\kappa$. For each such scale set
\[
 H_x(S)=\sup\{0<t<S:d_q(x,t)\ge\delta\},\quad
 G_x(S)=\sup\{0<t\le H_x(S):d_q(x,t)<\kappa\}.
\]
The upper limit ensures that the first set is nonempty. A tangent
cone splitting $\R^q$ gives $\liminf_{r\downarrow0}d_q(x,r)=0$,
so the second set is nonempty as well. By continuity in the radius,
$0<G_x(S)<H_x(S)<S$, with errors $\kappa$ at $G_x(S)$ and $\delta$
at $H_x(S)$. Let $E_\lambda$ consist of the points in this subset
for which there are
$C_x<\infty$ and $r_x>0$ such that every admissible scale $S<r_x$ satisfies
\[
 \frac{G_x(S)}{H_x(S)}\le
 C_x\left(\frac{H_x(S)}S\right)^\lambda.
\]

\begin{maintheorem}\label{theorem:C}
For integers $1\le q\le p$ and $0\le\ell\le p$, $b>0$ and $0<\theta\le1$,
\begin{align}
 \dimH(\mathcal B_{q,b}(\theta)\cap\{\ell(x)=\ell\})
 &\le(1-\theta)\ell+\theta\min\{\ell,q-1\},\label{intro:frequency-rank}\\
 \dimH\mathcal B_{q,b}(\theta)
 &\le p-\theta(p-q+1).\label{intro:frequency-global}
\end{align}
For each $(n,q)$ there is a fixed $b_*>0$ for which equality in
\eqref{intro:frequency-global} is attainable for every
$\theta\in(0,1]$. For the stopping scales just defined, every
$\lambda>0$ and $q\le\ell\le p$ satisfy
\begin{equation}\label{intro:slow}
 \dimH(E_\lambda\cap\{\ell(x)=\ell\})
 \le q-1+\frac{\ell-q+1}{1+\lambda},\qquad
 \dimH\bigcap_{m=1}^\infty E_m\le q-1.
\end{equation}
Every locally $s$-Ahlfors regular Borel measure $\sigma$ on $X$ with
$s>q-1$ satisfies $\sigma(M_q)=0$. Every countably $q$-rectifiable
set $T\subset X$ satisfies $\HH^q(M_q\cap T)=0$.
\end{maintheorem}

For comparable last bad radii, Corollary~\ref{reg:equal-capacity}
gives the logarithmic gain in \eqref{intro:heterogeneous} under a
volume ratio gap at a positive scale. Theorem~\ref{theorem:D} shows
that this positive-scale bound has optimal order. At every center of
the smooth examples below, $\Theta(z)=1$. Thus these examples do not
establish sharpness under the density hypothesis
$\Theta(z)\le1-\sigma$ of Theorem~\ref{theorem:B}.
Fix $0<h\le R$. At each center we require \eqref{intro:scale-volume}
and the two bounds
\begin{equation}\label{intro:finite-density}
 \mathcal V_{h/10}(z)\le1-\sigma,\qquad
 \mathcal V_{h/10}(z)-\mathcal V_{16R}(z)\le\nu_0.
\end{equation}
The centers lie in an ambient ball $B_R(y)$ satisfying
$d_q(y,2R)\le\eta$. Each center has a last bad radius
$r_z\in(h/2,h]$ up to scale $R$, meaning
\[
 d_q(z,r_z)\ge\delta_0,\qquad
 d_q(z,s)<\delta_0\quad(r_z<s\le R).
\]
We require the open balls $B_{r_z}(z)$ to be pairwise disjoint.
For fixed geometric thresholds and $\mathsf H$, let
$S^{\mathrm{all}}_{n,q}(\mathsf H)$ be the supremum of the cardinalities
of such families over all admissible spaces satisfying
\eqref{intro:setting}, ambient balls, and scales $0<h\le R$ with
$R/h=\mathsf H$. The space, metric and choice of curvature bound
$\Lambda$ may vary with $\mathsf H$, subject to the bounds below.
In the quantitative rank-$q$ class we also fix
$\eta_{\mathrm{rank}}>0$ and require at each center
\[
 d_{q+1}^{\mathrm{cone}}(z,s)\ge\eta_{\mathrm{rank}}
 \qquad\text{for every }s\in[h/10,16R].
\]
Write $S^{\rank=q}_{n,q}$ for the corresponding supremum.

The distinction affects even the power of $\mathsf H$. Since
$d_q\le d_p$, every $q$-bad ball is also $p$-bad, and without a
rank restriction such balls can occur along a $p$-dimensional grid.
The uniform gap from $(q+1)$-symmetric cones confines the centers
to a quantitative $q$-stratum.

\begin{maintheorem}\label{theorem:D}
For each $n\ge3$ one can fix positive thresholds $v_*,\sigma,\delta_0$
and, for the classes with $q<p$, $\eta_{\rm rank}$, simultaneously
for $1\le q\le p$. Take $c_*$ from
Corollary~\ref{reg:equal-capacity} with rank $p$ and threshold
$\delta_0$. For any sufficiently small fixed $\eta,\nu_0>0$,
restrict the suprema to configurations with $\nu_0+\Lambda R^2\le c_*$.
There are constants $c,C,\mathsf H_0>0$ depending only on the
dimension and these fixed thresholds such that
\begin{align*}
 S^{\mathrm{all}}_{n,p}(\mathsf H)&\asymp
       \frac{\mathsf H^p}{1+\log\mathsf H},\\
 S^{\rank=q}_{n,q}(\mathsf H)&\asymp\mathsf H^q
       &&(1\le q<p),\\
 S^{\mathrm{all}}_{n,q}(\mathsf H)&\asymp
       \frac{\mathsf H^p}{1+\log\mathsf H}
       &&(1\le q<p),
\end{align*}
for all $\mathsf H\ge\mathsf H_0$. The lower bounds can be realized in
closed smooth manifolds with nonnegative Ricci curvature. Both $c$
and $\mathsf H_0$ may depend on $\eta$ and $\nu_0$.
\end{maintheorem}

\begin{table}[ht]
\centering\small
\begin{tabular}{@{}>{\raggedright\arraybackslash}p{.49\textwidth}>{\raggedright\arraybackslash}p{.45\textwidth}@{}}
\toprule
Quantity & Bound or extremal value\\
\midrule
Maximal dimension of $\bigcap_{q=1}^p M_q$ & $p$\\
Top-dimensional Hausdorff measure & $\HH^p(M_q)=0$\\
Dimension of $\mathcal B_{q,b}(\theta)$ & $\le p-\theta(p-q+1)$\\
Dimension of $E_\lambda$ at rank $\ell$ & $\le q-1+(\ell-q+1)/(1+\lambda)$\\
\addlinespace[.25em]
Universal gauge under the hypotheses of
 Proposition~\ref{reg:gauge-zero} & $r^p\Phi(\log(1/r))$,\newline
 $\int_1^\infty\Phi(u)u^{-2}\,du<\infty$\\
\addlinespace[.25em]
Unrestricted packing number, $1\le q\le p$ &
 $\asymp\mathsf H^p/(1+\log\mathsf H)$\\
Packing number at quantitative rank $q<p$ & $\asymp\mathsf H^q$\\
\bottomrule
\end{tabular}
\caption{Dimension, measure and single-scale packing bounds for $p=n-2$.
The last two rows use \eqref{intro:finite-density}.}
\end{table}

We outline the proofs. All tangent cones at a point have the same volume density, equal to
$a$ in \eqref{intro:two-cones}. Our constructions alternate between
models of different splitting ranks while keeping the successive
volume drops summable. The upper bounds use this same constraint to
control packings of bad balls over many scales.

The forward neck of \cite[Lemma~2.1]{HHL} has the same profile in
every cell of a given generation. In Section~\ref{sec:three} we
choose a radius at which this profile approaches a prescribed limit.
Its variation on each bounded logarithmic interval tends to zero,
so the same radii give the tangent cone in
Proposition~\ref{three:intermediate-cones} at every address.
The spacing of the cells determines the intervals of approximate
splitting, while the neck lengths determine the gaps between them.

To place the children on a $p$-dimensional grid without forcing a common
Euclidean factor, Section~\ref{high:section} uses the graph
\[
 \mathfrak h(z,w)=c_*\sqrt{|w|^2+\varepsilon^2\beta(z)^2},
 \qquad (z,w)\in\R^p\times\R^2.
\]
Near each grid point $z_\alpha$, the choice $\beta(z)=|z-z_\alpha|$
makes the graph a convex cone. The positive tangential Hessian of
$|z-z_\alpha|$ contributes to its second fundamental form. Between
cells, a conformal potential depending on graph height absorbs the
negative Ricci error. Transporting the links to a common volume form
and controlling the mixed Codazzi terms give estimates independent of
the number of cells. Lengthening the round collars in the recursive
examples produces the long intervals of bad scales needed for equality
in \eqref{intro:frequency-global}.

In Section~\ref{reg:section}, centers with nearly constant volume ratios
on a common range of scales become vertices of a single cone in the
blow-up limit. A $q$-bad scale forces its Euclidean spine to have
dimension at most $q-1$, limiting the branching in Theorem~\ref{theorem:C}.
For Theorem~\ref{theorem:B}, on clusters spanning $p$ independent
directions we take differences of Poisson potentials to obtain harmonic
splitting functions on a common ball. Near each bad ball, the Gram
matrix of their gradients must deviate from its mean by a definite
amount. The convolution of two first-order potential kernels is
controlled by the critical Riesz kernel $d^{-(n-2)}$. Writing
$W=\sum_z h_z^p$, we use the volume drops to bound the total energy
of the tree of clusters by $CW$. Each level at which all balls are
still active contributes at least $cW^2/R^p$. There are at least
$c(1+\log(R/h_+))$ such levels, giving \eqref{intro:heterogeneous}.

For the unrestricted lower bound in Theorem~\ref{theorem:D}, we
use the anisotropic metric
\[
 g_u=e^{-2u}|dz|^2+e^{(p-2)u}g_\Sigma.
\]
Here the underlying manifold is $\R^p\times\Sigma$, where $\Sigma$
is a surface. In the horizontal part of the Ricci tensor, both the
$u_{ij}$ terms and the scalar
$|\nabla_z u|^2\delta_{ij}$ terms cancel (Lemma~\ref{cap:ricci-identity}).
This allows us to construct a correction decaying like $r^{-p}$ around
each isolated cell. When we assemble the array in Section~\ref{cap:section},
the common correction contributes a term of order
$\mathsf L^{-p}\log\mathsf H$. A spacing
$\mathsf L\asymp(1+\log\mathsf H)^{1/p}$ keeps this term small and
gives a family of disjoint balls of cardinality comparable to
$\mathsf H^p/(1+\log\mathsf H)$.
Under the rank-$q$ constraint with $q<p$, the transverse sphere has
dimension $d=n-q-1\ge2$. The integral $\int_1^\infty t^{-d}\,dt$
converges, so a periodic array with fixed spacing yields a family of
disjoint balls of cardinality comparable to $\mathsf H^q$.

We use $\mathcal P$ for rotational link profiles, $N_i$ for the
number of tree cylinders, $\mathfrak h$ for graph height,
$\mathsf H$ for a scale ratio, $\mathsf L$ for array spacing, and
$\mathcal L$ for the doubling function in a gauge. The notation
$A\asymp B$ means $cB\le A\le CB$ with constants depending only on the
parameters specified in each statement. We first fix the dimension,
the noncollapsing bound, the density gap, and the non-splitting
threshold. We then choose the defect threshold and the radii of
the balls on which we measure the splitting error. In the recursive constructions,
the constants in the local insertion estimates are independent of
the generation.

% ----- end of sections/sec1_intro -----
% ----- sections/sec2_preliminaries -----
\section{Preliminaries and quantitative scale comparison}\label{prelim:section}

Balls carry the ambient distance and their indicated center. We use
open balls for packings and closed balls for metric comparisons.
At a working scale $s$ we use $s^{-1}d$ and $s^{-n}\HH^n$.
The noncollapsing condition at $z$ on this scale is
$\HH^n(B_s(z))\ge v_*s^n$ in the original metric. If
$\Lambda s^2\le1$, Bishop--Gromov comparison gives
$\HH^n(B_t(y))\ge c(n,A)v_*t^n$ for $y\in B_{As}(z)$ and
$0<t\le As$, for any fixed $A\ge1$. Indeed, $B_s(z)$ lies in
$B_{(A+1)s}(y)$. On a fixed bounded region of $X$,
\eqref{intro:setting} gives such a uniform bound for all sufficiently
small $s$. When the working scale can vary without an absolute upper
bound, we explicitly impose the noncollapsing condition at that scale.

The normalized volume ratio is
\[
 \mathcal V_r(x)=\frac{\HH^n(B_r(x))}{V_{-\Lambda/(n-1)}^n(r)},
 \qquad \Theta(x)=\lim_{r\downarrow0}\mathcal V_r(x),
\]
where $V_{-\Lambda/(n-1)}^n(r)$ is the volume of the radius-$r$ ball in
the simply connected space form with sectional curvature
$-\Lambda/(n-1)$. Thus $\mathcal V_r$ is nonincreasing in $r$.
For a noncollapsed limit, even when it is singular, the volume
of a ball converges to the normalized Hausdorff measure of the
limit ball by \cite[Theorem~5.9]{CC97}. We use this fact also for
sequences of noncollapsed limits by diagonal approximation with
smooth manifolds. We also use the segment inequality, almost
splitting and volume-cone rigidity \cite{CC96,DPG16}.

For a proper pointed length space $(W,w)$, let $\mathscr P_q(W,w)$ be the
closed unit ball centered at $(0,w)$ in $\R^q\times W$.
Set
\begin{align}
 d_q(x,r)&=\inf_{(W,w)}d_{\pGH}
 \bigl((\overline B_r(x),r^{-1}d,x),\mathscr P_q(W,w)\bigr),
 \label{prelim:product-distance}\\
 d_q^{\mathrm{cone}}(x,r)&=\inf_{C(Y)} d_{\pGH}
 \bigl((\overline B_r(x),r^{-1}d,x),\mathscr P_q(C(Y),o)\bigr),
 \label{prelim:cone-distance}
\end{align}
where the transverse factors in \eqref{prelim:cone-distance} are
proper length cones with vertex $o$, including the one-point cone.
In particular, $d_q\le d_q^{\mathrm{cone}}$. Restricting a pointed
approximation to a strictly interior ball and changing the center there
gives a product approximation with an error multiplied by a constant
depending on the ratio of radii. The transverse base point may change.
Indeed, restrict a correspondence containing the new pair of
centers to pairs with at least one entry in the new ball. Move
any exterior entry radially inward by at most the distortion. This
increases the distortion by at most twice its original value, provided
both new balls lie in the comparison domains. The same argument for
nearby radii and centers shows that $d_q(x,r)$ is continuous for $r>0$.

The classical stratum $S^j$ consists of points at which no tangent cone
splits $\R^{j+1}$. If $\ell(x)$ is the largest splitting rank of
a tangent cone, then $\{\ell(x)=\ell\}\subset S^\ell$.
For $0\le j\le p$ we derive the sharp neighborhood bound of
\cite[Theorem~1.7]{CJN21}, in the pointed convention
\eqref{prelim:cone-distance}, from the following packing estimate.
Its proof is given in Appendix~\ref{app:packing}.

\begin{rankpacking}
Suppose $0\le\Lambda\le K_0$ and $\HH^n(B_1(o))\ge v_0>0$.
For $\gamma>0$ there are $0<\kappa_j<1$ and $C<\infty$ depending
only on $n,j,v_0,K_0,\gamma$ such that, for any finite disjoint
family of open balls $B_{t_i}(x_i)$ with $x_i\in B_{2/3}(o)$ and
$0<t_i\le 1/4$,
\begin{equation*}\tag{$U_j$}\label{pack:U}
 d_{j+1}^{\mathrm{cone}}(x_i,s)\ge\gamma
 \quad(\kappa_j t_i\le s\le 1,\ \text{all }i)
 \quad\Longrightarrow\quad \sum_i t_i^j\le C .
\end{equation*}
For $j=0$ the sum counts the balls. In units of $R$, the hypotheses
are $\Lambda R^2\le K_0$ and $\HH^n(B_R(o))\ge v_0R^n$,
the centers lie in $B_{2R/3}(o)$, the radii are at most $R/4$,
and the gap holds on $[\kappa_j t_i,R]$. The bound is then $CR^j$.
\end{rankpacking}

\begin{rankcount}
Let $0<l\le u$, $\Lambda u^2\le K_0$ and $\HH^n(B_u(o))\ge v_*u^n$.
If $Z\subset B_u(o)$ is $l$-separated, then
\begin{equation*}\tag{P}\label{pack:count}
 d_{j+1}^{\mathrm{cone}}(z,s)\ge\eta
 \quad(z\in Z,\ l\le s\le u)
 \quad\Longrightarrow\quad \#Z\le C(u/l)^j,
\end{equation*}
where $C=C(n,j,v_*,K_0,\eta)$ and $\eta>0$.
\end{rankcount}
\begin{proof}
Use $u$ as the unit of length and write $r=l/u$. Cover $B_1(o)$ by boundedly many balls
$B_{1/2}(a)$ with $a\in B_1(o)$, keeping the same unit of length.
Since $B_1(o)\subset B_2(a)$, volume comparison gives
$\HH^n(B_1(a))\ge c(n,K_0)v_*$. Use \eqref{pack:U} at $a$ with
this lower bound and $\gamma=\eta$.

Set $T=r/\kappa_j$. If $T>1/4$, then $r>\kappa_j/4$ and
doubling bounds the cardinality. Otherwise, in each group take
a maximal $2T$-separated subfamily. Its $T$-balls are disjoint.
The lower end of the required interval is $\kappa_j T=r$,
so the subfamily has at most $CT^{-j}$ members. Its $2T$-balls
cover the group and each contains at most $C(n,K_0,\kappa_j)$
original points by doubling.
\end{proof}

In particular, for $0\le\Lambda\le K_0$, $\HH^n(B_1(o))\ge v_*$ and
$0<r\le1$, let $\mathcal S^j_{\eta,r}$ consist of those $x\in B_1(o)$
with $d_{j+1}^{\mathrm{cone}}(x,t)\ge\eta$ for every $t\in[r,1]$.
Then
\begin{equation}\label{prelim:cjn}
 \HH^n\bigl(B_r(\mathcal S^j_{\eta,r})\cap B_1(o)\bigr)
 \le C(n,v_*,K_0,\eta) r^{n-j}.
\end{equation}
Indeed, the $2r$-balls about a maximal $r$-separated subset of this
stratum cover its $r$-neighborhood. Apply \eqref{pack:count} and
volume comparison.

We also record the compactness observation used below. If a
sequence of rescaled unit balls converges with vanishing error
to comparison balls in cones with a common Euclidean factor,
the limiting ball is itself a vertex ball of such a cone.
Indeed, homogeneity gives uniform covering numbers on all bounded
balls of the comparison cones. Passing to a diagonal limit of
the transverse slices preserves the product and the cone distance
formula. Pairs of points in the concentric quarter ball have
minimizing segments in the limiting unit ball, by passage to the
limit from the original spaces. Dilations then give segments
between any two points of the limiting cone.
For each point of $S^j$, compactness of tangent cones supplies a
positive symmetry gap at all sufficiently small scales. The gap and
the starting scale can be fixed on countably many pieces.

\begin{lemma}\label{prelim:fixed-window}
For every $x\in X$, $q\ge1$, and $0<c<1$,
\[
 \lim_{r\downarrow0}\sup_{c\le t\le1}
 |d_q(x,tr)-d_q(x,r)|=0.
\]
Moreover, $x\in M_q$ if and only if
$\liminf_{r\downarrow0}d_q(x,r)=0<\limsup_{r\downarrow0}d_q(x,r)$.
\end{lemma}
\begin{proof}
If the first statement fails, take $r_i\downarrow0$, $t_i\to t\in[c,1]$,
and a pointed limit of $(X,r_i^{-1}d,x)$. This limit is a metric cone.
Its radius-$1$ and radius-$t$ balls become isometric after normalization.
Convergence of closed balls in length spaces and continuity of distance
to the fixed family of product balls contradict the assumed gap.
We claim that a tangent cone $(T,o)$ has unit ball at distance zero
from the product family precisely when $T$ splits $\R^q$. For the
nontrivial direction choose pointed product approximations by
$\mathscr P_q(W_i,w_i)$ of distortion and density error at most
$\varepsilon_i\downarrow0$. Choose $\lambda_i\to\infty$ with
$\lambda_i\varepsilon_i\to0$. After multiplying distances by
$\lambda_i$, homogeneity identifies the source with
$\overline B_{\lambda_i}(o)\subset T$. On every fixed radius-$A$
ball, restriction of these approximations gives error
$O(\lambda_i\varepsilon_i)$ for large $i$. One can move a point
that lies just outside the target ball inward along a minimizing
segment to its center.

In the rescaled product the transverse radius-$A$ ball is an
isometric slice. Its packing numbers at every fixed positive
separation are therefore uniformly bounded by the preceding
comparison with $T$. A diagonal subsequence of
$(W_i,\lambda_i d_{W_i},w_i)$ converges to a proper pointed length
space $(W,w)$. Taking products with $\R^q$ gives
$T\cong\R^q\times W$. This argument uses only the original unit
balls of the approximating products.

By the claim and continuity of the distance to the family of product
balls, a splitting tangent cone gives a zero lower limit, and a
non-splitting tangent cone gives a positive upper limit. Conversely, take pointed
subsequential limits along sequences realizing these two values.
The claim gives the two required tangent cones.
\end{proof}

\begin{proposition}\label{prelim:long-window}
There is $C=C(n,v_*)$ with the following property. Suppose $0<a<b$,
$\Lambda b^2\le1$, $\HH^n(B_b(x))\ge v_*b^n$, and there is a
point at distance $13b$ from $x$. Put
\[
 J=1+\log_2(b/a),\quad Q=\mathcal V_{a/2}(x)-\mathcal V_{8b}(x),
 \quad \mathscr B_t=(\overline B_t(x),t^{-1}d,x).
\]
Then
\begin{equation}\label{prelim:window-estimate}
 d_{\pGH}(\mathscr B_b,\mathscr B_a)
 \le C\bigl(\sqrt{JQ}+\sqrt\Lambda b\bigr)^{1/(2n+5)}.
\end{equation}
\end{proposition}
\begin{proof}
We first work on smooth approximating spaces. By volume and distance
convergence we may use $v_*/2$ and assume a point at distance at
least $12b$ from the marked center. The estimate then passes to the
limit at the fixed positive radii in the statement. At an
intermediate scale $r$, rescale to $r=1$, put
$u=\Lambda r^2$, $D=\mathcal V_{r/2}-\mathcal V_{8r}+u$, and denote
rescaled volume by $m$. Write $f=d_x^2/2$. Distributional Laplacian
comparison on $B_8$ gives
\[
 \nu=c_0m-\Delta f\ge0,\qquad c_0=n+C_nu.
\]
Testing with radial approximations to the indicator of $B_s$ gives
$\nu(B_s)=c_0V(s)-sV'(s)$ for almost every $s$, where $V(s)=m(B_s)$.
The model volume divided by the $n$th power of the radius is
nondecreasing and uniformly bounded here. Thus
\[
 \begin{aligned}
 \int_5^8 s^{-n-1}\nu(B_s)\,ds
 &= 5^{-n}V(5)-8^{-n}V(8)
       +(c_0-n)\int_5^8s^{-n-1}V(s)\,ds\\
 &\le C_n(\mathcal V_{5r}-\mathcal V_{8r}+u)\le C_nD .
 \end{aligned}
\]
Since $\nu(B_s)\ge\nu(B_5)$ for $s\ge5$, we have
\begin{equation}\label{prelim:laplace-defect}
 \nu(B_5)\le C_nD.
\end{equation}
Choose a smooth domain $B_4\Subset\Omega\Subset B_5$, and solve
$\Delta h=c_0$ in $\Omega$ with $h=f$ on its boundary. Then
$w=f-h$ satisfies $-\Delta w=\nu$, $w=0$ on the boundary, and $w\ge0$.
The torsion solution $-\Delta T=1$, $T|_{\partial\Omega}=0$ is bounded
by a dimensional constant. To see this, choose a point $y$ at distance
$12$ from $x$. On $\Omega$, $7\le d_y\le17$ and $\Delta d_y\le C_n$.
For sufficiently large fixed $B$, and then sufficiently large $A$,
$A(1-e^{-Bd_y})$ is a positive supersolution for $-\Delta T=1$.
The same barrier and the maximum principle bound $h$, and hence $w$.
In the weak equation for $w$ we may test with $T$ and $w$.
Indeed, first use the compactly supported positive parts
$(T-\zeta)_+$ and $(w-\zeta)_+$, smoothing in the interior, and
then let $\zeta\downarrow0$. The tests converge in $W^{1,2}_0$
and uniformly, since both functions are continuous with zero trace
and have finite energy. Thus $\int_\Omega w\,dm=\int_\Omega T\,d\nu$
and $\int_\Omega|\nabla w|^2\,dm=\int_\Omega w\,d\nu$, giving
\begin{equation}\label{prelim:poisson-energy}
 0\le w\le C_n,\qquad
 \int_\Omega w\,dm\le C_nD,\qquad
 \int_\Omega|\nabla w|^2\,dm\le C_nD.
\end{equation}
An interior gradient estimate gives $|\nabla h|\le C_n$ on $B_3$.
It can be applied to the harmonic function
$h(z)-c_0t^2/2$ on a product with an interval, after adding a positive
constant.

We next derive the Hessian estimate, keeping track of its dependence on $D$.
Put $F=|\nabla h|^2-2h$ and $\phi=\chi(f)$, where $\phi$ equals one
on $B_2$ and is supported in $B_3$. Then
\begin{align*}
 \Delta\phi&=\psi(f)m-\chi'(f)\nu,
 &\psi(s)&=c_0\chi'(s)+2s\chi''(s),\\
 F&=|\nabla w|^2-2\langle\nabla f,\nabla w\rangle+2w.
\end{align*}
In $\int\psi(f)F\,dm$, integrate the cross term by parts. It becomes
\[
 2\int w\bigl(\psi(f)\,d\Delta f+2f\psi'(f)\,dm\bigr).
\]
Substituting $\Delta f=c_0m-\nu$ bounds its absolute value by
$C_n(\|w\|_{L^1}+\|w\|_\infty\nu(B_5))\le C_nD$
by \eqref{prelim:laplace-defect}--\eqref{prelim:poisson-energy}.
This integration by parts preserves the linear dependence on $D$.
The term integrated against $\chi'(f)\nu$ is bounded in the same way
because $F$ is bounded on $B_3$. Bochner's identity gives
\[
 \tfrac12\Delta F
 =|\nabla^2h-g|^2+(c_0-n)+\Ric(\nabla h,\nabla h).
\]
Testing against $\phi$ proves
\begin{equation}\label{prelim:hessian-energy}
 \int_{B_2}|\nabla^2h-g|^2\,dm\le C_nD.
\end{equation}
All these identities use the distributional Laplacian of $f$,
including its singular part at the cut locus.

For almost every $z\in B_1$, let $\Phi_\tau z$ be the point at radial
fraction $e^{-\tau}$ on the unique minimizing segment from $x$ to $z$.
Polar-coordinate Bishop comparison gives, for every $\tau\ge0$,
\begin{equation}\label{prelim:radial-density}
 (\Phi_\tau)_*(m|_{B_1})
 \le e^{n\tau}(1+C_nu)m|_{B_{e^{-\tau}}}.
\end{equation}
In fact the density ratio at source radius $s$ is at most
$e^\tau[\sinh(cs)/\sinh(ce^{-\tau}s)]^{n-1}$, where
$c^2=u/(n-1)$, with its continuous value when $c=0$.
This comparison is applied directly over the whole radial interval.

Let $l_\tau=d(\Phi_\tau z,\Phi_\tau z')$. First variation of length,
on a minimizing segment $\sigma_\tau$ joining its endpoints, gives
\begin{equation}\label{prelim:distance-variation}
 |l'_\tau+l_\tau|
 \le |\nabla w|(\Phi_\tau z)+|\nabla w|(\Phi_\tau z')
       +\int_{\sigma_\tau}|\nabla^2h-g|.
\end{equation}
The segment lies in $\overline B_2$. Exceptional cut-locus pairs have
zero measure by \eqref{prelim:radial-density} and Fubini. For
$0\le t\le\log2$, integrate $(e^\tau l_\tau)'$ and apply the segment
inequality, \eqref{prelim:poisson-energy}, and
\eqref{prelim:hessian-energy}. Suppose the initial points are independent,
with densities $0\le f_1,f_2\le L$ relative to normalized volume on
$B_1$. By \eqref{prelim:radial-density} and $m(B_1)\ge c(n)v_*$,
throughout this time interval their joint density relative to
$m\otimes m$ on $B_1\times B_1$ is bounded by $C(n,v_*)L^2$.
Cauchy--Schwarz thus gives
\begin{equation}\label{prelim:one-step}
 \mathbb E|e^tl_t-l_0|\le C(n,v_*,L)\sqrt D.
\end{equation}

Now choose the initial pair once, uniformly in $B_b$, and follow the
same radial segments through successive halvings down to $a$. At each
intermediate radius $r$, their densities relative to normalized volume
on $B_r$ are at most
\[
 (1+C\Lambda b^2)
 \frac{b^n\HH^n(B_r)}{r^n\HH^n(B_b)}
 \le1+C(n,v_*)(Q+\Lambda b^2).
\]
Since $Q\le1$ and $\Lambda b^2\le1$, one choice of $L=L(n,v_*)$
works in \eqref{prelim:one-step} at every step. The scale
intervals $[r/2,8r]$ have bounded overlap. Cauchy--Schwarz for the volume
terms and geometric summation for the curvature terms give mean
normalized distance distortion at most
$C\mathscr E$, where $\mathscr E=\sqrt{JQ}+\sqrt\Lambda b$.
The final radial distribution differs from normalized volume by total
variation at most $C(Q+\Lambda b^2)\le C\mathscr E^2$.

We pass from this mean estimate to a uniform approximation. Assume
first that $\mathscr E$ is positive and small. Each relative ball of radius $\eta$ in either normalized
closed ball has volume at least $c\eta^n$. Each closed ball has an
$\eta$-net of at most $C\eta^{-n}$ points. Set
$\eta=\mathscr E^{1/(2n+5)}$. After decreasing $c$ to account for normalization, the final
radial law assigns each target net ball probability at least $c\eta^n/2$, since the total variation
error is $O(\eta^{4n+10})$. Sample
$N=\lceil\eta^{-n-1}\rceil$ independent radial pairs. The probability
of missing a net ball is at most
$C\eta^{-n}e^{-c/\eta}$. Markov's inequality and the union bound give
probability at most $CN^2\mathscr E/\eta\le C\eta^2$ that any pairwise
distance error exceeds $\eta$. For small $\mathscr E$ there is a sample
that is $2\eta$-dense in both balls with pairwise distance distortion at
most $\eta$. Add the marked centers, whose radial distances agree
exactly. This gives \eqref{prelim:window-estimate}. Large $\mathscr E$
is absorbed by increasing $C$, and $\mathscr E=0$ follows by a limiting
argument.
\end{proof}

We record the conventions used in the constructions. For
$g=g_B+f^2g_{S^d(1)}$, indices $i,j$ refer to the base and $\alpha,\beta$
to the fiber. The extra connection coefficients are
\[
 \Gamma^\alpha_{i\beta}=f^{-1}f_i\delta^\alpha_\beta,
 \qquad \Gamma^i_{\alpha\beta}=-ff^i(g_{S^d})_{\alpha\beta}.
\]
Their curvature contractions give, for a $g$-unit fiber vector
$e_\alpha\in TS^d$,
\begin{align}
 \Ric_g|_{TB}
  &=\Ric_B-df^{-1}\nabla_B^2f,
 \label{prelim:warped-base}\\
 \Ric_g(e_\alpha,e_\alpha)
  &=\frac{(d-1)(1-|\nabla f|^2)-f\Delta_Bf}{f^2},
 &\Ric_g(TB,TS^d)&=0.
 \label{prelim:warped-fibre}
\end{align}
Indeed, each mixed sectional curvature contributes
$-f^{-1}\nabla_B^2f$, and the fiber sectional curvature is
$(1-|\nabla f|^2)/f^2$. There are $d$ mixed contributions to a base
Ricci component and $d-1$ fiber contributions to a fiber component.
When $d=1$ and the base is a surface, these formulas reduce to
$K_Bg_B-f^{-1}\nabla_B^2f$ and $-f^{-1}\Delta_Bf$.

In Fermi coordinates $(z,t)$ around a smooth fixed axis of an untwisted
circle action, smoothness requires the base metric coefficients to be
even in $t$, and $f(z,t)=t+O(t^3)$ to be odd. In particular, the axis is
geodesic and $|\nabla f|=1$ there. If
$g_B=dt^2+A(z,t)^2dz^2$ with $A(z,0)=1$, then
$A=1-\tfrac12K_B(z,0)t^2+O(t^4)$. Consequently
\[
 f^{-1}\nabla_B^2f(\partial_z,\partial_z)
 =f^{-1}AA_tf_t+f^{-1}(f_{zz}-A_zf_z/A)
 \longrightarrow-K_B(z,0).
\]
Thus the axial Ricci curvature tends to $2K_B(z,0)$.

For a family $g=dr^2+\gamma_r$, define the shape endomorphism
$S=\tfrac12\gamma_r^{-1}\partial_r\gamma_r$. The connection satisfies
$\Gamma^r_{ij}=-\gamma_{ik}S^k{}_j$ and
$\Gamma^i_{rj}=S^i{}_j$. Contracting its curvature gives
\begin{align}
 \Ric_{rr}&=-\tr S'-\tr(S^2),
 &\Ric_{ri}&=(\divg_{\gamma_r}S)_i
                 -\partial_i\tr S,
 \label{prelim:codazzi}\\
 \Ric^{\top}&=\Ric_{\gamma_r}^{\sharp}
                    -S'-(\tr S)S.
 \label{prelim:shape}
\end{align}
For example, before raising an index the derivative term is
$-\partial_r(\gamma S)+2\gamma S^2$.
Since $\partial_r\gamma=2\gamma S$, it becomes $-\gamma S'$.
For $\gamma_r=A(r)^2h_r$ with $\dim h_r=m$ and fixed volume form,
write $S=(A'/A)I+Q$, $\tr Q=0$. Substitution yields
\begin{align}
 \Ric_{rr}&=-mA''/A-\tr Q^2,
 \label{prelim:variable-radial}\\
 \Ric^{\top}&=A^{-2}\Ric_{h_r}^{\sharp}
 -\bigl(A''/A+(m-1)(A'/A)^2\bigr)I-Q'-m(A'/A)Q.
 \label{prelim:variable-tangential}
\end{align}
Mixed components are determined by \eqref{prelim:codazzi}. After
subtracting the proposed lower bound, write the symmetric tensor in
blocks as $H=\left(\begin{smallmatrix}A&B\\ B^T&D\end{smallmatrix}\right)$.
If $A$ is positive definite, then $H\succeq0$ precisely when its
Schur complement $D-B^TA^{-1}B$ is positive semidefinite.
When $B=0$, it suffices to check $A\succeq0$ and $D\succeq0$ directly.

For $\widetilde g=e^{2v}g$, the connection difference is
$D^k{}_{ij}=\delta^k_i v_j+\delta^k_j v_i-g_{ij}v^k$. Its derivative
contraction is $-(n-2)v_{ij}-(\Delta v)g_{ij}$, and its quadratic
contraction is $(n-2)(v_iv_j-|\nabla v|^2g_{ij})$. Hence
\begin{equation}\label{prelim:conformal}
 \Ric_{\widetilde g}
 =\Ric_g-(n-2)(\nabla^2v-dv\otimes dv)
                  -(\Delta v+(n-2)|\nabla v|^2)g.
\end{equation}
This identity is an equality of covariant two-tensors in the original
coordinates.

Finally, for a graph $y=\mathfrak h(x)$ in Euclidean space, put
$W=(1+|D\mathfrak h|^2)^{1/2}$. Then
\begin{equation}\label{prelim:graph}
 g_{ij}=\delta_{ij}+\mathfrak h_i\mathfrak h_j,
 \quad \mathrm{II}_{ij}=\mathfrak h_{ij}/W,
 \quad \nabla_g^2\mathfrak h=\mathrm{II}/W,
 \quad \Ric^{\sharp}=(\tr\mathsf A)\mathsf A
                                      -\mathsf A^2,
\end{equation}
where $\mathsf A=g^{-1}\mathrm{II}$. The last equality contracts the
Gauss equation
$R_{ijkl}=\mathrm{II}_{ik}\mathrm{II}_{jl}-\mathrm{II}_{il}\mathrm{II}_{jk}$.
For the height Hessian, use
$\Gamma^k_{ij}=\mathfrak h_k\mathfrak h_{ij}/W^2$ and subtract
$\Gamma^k_{ij}\mathfrak h_k$ from $\mathfrak h_{ij}$.

Under \eqref{intro:setting}, equip each tangent cone $C(Y)$ of $X$
with its Hausdorff measure $\HH^n$. By Kapovitch and Mondino
\cite[arXiv v3, (2.15) and Lemma~4.1]{KM21},
$d\HH^n=r^{n-1}\,dr\,d\HH_Y^{n-1}$.
Integrating from $0$ to $1$ gives $\HH^{n-1}(Y)/n$ for the volume
of the unit ball at the vertex. Thus the vertex density is
\[
 \frac{\HH^{n-1}(Y)}{\HH^{n-1}(S^{n-1}(1))}.
\]
Every tangent cone at a fixed point has the same density, by volume
convergence. The density of
$\R^{n-2}\times C(S^1_{2\pi a})$ is $a$, while that of
$C(S^{n-1}(c))$ is $c^{n-1}$. Therefore a common point carrying these
two cones necessarily satisfies
\begin{equation}\label{prelim:equal-density}
 a=c^{n-1}.
\end{equation}
For the pair $\R\times C(S^d(a))$ and $C(S^{d+1}(c))$,
the corresponding relation is $a^d=c^{d+1}$.
% ----- end of sections/sec2_preliminaries -----
% ----- sections/sec3_regularity -----
\section{Dimension, measure, and packing bounds for mixed sets}\label{reg:section}

\begin{definition}\label{reg:frequency-definition}
For $b>0$, call the dyadic shell $j$ bad at $x$ if
$d_q(x,s)\ge b$ for some $s\in[2^{-j-1},2^{-j}]$. Define
\[
 \mathcal B_{q,b}(\theta)=
 \left\{x:\limsup_{N\to\infty}\frac1N
 \#\{1\le j\le N:j\text{ is bad at }x\}\ge\theta\right\}.
\]
Changing a finite number of shells has no effect on this definition.
\end{definition}

\begin{lemma}\label{reg:marked-packing}
Fix $v_*,b,\eta>0$, integers $1\le q\le p$ and $0\le\ell\le p$,
and $B=2^d$ with $d$ an integer at least two. There are
$L>10$, $\nu>0$, and $\delta_*>0$ with the following property.
Suppose $x\in F$, $\HH^n(B_r(x))\ge v_*r^n$,
$\Lambda r^2\le\delta_*$, and every $y\in F$ satisfies
\[
 \Theta(y)-\mathcal V_{Lr}(y)\le\nu,
 \qquad d_{\ell+1}^{\mathrm{cone}}(y,r)\ge\eta.
\]
The $r/B$-separation number of $F\cap B_{5r}(x)$ is at most
$C_nB^\ell$. If $d_q(x,s)\ge b$ for some $s\in[r/B,r]$, that number
is at most $C_nB^{\min(\ell,q-1)}$. The constant $C_n$ is independent
of $B,\eta,b,v_*$.
\end{lemma}
\begin{proof}
Rescale to $r=1$. Set $j_*=\ell$ for the first assertion and
$j_*=\min(\ell,q-1)$ for the second. If the assertion fails, choose
$L_i\to\infty$, $\nu_i,\delta_i\to0$ and retain
$\lfloor12^nB^{j_*}\rfloor+1$ separated points from each example.
Keep $B$ fixed and mark also the center $x_i$. The number of
marks is fixed. By pointed compactness, we may
pass to a subsequence along which the spaces converge to a complete
limit and all the marked points converge simultaneously. At each marked
point $y_i$, for fixed $0<u<v<\infty$ we have eventually
\[
 0\le\mathcal V_u(y_i)-\mathcal V_v(y_i)
 \le\Theta(y_i)-\mathcal V_{L_i}(y_i)\le\nu_i
 \qquad(v<L_i).
\]
The rescaled curvature bound tends to zero. By volume convergence
the Euclidean volume ratio about each limiting point is constant
on all positive radii. The limit with its Hausdorff measure is
$\mathrm{RCD}(0,n)$. Indeed, apply noncollapsed stability
\cite[Theorem~1.2]{DPG18} to smooth diagonal approximations with
any fixed lower bound $-\epsilon<0$ on a tail, then let
$\epsilon\downarrow0$ in the curvature-dimension condition.
For each $R>0$ apply volume-cone rigidity
\cite[Theorem~1.1]{DPG16} with outer radius $2R$. Noncollapse
excludes the one-dimensional alternatives. Restricting the local
isometry to the closed ball of radius $R$ gives an isometry in the
ambient distance.
They identify the entire limit with a cone about that point,
since in each such ball of radius greater than one the link metric
is recovered from the same unit sphere by the cone cosine law.

We give the metric argument locating all the vertices. Split off
a maximal Euclidean factor and write the cone as $\R^a\times C(Z)$,
placing the limiting center at $(0,o_Z)$. The transverse slice is
a cone since every radial geodesic to a point of the slice stays
in it, by linearity of its Euclidean coordinate. The same linearity
on extended rays keeps all radial dilations in the slice, so the
cone cosine law restricts to it. The same holds
for any vertex in this slice. Translations give the vertices
$\R^a\times\{o_Z\}$. An additional vertex could be translated
into the slice and would give it two distinct vertices.

Indeed, any such slice splits a line. Normalize the distance between
its vertices $O,P$ to one and denote dilation about $V$ by
$\delta^V_s$. Put
\[
 f(z)=\tfrac12\bigl(d(z,O)^2-d(z,P)^2+1\bigr),\qquad
 T_t=\delta^P_{1-t}\circ\delta^O_{1/(1-t)}\quad(t<1).
\]
Two applications of the cone cosine law give
\[
 d(T_t z,w)^2=d(z,w)^2+t^2+2t(f(z)-f(w)),
 \qquad f(T_t z)=f(z)+t .
\]
The second identity follows by taking $w=O,P$ in the first.
For a composition of two maps the first identity holds with the
sum of their parameters, by the second identity. It determines
the image uniquely by its distances to all $w$. Hence compositions
extend $T_t$ to an action of $\R$, and the same identity gives
$d(T_t z,T_s w)^2=d(z,w)^2+(t-s)^2$ for $z,w\in f^{-1}(0)$.
Every point $y$ lies in $T_{f(y)}(f^{-1}(0))$. This product
decomposition contradicts maximality. Thus every limiting marked
point is on the Euclidean axis. The symmetry gap gives $a\le\ell$. For the second
assertion, choose $s_i\in[1/B,1]$ with $d_q(x_i,s_i)\ge b$ and pass to a
subsequence with $s_i\to s\in[1/B,1]$. If $a\ge q$, the limiting
radius-$s$ ball is a product ball and $d_q(x_i,s_i)\to0$, a
contradiction. Thus $a\le j_*$.
The selected points, excluding any extra mark for the center,
lie in a closed radius-$5$ Euclidean $a$-ball in the limit and
remain $1/B$-separated. Euclidean volume comparison bounds their number by
$(1+10B)^a\le11^nB^{j_*}$, a contradiction.
\end{proof}

\begin{proposition}\label{reg:frequency-bound}
For integers $1\le q\le p=n-2$ and $0\le\ell\le p$, $b>0$ and $0<\theta\le1$,
\begin{align}
 \dimH\bigl(\mathcal B_{q,b}(\theta)\cap\{\ell(x)=\ell\}\bigr)
 &\le(1-\theta)\ell+\theta\min(\ell,q-1),
 \label{reg:rank-frequency}\\
 \dimH\mathcal B_{q,b}(\theta)
 &\le p-\theta(p-q+1).
 \label{reg:global-frequency}
\end{align}
\end{proposition}
\begin{proof}
We work in a bounded region. At a point where the bad shells have
positive upper frequency, some tangent cone is non-Euclidean.
A Euclidean tangent cone at the same point would imply density one,
forcing all tangent cones there to be Euclidean. Thus the maximum
splitting rank at this point is at most $p$. On the rank-$\ell$ set, fix on
countably many pieces a positive $(\ell+1)$-symmetry gap $\eta$ and a
starting scale $t_0$.

Fix $B=2^d$. Choose $L,\nu,\delta_*$ from
Lemma~\ref{reg:marked-packing}. By convergence of volume ratios,
partition further into bounded pieces $F$ with dyadic starting radii
$r_0$ small enough for the local noncollapsing bound at every
$r\le r_0$. Require that all their points satisfy
$\Theta(y)-\mathcal V_{Lr_0}(y)\le\nu$, $r_0\le t_0$, and
$\Lambda r_0^2\le\delta_*$. Construct maximal separated nets of $F$
at scales $r_i=r_0B^{-i}$, joining each point to a nearest point of the
preceding net. The nets are finite. For $x\in F$ choose a net point
within $r_N$ of $x$ at each depth $N$ and pass to a diagonal
subsequence on which the ancestors at each fixed depth stabilize.
The resulting branch has depth-$i$ representative within
$\sum_{j\ge i}r_j\le4r_i/3$ of $x$.

Mark a cell if some branch through it approaches a point $x\in F$
having a bad scale in $[r_i/B,r_i]$. All its child representatives
lie in $B_{5r_i}(x)$ for such a point $x$ and are
$r_i/B$-separated. Apply Lemma~\ref{reg:marked-packing} at the
witness $x$ in the marked case and at the cell representative
otherwise. Thus an unmarked
cell has at most $C_nB^\ell$ children and a marked one at most
$C_nB^{\min(\ell,q-1)}$ children.

Write $r_0=2^{-m_0}$ with $m_0\ge1$. On a branch approaching $x\in F$,
let $M_h$ count its marked ancestors at depths $0,\ldots,h-1$.
Assign the $d$ shells starting with index $m_0+di$ to block $i$.
Each closed shell lies in its assigned block, so
\[
 \#\{1\le j\le m_0+dh-1:j\text{ is bad at }x\}
 \le m_0-1+dM_h .
\]
Rounding a terminal shell index up to a block end adds at most
$d-1$ shells. Hence $\limsup_h M_h/h\ge\theta$ at every target
point. For $0<\theta'<\theta$, each point therefore has its own
arbitrarily large depths $h$ with $M_h\ge\theta'h$. Enumerating
the marking patterns gives at most
\[
 C_F(2C_n)^h
 B^{h[\ell-\theta'(\ell-\min(\ell,q-1))]}
\]
such cells at depth $h$. Their represented subsets have diameter at
most $4r_h$. For $s>\ell-\theta'(\ell-\min(\ell,q-1))+\log_B(2C_n)$,
the sum of the $s$th powers of these diameters over all depths $h$
converges. The sets at arbitrarily large depths still cover every
target point. Take the countable union of pieces, then let $B\to\infty$
and $\theta'\uparrow\theta$. This proves \eqref{reg:rank-frequency}.
Maximizing over $0\le\ell\le p$ proves \eqref{reg:global-frequency}.
\end{proof}

Fix a non-splitting threshold $\delta>0$ and any $K\ge1$.
Choose $0<\kappa<\delta/(4K)$. Work in
\[
 M_q(\delta)=\{x:\liminf_{r\downarrow0}d_q(x,r)=0,
                     \ \limsup_{r\downarrow0}d_q(x,r)\ge2\delta\}.
\]
For $x\in M_q(\delta)$ call $S>0$ admissible if $d_q(x,S)<K\kappa$.
For such a scale define
\begin{equation}\label{reg:stopping-times}
 H=\sup\{0<t<S:d_q(x,t)\ge\delta\},
 \qquad G=\sup\{0<t\le H:d_q(x,t)<\kappa\}.
\end{equation}
The upper limit ensures that the first set is nonempty, and the
lower limit does the same for the second. By continuity and the strict
threshold gaps, $0<G<H<S$, $d_q(x,H)=\delta$ and $d_q(x,G)=\kappa$.
Moreover $d_q(x,r)\ge\kappa$ throughout $[G,H]$, and there are radii
$t<G$ arbitrarily close to $G$ with $d_q(x,t)<\kappa$.
Let $E_\lambda$ consist of the points in $M_q(\delta)$ for which
some $C_x,r_x>0$ satisfy
\begin{equation}\label{reg:slow-definition}
 G/H\le C_x(H/S)^\lambda
\end{equation}
for every admissible scale $0<S<r_x$.

\begin{proposition}\label{reg:slow-bound}
For $\lambda>0$ and $q\le\ell\le p$,
\[
 \dimH(E_\lambda\cap\{\ell(x)=\ell\})
 \le q-1+\frac{\ell-q+1}{1+\lambda},
 \qquad
 \dimH\bigcap_{m=1}^{\infty}E_m\le q-1.
\]
\end{proposition}
\begin{proof}
We show directly that
\[
 E_\lambda\subset\mathcal B_{q,\kappa}\bigl(\lambda/(1+\lambda)\bigr).
\]
Fix $x\in E_\lambda$. As admissible $S$ tend to zero, $H/S\to0$
by Lemma~\ref{prelim:fixed-window}, since the errors at $H$ and
$S$ differ by at least $\delta-K\kappa$. Choose an admissible
$S_1<\min(r_x,1/2)$ so small that $H\le S/2$ at all admissible
$S\le S_1$. Having chosen $S_i$, write $H_i=H_x(S_i)$,
$G_i=G_x(S_i)$ and take
\[
 G_i/2<S_{i+1}<G_i,\qquad d_q(x,S_{i+1})<\kappa .
\]
The boundary property of $G_i$ permits this choice. Since the center
stays fixed, $d_q(x,S_{i+1})<\kappa\le K\kappa$ gives admissibility
even for $K=1$. Thus $S_i\downarrow0$ and \eqref{reg:slow-definition}
applies at every step. Set
\[
 a_i=\log_2(S_i/H_i),\quad b_i=\log_2(H_i/G_i),\qquad
 A_N=\sum_{i=1}^N a_i,\quad B_N=\sum_{i=1}^N b_i .
\]
Then $a_i\to\infty$, so $N=o(A_N)$, and
$B_N\ge\lambda A_N-N\log_2 C_x$. The intervals $[G_i,H_i]$
are disjoint. Each contains at least $b_i-2$ whole dyadic shells,
all bad at threshold $\kappa$. Through shell
$J_N=\lceil\log_2(1/G_N)\rceil$ this accounts for at least
$B_N-2N$ bad shells. Since $0<\log_2(G_i/S_{i+1})<1$,
we have $J_N=A_N+B_N+O_x(N)$ and hence
\[
 \liminf_{N\to\infty}\frac{B_N-2N}{J_N}
 \ge\frac{\lambda}{1+\lambda},
\]
proving the inclusion. Apply \eqref{reg:rank-frequency} with
$\ell\ge q$ to obtain the first bound. Since every point of $M_q(\delta)$ satisfies
$q\le\ell(x)\le p$, the dimension of $E_m$ is at most
$q-1+(p-q+1)/(1+m)$. Monotonicity of Hausdorff dimension under inclusion
and $m\to\infty$ prove the second assertion.
\end{proof}

\begin{corollary}\label{reg:recovery-cost}
Fix $x\in M_q(\delta)$ and $0<v_*<\omega_n\Theta(x)$, where
$\omega_n$ is the volume of the Euclidean unit ball. For each interval
$[G,H]$ determined by \eqref{reg:stopping-times} with $H$ sufficiently
small depending on $x$ and $v_*$, we have
\[
 \mathcal V_G(x)-\mathcal V_H(x)
 \ge\frac{c(n,v_*,\delta,\kappa)}{1+\log_2(H/G)}.
\]
For pairwise disjoint such intervals, the sum of the reciprocals of
$1+\log_2(H/G)$ is finite.
\end{corollary}
\begin{proof}
Lemma~\ref{prelim:fixed-window} ensures $2G<H/8$ on sufficiently
small intervals and gives
$|d_q(x,H/8)-d_q(x,2G)|\ge(\delta-\kappa)/2$.
Apply Proposition~\ref{prelim:long-window} with $a=2G$, $b=H/8$.
Since $\HH^n(B_t(x))/t^n\to\omega_n\Theta(x)$ as $t\downarrow0$,
we have $\HH^n(B_b(x))\ge v_* b^n$ with the same $v_*$ for all
sufficiently small $b$. A minimizing segment from $x$ to any fixed distinct
point supplies the exterior point at distance $13b$. Here
$Q=\mathcal V_G(x)-\mathcal V_H(x)$ and
$J=1+\log_2(H/G)-4$. Since distance to a fixed family is
$1$-Lipschitz, \eqref{prelim:window-estimate} gives
\[
 \sqrt{JQ}+\sqrt\Lambda b
 \ge \bigl((\delta-\kappa)/(2C)\bigr)^{2n+5}.
\]
Take $H$ small enough that $\sqrt\Lambda b$ is at most half this
lower bound and square to obtain the claim.
For disjoint intervals contained in $(0,r_0]$, monotonicity bounds
the sum of their volume drops by $\Theta(x)-\mathcal V_{r_0}(x)$.
\end{proof}

\begin{lemma}\label{reg:bad-mass}
Suppose $F$ is compact and $\mathcal V_t(z)\to\Theta(z)$ uniformly
on $F$ as $t\downarrow0$. If a measure $\mu$ supported on $F$ satisfies
$\mu(B_t(y))\le C_\mu t^s$ for small $t$, with $s>q-1$, then for every
$\eta>0$,
\[
 \lim_{u\downarrow0}
 \sup_{\substack{x\in F,\ 0<r\le u\\d_q(x,r)\ge\eta}}
 r^{-s}\mu(B_r(x))=0.
\]
Here the supremum is zero if there are no such balls.
\end{lemma}
\begin{proof}
Otherwise choose $x_i\in F$, $r_i\downarrow0$ with the displayed
ratio at least $c>0$. Take a pointed limit $Y$ after rescaling by
$r_i^{-1}$. Every bounded sequence of centers $z_i\in F$ has limit
points which are cone vertices in $Y$. Indeed, for every fixed
$0<a<b$, uniform convergence gives
$\mathcal V_{ar_i}(z_i)-\mathcal V_{br_i}(z_i)\to0$.
Volume convergence and volume-cone rigidity give the assertion first
for rational radii and then for all radii. The limiting pointed ball
remains $\eta$-bad. Its vertex set is therefore a Euclidean space of
dimension at most $q-1$, by the vertex-set argument in
Lemma~\ref{reg:marked-packing}.
For fixed $0<\tau<1/4$, at most $C_n\tau^{-(q-1)}$ radius-$\tau$ balls
cover the limiting centers in the unit ball. Pointed compactness then
gives a cover of $F\cap B_{r_i}(x_i)$ by that number of balls of
radius $3\tau r_i$ for sufficiently large $i$. Indeed, lift the
covering centers to the approximating spaces. Any sequence of
missed points would have a subsequential limit on the vertex axis
in the closed unit ball, contradicting the cover there. The Frostman bound implies
$c\le CC_\mu\tau^{s-q+1}$. Letting $\tau\downarrow0$ is a contradiction.
\end{proof}

\begin{stratanull}
For $1\le q\le j\le p$,
\begin{equation*}\tag{Z}\label{pack:null}
 \HH^j(M_q\cap S^j)=0 .
\end{equation*}
\end{stratanull}
This also follows from almost-everywhere splitting on $S^j$
\cite[Theorem~1.12]{CJN21}. We give a proof using \eqref{pack:U}.

\begin{proof}
Subdivide $M_q\cap S^j$ into countably many bounded Borel pieces
$E$ on which $d_{j+1}^{\mathrm{cone}}(x,t)\ge\gamma>0$
for all $0<t\le R_0$ and $d_q(x,r)\ge b>0$ at arbitrarily
small $r$. Such a subdivision follows from tangent cone compactness,
Lemma~\ref{prelim:fixed-window} and continuity at positive radii.
Take $R_0$ smaller if needed and further restrict to a ball of
radius $R_0/2$. Volume comparison gives uniform noncollapse on the
piece at all scales at most $R_0$.

For $0<\rho\le R_0/4$ and $0<l<\rho$, \eqref{pack:count},
in units of $2\rho$, bounds the cardinality of an $l$-separated
subset of $E\cap B_\rho(y)$ by $C(\rho/l)^j$.
When the intersection is nonempty, the ball $B_{2\rho}(y)$
contains a $\rho$-ball centered on $E$, as required for this
normalization. Covering by a maximal net and letting $l$ decrease
to zero gives $\HH^j(E\cap B_\rho(y))\le C\rho^j$.
In particular $\HH^j(E)<\infty$ by a finite cover.

If $\HH^j(E)>0$, Egorov's theorem on dyadic radii, monotonicity
and inner regularity give a compact set $F\subset E$ of positive
measure on which the volume ratios converge uniformly to the
density. Apply Lemma~\ref{reg:bad-mass} to
$\mu=\HH^j\!\restriction F$ with $s=j>q-1$.
For every $\epsilon>0$, at each point of $F$ choose
$r_x<R_0/4$ small enough with $d_q(x,r_x)\ge b$ and
$\mu(B_{r_x}(x))\le\epsilon r_x^j$. Select disjoint
$B_{r_i/5}(x_i)$ whose fivefold enlargements cover $F$.
All their centers have the rank gap down to arbitrarily small
scales. Applying \eqref{pack:U} in units of $R_0$ to each finite
subfamily gives $\sum_i r_i^j\le C 5^j R_0^j$.
Consequently $\mu(F)\le C 5^j\epsilon R_0^j$, a contradiction.
\end{proof}

\begin{proposition}\label{reg:measure-null}
Every locally $s$-Ahlfors regular measure $\sigma$ with $s>q-1$
satisfies $\sigma(M_q)=0$. For every countably $q$-rectifiable set $T$,
$\HH^q(M_q\cap T)=0$.
\end{proposition}
\begin{proof}
By Lemma~\ref{prelim:fixed-window} and continuity, $M_q$ is Borel,
since the limits superior and inferior can be computed on rational
radii. If $\sigma(M_q)>0$, choose a bounded positive-measure subset
of the support with a common threshold $\eta>0$ exceeded at
arbitrarily small radii. By countable subdivision arrange that
$c r^s\le\sigma(B_r(x))\le C r^s$ there for a common range of
small $r$. Apply Egorov's theorem to the volume ratios along dyadic
radii and use monotonicity between them. By inner regularity obtain
a compact subset $F$ of positive measure with uniform convergence.
Then $\mu=\sigma|_F$ has the required upper bound for arbitrary
centers, by recentering any ball meeting $F$ at a point of $F$
and doubling its radius.

Given $\epsilon>0$, Lemma~\ref{reg:bad-mass} allows us at each
$x\in F$ to take a bad $r_x<1$ in the common range with
$\mu(B_{r_x}(x))\le\epsilon r_x^s$. Choose disjoint
$B_{r_i/5}(x_i)$ from $\{B_{r_x/5}(x):x\in F\}$ whose fivefold
enlargements cover $F$. Then
\[
 \mu(F)\le\sum_i\mu(B_{r_i}(x_i))
 \le\epsilon\sum_i r_i^s
 \le\epsilon\,5^sc^{-1}\sigma(B_1(F)).
\]
The last measure is finite by local finiteness and properness.
Letting $\epsilon\downarrow0$ gives a contradiction.

For the second assertion it suffices to consider compact Lipschitz
images, by restricting parametrizations to bounded pieces and
extending them to their closures. By the bi-Lipschitz decomposition
\cite[Lemma~4]{Kirchheim94}, a positive intersection would yield
a bi-Lipschitz chart $f:A\subset\R^q\to X$ with a positive-measure
set of parameters mapping to mixed points. As above, subdivision,
Egorov's theorem and inner regularity give a positive Lebesgue
measure compact subset $A'\subset A$ such that $F=f(A')$ has
a common bad threshold and uniform convergence of the volume ratios.
Write $L$ for a bi-Lipschitz constant and put
$\mu=f_*(\mathcal L^q|_{A'})$. At a Lebesgue density point $x$ of
$A'$, for arbitrary $y$ and all sufficiently small $r$,
\[
 \mu(B_r(y))\le\omega_q(2Lr)^q,\qquad
 \mu(B_r(f(x)))\ge\mathcal L^q(A'\cap B_{r/L}(x))
 \ge\tfrac12\omega_q(r/L)^q
\]
where $\omega_q$ is the Euclidean unit ball volume. For the upper
bound use the inverse Lipschitz estimate based at any point of the
preimage of the ball, if nonempty. The lower bound follows from
the forward estimate. This contradicts Lemma~\ref{reg:bad-mass}
along the bad radii at $f(x)$.
\end{proof}

In the rest of this section $q=p=n-2$. We prove the analytic
estimates on smooth manifolds with $\Ric\ge-\Lambda g$.
The packing argument will involve only finitely many pointed balls
and positive radii. This allows passage to a Ricci limit by metric
and volume convergence.

\begin{lemma}\label{reg:common-ball}
On a smooth manifold let $Q\subset B_{2r}(x_Q)$ and $s=8r$.
Assume $\Lambda s^2\le1$ and, for each $z\in Q$, suppose that
$\HH^n(B_s(z))\ge v_*s^n$ and that there is a point at distance
$40s$ from $z$, both in the original metric. Write
\[
 A_z(r)=\mathcal V_{16s}(z)-\mathcal V_{32s}(z)+\Lambda s^2.
\]
In this formula the radii are in the original metric. Use $s$
as unit length for the rest of the lemma, including the distance,
volume, derivatives, and norms. The constants depend only on $n,v_*$.
There are smooth functions $b_z$ on $B_{12}(z)$, in particular
on a common neighborhood of $U=B_1(x_Q)$, satisfying
\begin{equation}\label{reg:poisson-common}
\begin{gathered}
  \Delta b_z=n+C_n\Lambda s^2,\qquad |\nabla b_z|\le C
        \quad\text{on } B_8(z),\\
 \int_{B_6(z)}\bigl(|\nabla b_z-\nabla(d_z^2/2)|^2
                  +|\nabla^2b_z-g|^2\bigr)\le CA_z(r).
\end{gathered}
\end{equation}
If $A_z,A_w\le a$, then for $0<t<1/4$,
\begin{equation}\label{reg:hilbert-distance}
 \left|\|\nabla b_z-\nabla b_w\|_{L^2_{\mathrm{av}}(U)}-d(z,w)\right|
 \le C(t+t^{-n/2}\sqrt a).
\end{equation}
\end{lemma}
\begin{proof}
Solve the Poisson problem with boundary values $d_z^2/2$ in a smooth
domain between $B_{12}(z)$ and $B_{16}(z)$. The exterior point makes
this a proper domain. Its distance on the domain is between $24$
and $56$ in normalized units. Laplacian comparison and the barrier
$A(1-e^{-B d_y})$, with fixed sufficiently large $B$ and then $A$,
give the uniform torsion bound used in the Poisson argument.
The proof of
\eqref{prelim:laplace-defect}--\eqref{prelim:hessian-energy}, integrating
the radial Laplace defect on $[16,32]$ and taking the Hessian cutoff
equal to one on $B_6(z)$ and supported in $B_8(z)$, gives
\eqref{reg:poisson-common}. Here choose the same $C_n$ for every
center, large enough for Laplacian comparison on $B_{32}(z)$.
The defect on $B_{16}(z)$ is then at most $CA_z(r)$, and the
integration by parts against $\psi(d_z^2/2)$ gives the same linear
bound for the cross term. The volume assumption and comparison
give $\Vol(U)\ge c(n)v_*$ and $\Vol(B_t(z))\ge c(n)v_*t^n$ for
$0<t\le1$.

Set $f=|\nabla(b_z-b_w)|$. Its gradient has squared integral at most
$Ca$ on $2U$. Poincar\'e's inequality gives an $L^2$ oscillation bound
$C\sqrt a$ on $U$. In $B_t(z)$, the gradient error estimate in
\eqref{reg:poisson-common} and the identities
$|\nabla(d_z^2/2)|=d_z$ and $|d_w-d(z,w)|\le t$ imply that the root
mean square difference between $f$ and $d(z,w)$ is at most
$C(t+t^{-n/2}\sqrt a)$. Here one compares the norm of the difference of the two
squared-distance gradients with $d_w$ using $d_z\le t$ and
the reverse triangle inequality. Now
\[
 \left|\fint_U f-d(z,w)\right|
 \le\left(\fint_{B_t(z)}\left|f-\fint_U f\right|^2\right)^{1/2}
     +\left(\fint_{B_t(z)}|f-d(z,w)|^2\right)^{1/2}.
\]
Only the first term needs the oscillation bound on $U$ restricted
to $B_t(z)$, at cost $Ct^{-n/2}\sqrt a$. The second has just been
estimated. The difference between the mean and root mean square on
$U$ is at most $C\sqrt a$, proving \eqref{reg:hilbert-distance}.
\end{proof}

Fix $\alpha>0$ and choose a base point $z_0$. For $1\le i\le q$,
choose $z_i$ so that $\nabla b_{z_i}$ has distance at least $\alpha$
in $L^2_{\mathrm{av}}(TU)$ from the affine span of
$\nabla b_{z_0},\ldots,\nabla b_{z_{i-1}}$. For $1\le i,j\le q$ put
\[
 u_i=b_{z_i}-b_{z_0},\qquad
 G_{ij}=\fint_U\langle\nabla u_i,\nabla u_j\rangle.
\]
Here the Hilbert inner product is $\fint_U\langle\cdot,\cdot\rangle$,
as in \eqref{reg:hilbert-distance}. Gram--Schmidt gives
$\det G\ge\alpha^{2q}$. If $C$ is the gradient bound in
\eqref{reg:poisson-common}, then $\tr G\le4qC^2$ and
\[
 \lambda_{\min}(G)\ge\frac{\alpha^{2q}}{(4qC^2)^{q-1}}.
\]
Thus $G^{-1/2}$ is uniformly bounded. Take a Lipschitz cutoff
$0\le\chi\le1$ equal to one on $B_{1/2}(x_Q)$ and zero outside
$B_{3/4}(x_Q)$, with $|\nabla\chi|\le4$. For $1\le i,j\le q$ set
\begin{equation}\label{reg:gram-fields}
 W_{ij}=\chi(\langle\nabla u_i,\nabla u_j\rangle-G_{ij}).
\end{equation}
In $\nabla^2u_i$ the two metric terms in \eqref{reg:poisson-common}
cancel. Thus the squared $L^2(2U)$ norm of the gradient of
$\langle\nabla u_i,\nabla u_j\rangle$ is at most
$C(A_{z_0}+A_{z_i}+A_{z_j})$. Poincar\'e's inequality controls
the centered inner product on $U$, so the product rule gives
\begin{equation}\label{reg:gram-energy}
 \sum_{i,j=1}^q\|W_{ij}\|_{W^{1,2}(U)}^2
 \le C\sum_{i=0}^q A_{z_i}(r).
\end{equation}

\begin{lemma}\label{reg:gram-charge}
Use the hypotheses of Lemma~\ref{reg:common-ball} and the frame
above. Fix $v_*,\delta>0$ and the frame threshold $\alpha>0$. There are
$K,\gamma,\varepsilon_*>0$, depending only on these data, with
$K\varepsilon_*<1/8$, for which the following holds. Suppose
$y\in Q$ and $0<\varepsilon=h/s\le\varepsilon_*$. In the original metric,
assume there is a pair $(y',\rho)$ satisfying
\[
 d(y,y')\le5h,\qquad h/4\le\rho\le h,\qquad d_q(y',\rho)\ge\delta.
\]
Then, in the normalized metric,
\begin{equation}\label{reg:high-value}
 \Vol\{x\in B_{K\varepsilon}(y):
                  \max_{ij}|W_{ij}(x)|\ge\gamma\}
 \ge\gamma\varepsilon^n.
\end{equation}
In particular, the hypothesis holds if the ball centered at $y$
of radius $h$ is bad.
\end{lemma}
\begin{proof}
Suppose the conclusion fails. Take counterexamples with
$K=j$, $\gamma=j^{-1}$ and $0<\varepsilon\le(16j^2)^{-1}$
as $j\to\infty$. Then $K\varepsilon\to0$.
The balls $B_{K\varepsilon}(y)$ lie where $\chi=1$.
Since the constant Laplacians cancel in $u_i=b_{z_i}-b_{z_0}$, after
rescaling by $\varepsilon^{-1}$ the maps
$G^{-1/2}(u-u(y))/\varepsilon$ are harmonic and uniformly Lipschitz on
an exhaustion by balls. Denote these maps by $F$. On every fixed
ball the exceptional set has rescaled volume at most $\gamma$,
and elsewhere the Gram matrix of $F$ differs from the identity by
at most $C\gamma$. Uniform gradient bounds and noncollapse give
vanishing mean square Gram error.

Fix $L>0$ and let $v=\theta\cdot F$ for a unit vector $\theta$.
In the new units a Ricci lower bound is $-\lambda$ with
$\lambda=\Lambda s^2\varepsilon^2\to0$. Use a cutoff
$0\le\phi\le1$ supported in $B_{2L}(y)$, equal to one on $B_L(y)$,
with $|\Delta\phi|\le C_L$. Since $\int\Delta\phi=0$, integrating
Bochner's formula gives
\[
 \int_{B_L(y)}|\nabla^2v|^2
 \le C_L\int_{B_{2L}(y)}\bigl||\nabla v|^2-1\bigr|
       +C_L\lambda\longrightarrow0 .
\]
Also $\Delta(|\nabla v|^2-1)_+\ge-C\lambda$ weakly. The interior
mean-value inequality gives $|\nabla v|\le1+o(1)$ on $B_L(y)$,
uniformly in $\theta$ since the integral error is bounded by the
same Gram error. This gives the operator norm bound for $dF$.

These estimates give harmonic splitting maps on every fixed ball,
with errors tending to zero. For the splitting criterion and cutoff,
see \cite[Definition~4.10 and Theorems~4.11(1) and~4.13]{CJN21}.
For each integer $L\ge2$ apply the criterion on $B_{2L}(y)$
after dividing distances and $F$ by $L$. As the index tends to
infinity, the scaled curvature and Hessian errors still vanish
for fixed $L$. Require unit-ball error at most $L^{-4}$ before
returning to the original units of this blow-up. Even the
$O(L^{-2})$ center adjustment for unpointed comparisons gives
absolute error $O(L^{-1})$ on $B_L(y)$. Choose indices increasing
with $L$ to obtain such comparisons on exhausting balls.
The transverse slices have uniformly bounded packing numbers at
each fixed radius and separation, as in Lemma~\ref{prelim:fixed-window}.
Passing to a diagonal limit gives $\R^q\times W$. The slice $W$
is proper and geodesic since any minimizing segment in the limit
whose endpoints have the same Euclidean coordinate stays in that slice.
After rescaling, the centers of the bad balls lie within distance $5$
of the base point, and their radii belong to $[1/4,1]$. A subsequence
of these balls therefore converges to a ball in the product, contradicting
the fixed gap $\delta$.
\end{proof}

\begin{proposition}\label{reg:heterogeneous-capacity}
Fix $n,v_*,\sigma,\delta>0$ and $q=n-2$. There are $c_*,c_0,C>0$
depending only on these data, with $c_0<1$, for which the following
holds. Let $Z\subset B_R(x_0)$ be a nonempty finite set, and let
the balls $B_{h_z}(z)$, $z\in Z$, be pairwise disjoint. Suppose
$h_+=\max_{z\in Z} h_z\le c_0R$ and $\nu+\Lambda R^2\le c_*$.
For each $z\in Z$ assume
\[
 \HH^n(B_R(z))\ge v_*R^n,\qquad
 \mathcal V_{h_z/10}(z)\le1-\sigma,\qquad
 \mathcal V_{h_z/10}(z)-\mathcal V_{16R}(z)\le\nu.
\]
Suppose also that for each center there is a pair $(y_z,\rho_z)$ satisfying
\[
 d(z,y_z)\le5h_z,\qquad h_z/4\le\rho_z\le h_z,\qquad
 d_q(y_z,\rho_z)\ge\delta.
\]
Then
\begin{equation}\label{reg:heterogeneous-bound}
 \sum_z h_z^q\le\frac{CR^q}{1+\log(R/h_+)}.
\end{equation}
The conclusion still holds if $\mathcal V_{h_z/10}(z)$ is replaced
by $\Theta(z)$ in both inequalities. The non-splitting condition may
be imposed on the original balls themselves.
\end{proposition}
\begin{proof}
Monotonicity gives the assertion concerning $\Theta$. We prove the
positive-radius statement on smooth manifolds under the separation
condition $d(z,z')\ge\max(h_z,h_{z'})$ for $z\ne z'$. This allows
a margin when approximating disjoint balls in a limit space.

We first prove a local packing estimate. For $0<l\le u\le R$ and any $x$, each $l$-separated subset
$Z'\subset\{z\in Z\cap B_u(x):h_z\le l\}$ satisfies
\begin{equation}\label{reg:local-packing}
 \# Z'\le C(u/l)^q.
\end{equation}
To see this, first choose a sufficiently small upper bound for
$\Lambda R^2$ depending on $n,v_*,\sigma$. For each center in the
subset and each $t\in[l,u]$, monotonicity gives
$\mathcal V_t(z)\le1-\sigma$. By comparison we have
$\HH^n(B_t(z))\ge c(n)v_*t^n$. These two bounds imply
$d_{n-1}^{\mathrm{cone}}(z,t)\ge\eta(n,v_*,\sigma)>0$.
Indeed, if no such pair of thresholds existed, we could take
$\Lambda_i R_i^2\to0$ and symmetry errors tending to zero.
Rescaling by the corresponding $t_i$ and using the volume lower bound
gives a noncollapsed limit with a unit ball isometric to the unit
ball at the vertex of an $(n-1)$-symmetric cone. Here we use
homogeneity of the comparison cones as in Section~\ref{prelim:section}.
This cone is a tangent cone at the base point of the limit, hence
Euclidean by $S^{n-1}=S^{n-2}$. Volume convergence and
$\Lambda_i t_i^2\to0$ now contradict the density gap.

If the subset is nonempty, comparison from one of its centers gives
$\HH^n(B_u(x))\ge c(n)v_*u^n$. Since $q=n-2$, the gap just obtained
on $[l,u]$ is precisely the one required in \eqref{pack:count} with
$j=q$. This proves \eqref{reg:local-packing}.

Fix $c=c(n,v_*)\in(0,1/640)$ so small that
$C_n(640c)^n<v_*$, where $\HH^n(B_\rho(z))\le C_n\rho^n$ for
$0<\rho\le R$ by $\Lambda R^2\le1$. Put $r_0=cR$.
The lower bound at $R$ excludes exhaustion of the space by
$B_{640r_0}(z)$. For $r\le r_0$ and $s=8r$, a minimizing segment
from $z$ to an exterior point supplies a point at distance $40s$.
Moreover, $\Lambda s^2\le1$ and
$\HH^n(B_s(z))\ge c(n)v_*s^n$ by comparison. Thus
Lemma~\ref{reg:common-ball} applies at every such scale with a uniform
noncollapsing constant. Whenever $h_z\le r$,
\[
 [16s,32s]\subset [h_z/10,16R].
\]
The bound on $c_*$ will be decreased once more at the end of the
proof. We choose $c_0\le c/T$ after fixing the tree parameter $T$,
so that $h_z\le r_0/T$ for every center $z$.
Put $w_z=h_z^q$, $W(S)=\sum_{z\in S}w_z$, and define
\[
 P=\max_{\varnothing\ne S\subseteq Z}
 \frac{\sum_{\substack{z,y\in S\\z\ne y}}
            w_zw_y(r_0^{-q}+d(z,y)^{-q})}{W(S)}.
\]
Finiteness and separation of $Z$ make $P$ finite. We use this same
maximum over all subsets of $Z$ in every tree below, without assuming
a uniform bound on it.
If a cluster $S$ lies in a ball of radius $2r$ and $h_z\le r$ for every
center $z$ in $S$, then
\begin{equation}\label{reg:cluster-mass}
 W(S)/r^q\le C(1+P).
\end{equation}
To prove this, bound the off-diagonal part of $W(S)^2/r^q$ by $CPW(S)$
and the diagonal part by $W(S)$, since $w_z\le r^q$.

We organize the centers into a tree of cells. Fix a nonempty $S\subseteq Z$. Put $r_j=r_0B^{-j}$ with $B\ge4$
large. Choose a maximal $r_j$-separated net in $S$ at each level,
extending the preceding net. Each representative at level $j+1$
has a single nearest parent at level $j$, with ties resolved
arbitrarily. Stop at a level $J$ with $r_J<\min_{z\in S}h_z$.
By separation the last net is $S$. A cell $Q$ at level $j$ is
the set of centers descending from its representative $x_Q$, so
$Q\subset B_{2r_j}(x_Q)$ and the children partition $Q$.

Choose $T>1$ large after fixing $B$ and the constants of
Lemma~\ref{reg:gram-charge}. In $Q$ write
\[
 Q^{\rm act}=\{z\in Q:h_z\le r_j/T\},\qquad
 m_Q=W(Q^{\rm act}),\qquad D_Q=m_Q^2/r_j^q.
\]
For $j<J$ let $Q'\prec Q$ denote the immediate children and set
$e_Q=m_Q-\sum_{Q'\prec Q}m_{Q'}$. Once a center becomes inactive, it remains so.
All centers are active at level zero and none are active at level $J$, whence
$\sum_{j<J,Q}e_Q=W(S)$. Centers that become inactive at level $j+1$ have radii in
$(r_j/(BT),r_j/T]$ and mutual distances at least $r_j/(BT)$.
Doubling gives $e_Q\le C_{B,T}r_j^q$.
Discard cells with zero mass. If $e_Q\ge m_Q/10$, then
$D_Q\le100 C_{B,T}e_Q$. Among the other cells, if
$\sum_{Q'\prec Q}D_{Q'}\ge2D_Q$, then $D_Q$ is at most half the
sum of the energies of the child cells. Every remaining cell satisfies
\begin{equation}\label{reg:spread-mass}
 \sum_{Q'\prec Q}m_{Q'}^2<2m_Q^2/B^q,
\end{equation}
and loses less than one tenth of its mass.

For such a remaining cell, any $j'$ child cells contain at most
$m_Q\sqrt{2j'/B^q}$ still-active mass. Here and below
$A_z(r_j)$ is computed with $s=8r_j$. If the active centers with
$A_z(r_j)>a$ have mass at least $m_Q/4$,
\eqref{reg:cluster-mass} gives
\begin{equation}\label{reg:cell-cost}
 D_Q\le C(1+P)\sum_{z\in Q^{\rm act}}w_z A_z(r_j).
\end{equation}
Otherwise choose $q+1$ centers independently from
$Q^{\rm act}$ with probabilities $w_z/m_Q$. The gradients of the corresponding
potentials form the required $\alpha$-frame with probability bounded
away from zero. To
verify this, put $\alpha=B^{-1}$, choose $t\ll B^{-1}$ in
\eqref{reg:hilbert-distance}, and then choose $a>0$ so that the
error is at most $B^{-1}$. The $B^{-1}$-neighborhood of a
$j_*$-dimensional affine plane in a bounded Hilbert ball is covered by
$CB^{j_*}$ balls of radius $O(B^{-1})$ with centers in that
neighborhood. Equation~\eqref{reg:hilbert-distance} transfers this
cover to the centers with $A_z\le a$. Each transferred ball meets
only a bounded number of child cells. In fact its diameter is
$O(s/B)=O(r_{j+1})$ in the original metric, and the representatives
of these cells are $r_{j+1}$-separated and within $2r_{j+1}$ of
the ball. The bound on the number of neighboring representatives is
independent of $T$ and $B$. For $j_*<q$ the cover therefore meets
at most $CB^{j_*}$ children among centers with $A_z\le a$.
By \eqref{reg:spread-mass}, the mass in these children that remains
active at level $j+1$ is at most $m_Q\sqrt{2C/B}$. Choose $B$
so this is below $m_Q/4$.

At each draw exclude centers with $A_z>a$ and those becoming inactive
at the next level. Their masses are bounded by $m_Q/4$ and
$e_Q<m_Q/10$, respectively. After the first draw also exclude
the indicated neighborhood of the preceding affine span among the
remaining centers. Conditional on previous success, the next draw
succeeds with probability at least $1-1/4-1/10-1/4=2/5$.
The probability of success throughout is at least $(2/5)^{q+1}$.
After choosing $B$, fix $t$, $a$, and
the constants of Lemma~\ref{reg:gram-charge}, and take $T$ so large
that $(8T)^{-1}\le\varepsilon_*$. These choices are independent of
the centers and of the eventual smallness of $c_*$.

Fix any successful frame. Apply Lemma~\ref{reg:gram-charge} with
$\varepsilon=a_z=h_z/s$ to every $z\in Q^{\rm act}$, including
centers about to become inactive. Denote the resulting superlevel
set by $E_z$, the rescaled volume by $m$ and the distance by
$d_s=s^{-1}d$. Then
\[
 \omega=\sum_{z\in Q^{\rm act}} a_z^q\,\frac{m|_{E_z}}{m(E_z)},
 \qquad M=\omega(U)=m_Q/s^q.
\]
We claim that
\begin{equation}\label{reg:riesz-energy}
 \iint(1+d_s(x,y)^{-q})\,d\omega(x)d\omega(y)
 \le C(1+P)m_Q/s^q.
\end{equation}
Indeed, the constant kernel contributes $(m_Q/s^q)^2$, controlled
by \eqref{reg:cluster-mass}.
If $d_s(z,y)>4K\max(a_z,a_y)$, the two supports are separated by
at least half this distance. Otherwise suppose $a=a_z\ge a_y$,
interchanging the centers if necessary. Fix $v\in E_y$. Since
$E_z\subset B_{6Ka}(v)$, volume comparison on dyadic annuli gives
\[
 \int_{E_z}d_s(u,v)^{-q}\,dm(u)
 \le C\sum_{k\ge0}(2^{-k}a)^{n-q}\le Ca^{n-q}.
\]
Dividing by $m(E_z)\ge\gamma a^n$ before averaging in $v$ bounds
the double average by $Ca^{-q}$ independently of $a/a_y$ and of
overlap. For distinct centers this is at most $C d_s(z,y)^{-q}$,
since $d_s(z,y)\le4Ka$. For $z=y$
the resulting contribution is at most
$Ca_z^{-q}(w_z/s^q)^2=Cw_z/s^q$. For the off-diagonal terms, the two weights give
$s^{-2q}w_zw_y$ and the kernel contributes the factor $s^q$.
Their sum is bounded by
\[
 C s^{-q}\!\!\sum_{\substack{z,y\in Q^{\rm act}\\z\ne y}}
 \frac{w_zw_y}{d(z,y)^q}\le CPm_Q/s^q .
\]

The measure $\omega$ is supported in $B_{1/2}(x_Q)$ in normalized
units. For $x$ there, telescope the averages of $W_{ij}$ on balls
centered at $x$ of radii $2^{-k}/8$, $k\ge0$. The $L^1$ Poincar\'e
inequality bounds the difference at successive radii $\rho,\rho/2$
by $C\rho^{1-n}\int_{B_{2\rho}(x)}|\nabla W_{ij}|\,dm$.
All these doubled balls lie in $U$. Summing the geometric coefficients
for $2\rho\ge d_s(x,u)$ and bounding the first average gives
\[
 |W_{ij}(x)|\le C\int_U\bigl(|W_{ij}(u)|
       +d_s(x,u)^{1-n}|\nabla W_{ij}(u)|\bigr)\,d\Vol(u).
\]
For $D=d_s(x,y)>0$, the integral on $U$ of the product of the
two singular kernels is at most $CD^{2-n}$. Indeed, on each
$D/2$-ball about one pole its kernel has integral at most $CD$
and the other kernel is bounded by $CD^{1-n}$. On the remainder,
group points by dyadic distance $2^jD$ to the nearer pole,
$j\ge-1$. Each group contributes at most $C(2^jD)^{2-n}$ by
volume comparison, summable since $n>2$. The diagonal has zero
$\omega\otimes\omega$ measure by absolute continuity.
Fubini and Cauchy--Schwarz therefore give
\[
 \left(\int\max_{ij}|W_{ij}|\,d\omega\right)^2
 \le C\sum_{ij}\|W_{ij}\|_{W^{1,2}}^2
        \iint(1+d_s(x,y)^{2-n})\,d\omega(x)d\omega(y).
\]
The left-hand side is at least $\gamma^2 M^2$. For each successful
frame, \eqref{reg:gram-energy} and \eqref{reg:riesz-energy} thus give
$\gamma^2 M^2\le C(1+P)M\sum_{i=0}^q A_{z_i}(r_j)$.
The frame-dependent measure has disappeared from this inequality.
Writing $\mathcal F$ for success, nonnegativity gives
\[
 \Pr(\mathcal F)\gamma^2 M^2
 \le C(1+P)M\,\mathbb E\!\left[
       \mathbf 1_{\mathcal F}\sum_{i=0}^q A_{z_i}(r_j)\right]
 \le C(1+P)M\,\frac{q+1}{m_Q}
        \sum_{z\in Q^{\rm act}} w_z A_z(r_j).
\]
Here the last estimate uses the unconditional sampling law.
The lower bound for $\Pr(\mathcal F)$ gives
\[
 \frac{m_Q^2}{s^q}
 \le C(1+P)\sum_{z\in Q^{\rm act}} w_z A_z(r_j).
\]
As $s=8r_j$, this proves \eqref{reg:cell-cost}.

To sum the energies over the tree, put $\mathcal D(S)=\sum_{j,Q}D_Q$. Each child has only one parent.
The cells whose energies we bounded in terms of those of their
children therefore contribute at most $\mathcal D(S)/2$ to the sum.
The cells for which we used the bound in terms of $e_Q$ contribute
at most $CW(S)$. Each active center belongs to exactly one cell
at its level, and its scale intervals $[128r_j,256r_j]$ are disjoint for
$B\ge4$. By monotonicity and the endpoint assumption,
\[
 \sum_{j:\,h_z\le r_j/T} A_z(r_j)
 \le \nu+64\Lambda\sum_{j\ge0} r_j^2\le \nu+C\Lambda R^2.
\]
Summing \eqref{reg:cell-cost} over the remaining cells and absorbing
$\mathcal D(S)/2$ gives
\begin{equation}\label{reg:tree-energy}
 \sum_{j,Q}D_Q\le CW(S)\{1+(1+P)(\nu+\Lambda R^2)\}.
\end{equation}
For the reverse estimate, take a pair of distinct centers in $S$ at
distance $D\le r_0/(2T)$. Use the unique level with
$r_{j+1}<2TD\le r_j$, which exists since
$D\ge\max(h_z,h_y)>r_J$. Both centers are active and their
representatives have distance at most $5r_j$. Moreover,
$D^{-q}\le(2BT)^q r_j^{-q}$. Each representative has a bounded
number of such neighbors by separation. Grouping pairs by their
two cells and using $2m_Qm_{Q'}\le m_Q^2+m_{Q'}^2$ bounds their
total contribution at level $j$ by $C\sum_Q D_Q$. This includes
pairs belonging to one cell. For $D>r_0/(2T)$ the kernel is
bounded by $Cr_0^{-q}$. Since every center is initially active and the
number of top cells is bounded by doubling, the far pairs and the
constant kernel together contribute at most
$Cr_0^{-q}W(S)^2\le C\sum_{Q\text{ at level }0}D_Q$.
Consequently the numerator in the definition of $P$ for $S$ is
bounded by $C\mathcal D(S)$. In particular, build the tree on a subset
attaining $P$ and divide \eqref{reg:tree-energy} by $W(S)>0$.
The constants are independent of $S$ and the tree depth, so
\[
 P\le C_1+C_2(\nu+\Lambda R^2)(1+P).
\]
With $B,T$ fixed and $c_0\le c/T$, take $c_*<1/(2C_2)$.
Then $P\le2C_1+1$ and $\mathcal D(S)\le CW(S)$ for every $S$.

Finally take $S=Z$. At every level with $r_j\ge Th_+$ all centers
are active. The representatives are $r_j$-separated members of $Z$
with radii at most $r_j$. Equation~\eqref{reg:local-packing} with
$u=R$ and $l=r_j$ bounds their number by $C(R/r_j)^q$.
Cauchy--Schwarz gives $\sum_QD_Q\ge cW(Z)^2/R^q$ at each such level.
There are $L=1+\lfloor\log_B(r_0/(Th_+))\rfloor$ such levels.
Since $r_0=cR$ and $h_+\le cR/T$, we have $L\ge1$ and
$1+\log(R/h_+)\le(1+\log(T/c)+\log B)L$. Comparing the sum with
$\mathcal D(Z)\le CW(Z)$ proves \eqref{reg:heterogeneous-bound}
on smooth manifolds.

To pass to the limit, apply the smooth estimate with $v_*/2$, $\sigma/2$, and $\delta/2$.
Keep its $c_0$ and halve its defect threshold $c_*$ for the limit
statement. For a fixed finite configuration choose points on the approximating
manifolds converging to $x_0,z,y_z$, respectively. Keep all radii
fixed. If necessary, move the last point a distance $o(1)$ along a
minimizing segment toward the second to ensure that their distance
is at most $5h_z$. The open balls in the limit are disjoint,
so $d(z,z')\ge h_z+h_{z'}$. The margin $\min(h_z,h_{z'})$ ensures
separation simultaneously for all pairs for large indices.
Volume convergence at the fixed positive radii $R,h_z/10,16R$
gives the volume bounds with the reduced constants and
\[
 \nu_i=\max_{z\in Z}\bigl(\mathcal V^i_{h_z/10}(z_i)
                         -\mathcal V^i_{16R}(z_i)\bigr)\le\nu+o(1).
\]
The reserved margin in $c_*$ absorbs this error. Convergence of
the pointed balls of radius $\rho_z$ ensures that the
non-splitting condition holds with the smaller threshold. The estimate on the approximations thus gives
the same bound for the original radii in the limit. Applying it with
$Z=F$, $y_z=z$, and $\rho_z=h_z$ gives \eqref{intro:heterogeneous}.
\end{proof}

\begin{corollary}\label{reg:equal-capacity}
Fix $q=n-2$, $v_*,\sigma,\delta>0$ and let $0<h\le R$.
Let $Z\subset B_R(x_0)$ be a finite set of $N_h$ centers with
pairwise disjoint balls $B_h(z)$. At each center assume
\[
 \HH^n(B_R(z))\ge v_*R^n,\qquad \mathcal V_{h/10}(z)\le1-\sigma,
 \qquad \mathcal V_{h/10}(z)-\mathcal V_{16R}(z)\le\nu.
\]
Suppose $\nu+\Lambda R^2\le c_*$ as in
Proposition~\ref{reg:heterogeneous-capacity}. For each $z$ assume that there are
a point and a radius satisfying $d(z,y_z)\le5h$, $\rho_z\in[h/4,h]$, and
$d_q(y_z,\rho_z)\ge\delta$. Then
\[
 N_h\le\frac{C(R/h)^{n-2}}{1+\log(R/h)}.
\]
The same bound holds if the disjoint balls are $B_{r_z}(z)$ with
$h/2<r_z\le h$. In particular, one may take $y_z=z$ and $\rho_z=r_z$.
\end{corollary}
\begin{proof}
For disjoint radius-$h$ balls and $h\le c_0R$, apply
Proposition~\ref{reg:heterogeneous-capacity} with $h_z=h$ and divide
by $h^q$. If $c_0R<h\le R$, volume comparison gives
$N_h\le C(R/h)^n$. On $1\le R/h<1/c_0$ this implies the asserted
estimate after increasing $C$.

In the last assertion the centers are $h$-separated. Join centers
at distance less than $2h$. Doubling gives a uniform bound on the
degree, so a bounded number of colors suffices. In each color class
the radius-$h$ balls are disjoint. Apply the preceding estimate to
each class with the same lower endpoint $h/10$ for the volume ratios
and the same bad balls, then sum the bounds.
\end{proof}

\begin{proposition}\label{reg:gauge-zero}
Let $q=n-2$, and let $\Phi\ge1$ be eventually nondecreasing. Suppose
$g(r)=r^q\Phi(\log(1/r))$ is a Hausdorff gauge near zero. If
\[
 \int_1^\infty\frac{\Phi(u)}{u^2}\,du<\infty,
\]
then $\HH^g(M_q)=0$.
\end{proposition}
\begin{proof}
At each mixed point the density is strictly less than one, and the
splitting error exceeds a fixed positive threshold at arbitrarily
small radii. Cover the mixed set by countably many bounded pieces
so that the threshold and the density gap are uniform on each piece. On each bounded region,
\eqref{intro:setting} and comparison give a uniform $v_*>0$ at all
sufficiently small scales. Fix the constants of
Proposition~\ref{reg:heterogeneous-capacity} for these data.
Subdivide using dyadic $R$ small enough that
$\Theta(z)-\mathcal V_{16R}(z)+\Lambda R^2\le c_*$ and
$\HH^n(B_R(z))\ge v_*R^n$ on the piece, and cover it by countably
many balls of radius $R$. Fix one resulting piece $E$ in one such
ball, using the common bound $\nu=c_*-\Lambda R^2$.

Group its bad balls of sufficiently small radius by
$2^j\le\log(R/h)<2^{j+1}$. From all balls in one group choose a
disjoint subfamily whose fivefold enlargements cover their union.
Skip empty groups and start so far out that $Re^{-2^j}\le c_0 R$.
Each chosen family is finite, since its group
has a positive lower radius in a bounded region. Its largest radius is
at most $Re^{-2^j}$. Proposition~\ref{reg:heterogeneous-capacity} bounds
the sum of $h^q$ by $CR^q2^{-j}$. For large $j$ the cost of each
enlarged ball is at most $g(10h)\le10^q h^q\Phi(2^{j+2})$, since
$\log(1/(10h))=\log(R/h)+\log(1/(10R))$. Each point of $E$ belongs
to infinitely many group covers, so for large $J$ their union
over $j\ge J$ covers $E$ with diameters at most $10Re^{-2^J}$.
Monotonicity of $\Phi$ gives
\[
 \HH^g_{10Re^{-2^J}}(E)
 \le CR^q\sum_{j\ge J}2^{-j}\Phi(2^{j+2})
 \le 8CR^q\int_{2^{J+2}}^\infty\frac{\Phi(u)}{u^2}\,du
 \longrightarrow0,
\]
by integrating over $[2^{j+2},2^{j+3}]$ for each $j$. Take the
countable union of pieces.
\end{proof}

\begin{corollary}\label{reg:all-rank-gauge}
Under the gauge hypotheses of Proposition~\ref{reg:gauge-zero}, put
$p=n-2$ and $g(r)=r^p\Phi(\log(1/r))$. Then
$\HH^g(M_q)=0$ for every $1\le q\le p$.
\end{corollary}
\begin{proof}
There is a set inclusion
\[
 M_q\subset S^{p-1}\cup M_p.
\]
Indeed, a point outside $S^{p-1}$ has a tangent cone splitting
$\R^p$. If it also belongs to $M_q$, it has a tangent cone
which fails to split $\R^q$, and hence fails to split
$\R^p$. Such a point belongs to $M_p$.
Monotonicity of $\Phi$ gives
\[
 \frac{\Phi(u)}{2u}
 \le\int_u^{2u}\frac{\Phi(t)}{t^2}\,dt\longrightarrow0.
\]
Consequently $g(r)=o(r^{p-\varepsilon})$ for every $\varepsilon>0$.
Choose $0<\varepsilon<1$. Since $\dimH S^{p-1}\le p-1$,
$\HH^g(S^{p-1})=0$. Proposition~\ref{reg:gauge-zero} treats $M_p$,
and the inclusion proves the assertion.
\end{proof}
% ----- end of sections/sec3_regularity -----
% ----- sections/sec4_three_dimensional -----
\section{Interpolating tangent cones and Hausdorff gauges in dimension three}
\label{sec:three}

The two tangent cones in \eqref{intro:two-cones} for $n=3$ occur on
the one-dimensional set $E$ constructed in
\cite[Theorem~1.1, Propositions~6.1 and~7.1]{HHL}. We study the
intermediate tangent cones and the frequency of bad scales on this
same set. We then allow the parameters of the construction to vary
to determine which gauges can give positive measure.

We use the rows of caps in \cite[Lemma~2.1 and Proposition~3.1]{HHL}.
At generation $i$ there are $m_i$ caps in each row, spaced by
$l_i=(16m_i)^{-1}$ in the units of the row. The parameters in
\cite[(4.1)]{HHL} are
\begin{equation}\label{three:parameters}
 J_i=128\log i,\qquad b_i=i^{-2},\qquad m_i=\lceil e^{i^{16}}\rceil.
\end{equation}
For the gauge problem we call a sequence admissible if, after
discarding finitely many terms, it satisfies
\begin{equation}\label{three:budget}
 \begin{gathered}
  0<b_i\le b_0,\quad J_i\ge2,\quad \varepsilon_i=e^{-J_i}\le b_i^2,\quad
  m_i\in\mathbb N,\quad m_i\ge m_*,\\
  T_i=C_0(J_i+J_i^2)/b_i,\quad
  \tau_i=\varepsilon_i[1+\log(2/(\varepsilon_i l_i))],\quad
  \sum_i(b_i+\tau_i)<\infty.
 \end{gathered}
\end{equation}
Here $T_i$ is the logarithmic length of each neck, and $m_*\ge2$ is fixed
large enough for \cite[Proposition~3.1]{HHL}.
In particular, $m_i$ need not tend to infinity. We start at $i_0$
large enough that the tail sum is sufficiently small. Since $b_i\to0$
and $\varepsilon_i\le b_i^2$, we have $J_i\to\infty$. Both
$\varepsilon_i$ and $\tau_i$ are uniformly small on this tail.
The choice \eqref{three:parameters} is admissible.

We record why the estimates in \cite[Sections~4--5]{HHL} extend to
\eqref{three:budget}. In the notation of \cite[(4.2)--(4.4)]{HHL}, put
\[
 \pi_i=1-2\varepsilon_i+2b_i,\quad
 \gamma_i=C_*\tau_i,\quad
 \kappa_i=(1-\gamma_i)(1-2\varepsilon_i+b_i\varepsilon_i^2).
\]
The constant $C_*$ is fixed in the local construction. Since
$\gamma_i\le1/4$, we can attach the reverse neck. Matching the
derivatives of the round sphere radii at the seams gives
\begin{equation}\label{three:slope-match}
 \sqrt{a_i}\,[\kappa_i-b_i(2-\varepsilon_i^2)]
       =\sqrt{a_{i-1}}\,\pi_{i-1}\qquad(i>i_0).
\end{equation}
Starting at $a_{i_0}=1/4$, we have
$1\le a_i/a_{i-1}\le1+C(b_{i-1}+b_i+\tau_i)$.
Thus $a_i\uparrow a_\infty\le1/2$ after increasing $i_0$, as required
for the uniform estimates of \cite{HHL}.

Let $S_i$ be the scale of a row, $d_i$ the spacing, $h_i$ the radius
at which the forward neck begins, and $t_i$ the excision radius. Put
\[
 d_i=S_il_i,\qquad h_i=d_i e^{-2T_i},\qquad
 t_i=\varepsilon_i h_i,\qquad N_i=\prod_{j=i_0}^i m_j.
\]
On the round collar $\varepsilon_i^2h_i\le r\le h_i$ the sphere
radius is $\sqrt{a_i}(\pi_i r+c_i)$ with
$0\le c_i\le C\varepsilon_i^2h_i$. At $t_i$ this is comparable to
$t_i$, whereas the terminal sphere radius of the next reverse neck
in its own units is comparable to $e^{T_{i+1}}$. Matching radii as
in \cite[Proposition~4.1]{HHL} therefore gives
\begin{equation}\label{three:scales}
 S_{i+1}\asymp t_i e^{-T_{i+1}},\qquad
 \frac{N_{i+1}t_{i+1}}{N_it_i}
 \asymp\varepsilon_{i+1}e^{-3T_{i+1}}.
\end{equation}
The second relation follows from $m_{i+1}l_{i+1}=1/16$.
As in \cite[Proposition~4.1]{HHL}, each finite stage is a smooth
metric on $S^3$ with nonnegative Ricci curvature.
The bound $Ct_i$ on the diameter of a single replacement in
\cite[Section~5]{HHL} is uniform in the number of
caps. Collapse each closed surgery site to its own point. The
quotient length metric is unchanged, since exterior curves have the
same lengths and jumps within a site are free. From a nearly minimizing
quotient chain delete loops between visits to the same collapsed point.
Lifting to either space with prescribed endpoints costs at most $Ct_i$
per site. Thus pairing equal quotient images gives distortion at most
$CN_it_i$ (cf.\ \cite[Lemma~5.1]{HHL} and \eqref{high:distance} below).
Within one site the intrinsic diameter at every later stage is at most
\[
 Ct_i+C\sum_{j>i}(N_j/N_i)t_j\le C't_i.
\]
Apply the same argument in the intrinsic length metric, counting
only the $N_j/N_i$ surgeries in that site at stage $j$.
By \eqref{three:scales}
the total distortions are summable. A fixed open subset of the
outer cap has positive volume, so the resulting diameter bound
and volume comparison ensure noncollapsing.

We describe a common realization of all the markings that will also
be used in Section~\ref{high:section}. Write $X_i$ for stage $i$ and
$\mathcal R_i$ for the closed relation of having the same image
after collapsing each closed replacement region to its own point
on both sides of a surgery. Both projections are onto. Put
\[
 \Omega=\{(y_i)\in\textstyle\prod_{i\ge i_0}X_i:
              (y_i,y_{i+1})\in\mathcal R_i\ \text{for every }i\}.
\]
This closed subset of a compact product projects onto every $X_i$,
since any one entry can be extended in both directions. The functions
$(y,z)\mapsto d_{X_i}(y_i,z_i)$ converge uniformly on $\Omega^2$
to a continuous pseudometric. Its metric quotient $X$ is compact,
and $\{(y_i,[y]):y\in\Omega\}$ is a correspondence of distortion
tending to zero. In particular $X$ is geodesic, by passing midpoints
to the limit. The terminal centers $o_i(\alpha)$ along any infinite
address $\alpha$ form such a sequence. Write $x_\alpha$ for its
class and $E$ for the set of these classes. Agreement through level
$i$ gives distance at most $Ct_i$ by the single-site diameter bound,
and first disagreement at $j$ gives distance at least $cd_j$ by
the unchanged annuli at every subsequent stage. Thus the map from
the compact address space is a homeomorphism onto $E$.

For the local estimates below we work at arbitrary finite depth
$N>i$, marking $o_N(\alpha)$, and first let $N\to\infty$ with
$i$ and the comparison radii fixed. In restricting a correspondence
to closed balls about paired centers, retain pairs having at least
one entry in its ball. Move each exterior entry to the boundary
along a minimizing segment to its center. The overshoot is at most
the distortion on the retained pairs, so this costs at most twice
that distortion and preserves coverage on both sides.

\begin{remark}\label{three:positive-ricci}
For \eqref{three:parameters}, the two limits at scales $h_i$ and $d_i$
and the equality $\dimH E=1$ are proved in
\cite[Propositions~6.1 and 7.1]{HHL}. Together with
\eqref{intro:classical-bound} and \cite[Corollary~8.1]{HHL} this
proves Theorem~\ref{theorem:A} for $n=3$. The same short-time Ricci
flow argument applies under \eqref{three:budget}. The outer cap has
positive Ricci curvature on an open set, and the time at each stage
can be chosen arbitrarily small \cite{Hamilton86,HHL}. Pullback by
any initial isometry gives a flow with the same initial metric.
Short-time uniqueness \cite[\S5]{Hamilton82} therefore preserves the
semifree circle action and the meridian reflection. The reflection
reverses the circle coordinate
and fixes the meridian, so the mixed terms with that coordinate
still vanish.
\end{remark}

\begin{proposition}\label{three:intermediate-cones}
Let $a=a_\infty$. For $a\le B\le1$ let $Z_B$ be the metric completion
of $(0,\pi)\times(\R/2\pi\mathbb Z)$ with metric
\begin{equation}\label{three:link-family}
 h_B=\frac aB\bigl(d\theta^2+B^2\sin^2\theta\,d\vartheta^2\bigr).
\end{equation}
For the construction with \eqref{three:parameters}, and more generally
under \eqref{three:budget}, each $C(Z_B)$ is a tangent cone at every
$x\in E$ along a sequence of radii independent of $x$. These pointed
cones vary continuously with $B$ and are pairwise nonisometric. The
endpoints $B=1$ and $B=a$ give the round and split cones in
\eqref{intro:two-cones}, respectively. For $B>a$ the cone contains no line.
\end{proposition}

\begin{proof}
We use the explicit path of links in the proof of
\cite[Lemma~2.1]{HHL}. Suppress the index on the profiles and write
$\xi=-\cos\theta$, $t=1-\xi^2$. The link metric and its profiles
in \cite[(2.1)--(2.2)]{HHL} are
\[
 h_{\mathcal P}=a_i\bigl(\mathcal P^{-1}d\xi^2+\mathcal P\,d\vartheta^2\bigr),
 \qquad
 \mathcal P_w=a_i t+(1-a_i)\frac{tw}{w+t}.
\]
Put $\mathcal P^-=t$, $\mathcal P^+=\mathcal P_{\varepsilon_i^2}$.
Integration gives
\begin{equation}\label{three:profile-integral}
 \mathcal P_\diamond
 =\frac{t}{2}+\frac1{4J_i}\int_{\varepsilon_i^2}^1
                    \mathcal P_w\,\frac{dw}{w}
 =\frac{1+a_i}{2}\,t+
 \frac{(1-a_i)t}{4J_i}\log\frac{1+t}{\varepsilon_i^2+t}.
\end{equation}
On every closed band away from the poles, the three profiles
$\mathcal P^-,\mathcal P_\diamond,\mathcal P^+$ divided by $t$ thus
converge uniformly to $1,B_*=(1+a)/2,a$, respectively.

In the forward neck write $s=\log(r/h_i)$,
$T_{1,i}=C_0J_i/b_i$, and $T_{2,i}=C_0J_i^2/b_i$.
On the first interval the profile interpolates linearly from
$\mathcal P^-$ to $\mathcal P_\diamond$ with a fixed smooth cutoff
in $s/T_{1,i}$, constant near both ends. On the second it is
\[
 \mathcal P_i(s)=\mathcal P^++\beta_i(s)(\mathcal P_\diamond-\mathcal P^+),
 \qquad
 \beta_i(s)=\exp\!\left(-2J_i\zeta\left(\frac{s-T_{1,i}}{T_{2,i}}\right)\right),
\]
where $\zeta$ increases from zero to one and is constant near both
ends. Since $a_i t\le\mathcal P_i\le t$, these formulas give
\[
 \sup_{0<\theta<\pi}|\partial_s\log\mathcal P_i(s)|
 \le C(T_{1,i}^{-1}+J_i/T_{2,i})=o(1).
\]
Choose $s_i$ so that $\mathcal P_i(s_i)/t\to B$ on each closed
band and both $s_i$ and $T_i-s_i$ tend to infinity.
For $B_*\le B\le1$ take a fixed interior fraction of the first
interval at which the cutoff equals $2(1-B)/(1-a)$.
For $a<B<B_*$ take $\beta_i(s_i)=(B-a)/(B_*-a)$.
The constant end intervals of the cutoff ensure that the distances
to both ends of the second interval tend to infinity. For $B=a$ take a fixed interior fraction of the
second interval with $\zeta>0$. These choices remain valid even when
$m_i$ is bounded. The radii $R_i=h_i e^{s_i}\le d_i e^{-T_i}$ tend to zero
and are the same for all addresses.

Fix $L\ge1$ and $0<\eta<1$. On $\eta R_i\le r\le4LR_i$ the metric
is $dr^2+A_i(r)^2h_{\mathcal P_i(s)}$. The slopes in
\cite[Lemma~2.1]{HHL} and the bound on the affine intercept give
\[
 \left|A_i(r)/r-1\right|
 \le C\left(b_i+\varepsilon_i+\varepsilon_i^2 h_i/r\right)=o(1).
\]
The bound on the logarithmic derivative now compares the rescaled
metric to the cone with link $h_{\mathcal P_i(s_i)}$ within factors
$1+o(1)$, uniformly up to the poles. The links converge to $Z_B$.
Indeed, the metrics converge uniformly on each band
$[\delta,\pi-\delta]$, and each complementary cap has diameter
at most $2\delta$ by meridian travel through its pole. Collapsing
the two caps separately changes distances by at most $4\delta$.
The cone cosine law then gives convergence on bounded balls.

The region inside $\eta R_i$ has intrinsic diameter at most
$2\eta R_i+Ct_i$ by radial travel and the descendant diameter bound.
Collapsing it changes scaled distances by $O(\eta+t_i/R_i)$.
A minimizing path between points of the $LR_i$-ball cannot leave
$r\le4LR_i$ and return, since that would require length at least
$6LR_i-O(t_i)$, while a path through the base point has length
at most $2LR_i$. The same comparison holds on the model cone.
Thus the annular estimates control ambient distances. Moving points
just beyond the ball boundary inward along minimizing segments and
letting $i\to\infty$ and then $\eta\downarrow0$ proves the asserted
pointed convergence.

The metric in \eqref{three:link-family} depends continuously on
$B$ in the sense of bi-Lipschitz comparison. The poles have distance
$\pi\sqrt{a/B}$, and the two routes between any pair of points
through the respective poles have lengths summing to
$2\pi\sqrt{a/B}$. Hence $\diam Z_B=\pi\sqrt{a/B}$.
The cone cosine law recovers the link metric from the pointed cone,
so the cones are pairwise nonisometric. For $B>a$ the diameter is
less than $\pi$, excluding a line. At $B=a$ the link is the spherical
suspension of $S^1_{2\pi a}$. All links have area $4\pi a$.
\end{proof}

We first give a local comparison that is uniform over the depth of
the construction. Write $Y_i=\R\times C(S^1_{2\pi a_i})$ and let
$o$ lie on its axis. For $x\in E$ and $d_i\le r\le c_*S_i$, with
$c_*>0$ fixed and sufficiently small, we claim that
\begin{equation}\label{three:cell-comparison}
 d_{\pGH}\bigl((\overline B_r(x),r^{-1}d,x),(\overline B_1(o),d_{Y_i},o)\bigr)
 \le C\bigl(\varepsilon_i+\tau_i+e^{-T_i}+t_i/d_i\bigr).
\end{equation}
Before subsequent insertions the first three terms suffice by
\cite[Proposition~3.1(3)]{HHL}. To control the effect of the
insertions, use the planar coordinates on the central part of the
row from the proof of that proposition. On the unchanged annulus of
radii $d_i/10$ and $d_i/5$ around each child, multiply the displacement
from its center by a smooth radial cutoff that is zero on the inner
boundary and one on the outer boundary. Extend the coordinates by the
center values inside. The resulting map is uniformly Lipschitz there
and throughout the central region. Indeed, outside the inner disks
the base metric is uniformly comparable to the Euclidean metric, and
the cutoff derivative $O(1/d_i)$ multiplies a displacement $O(d_i)$.
Consecutive children have axial coordinates differing by $d_i$.
Leaving the central region from the row requires length at least
$cS_i$, since the row is a fixed positive distance from the boundary
in units of $S_i$.

Consequently, for the stated range of radii, comparison paths of
length at most $10r$ from the base point stay in this region and can meet
at most $C(1+r/d_i)$ distinct replacement sites. This also holds
after collapsing each site to a point, since the modified coordinates
are constant there. Remove repeated visits to a collapsed point
before lifting a path. The intrinsic diameter bound then gives
distortion at most $C(1+r/d_i)t_i$ between the original row and any
later stage, including the displacement of the base point. We move points
just outside the compared balls inward along minimizing segments,
divide by $r$, and pass to the limit to obtain
\eqref{three:cell-comparison}.

We now specialize to \eqref{three:parameters}. In this case
\cite[Proposition~6.1]{HHL} gives the round tangent cone along $h_i$
and the split tangent cone along $d_i$ for every address.

The right-hand side of \eqref{three:cell-comparison} tends to zero
uniformly for $d_i\le r\le c_*S_i$, since $t_i/d_i=
\varepsilon_i e^{-2T_i}$. Fix any non-splitting threshold. Beyond a
finite initial segment, a bad dyadic shell must meet a gap
$(c_*S_{j+1},d_j)$ between those intervals. The logarithmic
length of this gap is $2T_j+J_j+T_{j+1}+O(1)$ by
\eqref{three:scales}. Counting boundary shells adds at most
two per gap. Up to any cutoff scale in $[c_*S_{i+1},c_*S_i]$,
the number of bad shells is at most
$C+C\sum_{j=i_0}^{i+1}(1+T_j+J_j)$, while the total number of
shells is at least $c\sum_{j=i_0}^{i-1}\log m_j$ for large $i$.
The ratio tends to zero by \eqref{three:parameters}, including
at cutoffs in a partially traversed gap. Hence the upper bad-shell
frequency vanishes at every point of $E$.

To identify the stopping intervals,
let $\beta_*>0$ be the distance from the unit ball of the round tangent cone
to the family of unit balls in products with a Euclidean line. Fix $0<2\delta<\beta_*$
and any $K\ge1$, then choose $0<\kappa<\delta/(4K)$ as in
\eqref{reg:stopping-times}. For $x\in E$ set
\[
 S_i^*=c_*S_i,\qquad H_i=H_x(S_i^*),\qquad G_i=G_x(S_i^*),
 \qquad j_i=\log(S_i^*/H_i),\quad k_i=\log(H_i/G_i).
\]
For large $i$, \eqref{three:cell-comparison} at generations $i$ and
$i+1$ gives $d_1(x,r)<\kappa$ on $[d_i,S_i^*]$ and at $r=S_{i+1}^*$.
Thus $S_i^*$ is admissible. Convergence to the round tangent cone gives
$d_1(x,h_i)\ge\delta$, so $h_i\le H_i\le d_i$. By \eqref{three:scales},
$S_{i+1}^*<h_i$, hence $G_i\ge S_{i+1}^*=c_*S_{i+1}$. It follows that
\[
 j_i\ge\log(c_*S_i/d_i)\ge c i^{16},\qquad
 k_i\le\log(d_i/(c_*S_{i+1}))
          =O(T_i+J_i+T_{i+1}),\qquad k_i/j_i\longrightarrow0.
\]
In particular, $j_i\to\infty$. Membership in $E_\lambda$ would require
$k_i\ge\lambda j_i-\log C_x$ at these admissible scales, which
contradicts $k_i/j_i\to0$ for every $\lambda>0$.
Thus the mixed set contains a one-dimensional subset on which the upper
frequency of bad shells vanishes and recovery is fast.

For \eqref{three:parameters}, the measure of $E$ vanishes for every
gauge $r(1+\log(1/r))^A$, $A\ge0$, by \cite[Proposition~7.1]{HHL}.
We now return to the general sequences in \eqref{three:budget}.
Proposition~\ref{three:intermediate-cones} gives $E\subset M_1$
even when the numbers of children stay bounded. To decide positivity
for larger gauges, we need estimates at all radii between successive
row scales.

\begin{lemma}\label{three:tree-gauge}
Let $g$ be a continuous nondecreasing gauge near zero, with
$g(r)/r$ nonincreasing as $r$ increases. For every tree constructed
with \eqref{three:budget},
\begin{equation}\label{three:gauge-liminf}
 c\liminf_i N_{i-1}g(S_i)
       \le\HH^g(E)
       \le C\liminf_i N_{i-1}g(S_i).
\end{equation}
The constants depend on the uniform geometric comparison constants.
\end{lemma}
\begin{proof}
The descendants of each generation-$(i-1)$ address lie in a central
row of diameter $CS_i$. Later replacements change this bound by at
most $C\sum_{j\ge i}(N_j/N_{i-1})t_j=O(m_it_i)=o(S_i)$.
There are $N_{i-1}$ such addresses, and the gauge assumptions imply
$g(CS_i)\le\max(C,1)g(S_i)$. These covers prove the upper bound.

For the lower bound, use the equal-weight probability measure.
In each generation-$i$ row use the modified axial coordinate
constructed in the proof of \eqref{three:cell-comparison}.
It is constant on the descendants of a single child, and its
values on consecutive children differ by $d_i$ in physical units.
For paths staying in the central region, its variation is bounded
by $C$ times the path length, independently of subsequent insertions.
Any path from the row leaving a larger central region has length at least $cS_i$. Thus for
$2r<cS_i$ a ball of radius $r$ meets at most $C(1+r/d_i)$ children
of one parent. For $2r\ge cS_i$ the same bound follows from the
total number $m_i=S_i/(16d_i)$. A ball of radius at most $S_i$
meets only a bounded number of parents by their separation at
scale $d_{i-1}$.
It follows that
\begin{equation}\label{three:mass-bounds}
 \mu_E(B_r)\le C/N_i\quad(S_{i+1}\le r\le d_i),\qquad
 \mu_E(B_r)\le Cr/(d_iN_i)\quad(d_i\le r\le S_i).
\end{equation}
Choose $i_1$ and put
$D=\inf_{i\ge i_1}N_{i-1}g(S_i)$.
If $D>0$, the first estimate gives
$\mu_E(B_r)\le Cg(S_{i+1})/D\le Cg(r)/D$.
Since $d_iN_i=S_iN_{i-1}/16$, the second estimate and the monotonicity
of $g(r)/r$ give the same bound.
The mass distribution principle yields
$\HH^g(E)\ge cD$. Letting $i_1\to\infty$ proves the lower
bound, including the case when the liminf is infinite.
\end{proof}

\begin{proposition}\label{three:gauge-budget}
Let $\mathcal L\ge1$ be eventually nondecreasing and satisfy
$\mathcal L(2x)\le C_{\mathcal L}\mathcal L(x)$. Assume that
\[
 g_{\mathcal L}(r)=r\exp\bigl(x^2\mathcal L(x)\bigr),
 \qquad x=\log\log(1/r),
\]
is a continuous nondecreasing gauge near zero. Among the admissible
sequences in \eqref{three:budget}, one can obtain
$\HH^{g_{\mathcal L}}(E)>0$ if and only if
\begin{equation}\label{three:gauge-integral}
 \int^\infty\frac{dx}{x\mathcal L(x)}<\infty.
\end{equation}
If this integral converges, the parameters can give infinite measure.
\end{proposition}
\begin{proof}
Set $v_i=\log N_i$, $x_i=\log(e+v_i)$,
$u_i=\log(1/S_{i+1})$, and $D_i=u_i-v_i$.
The scale recurrence and $t_i=S_i(16m_i)^{-1}e^{-2T_i-J_i}$ give
\begin{equation}\label{three:deficit-recurrence}
 D_i-D_{i-1}=2T_i+J_i+T_{i+1}+O(1).
\end{equation}
The error is bounded independently of the generation.
After discarding initial terms, $D_i$ is increasing.

Suppose first that the measure is positive.
Lemma~\ref{three:tree-gauge} gives
$D_i\le(\log u_i)^2\mathcal L(\log u_i)+O(1)$.
Doubling implies a polynomial upper bound for $\mathcal L$, so
the right-hand side is $o(u_i)$. Thus $u_i\sim v_i$ and
\[
 D_i\le Cx_i^2\mathcal L(x_i).
\]
The preceding instance of \eqref{three:deficit-recurrence} gives
$T_i\le D_{i-1}+C$, and hence
\[
 J_i^2\le Cb_i x_{i-1}^2\mathcal L(x_{i-1}).
\]
The bound on $\tau_i$ in \eqref{three:budget} also gives
$\log m_i\le Ce^{J_i}$. Therefore
\[
 x_i-x_{i-1}\le\log(1+Ce^{J_i-x_{i-1}}),\qquad
 \log(x_i/x_{i-1})\le C J_i^2/x_{i-1}^2.
\]
For the second inequality, if $J_i\le x_{i-1}/2$, the first
inequality is exponentially small and $J_i\ge1$ suffices.
If $J_i>x_{i-1}/2$, use $x_i\le x_{i-1}+J_i+C$ and
$\log(1+t)\le C t^2$ for $t\ge1/2$.
Monotonicity of $\mathcal L$ now gives
\[
 \int_{x_{i-1}}^{x_i}\frac{dx}{x\mathcal L(x)}
 \le\frac{\log(x_i/x_{i-1})}{\mathcal L(x_{i-1})}
 \le Cb_i.
\]
Since $x_i\to\infty$ and $\sum_i b_i<\infty$, the integral converges.

Conversely, fix the geometric constants and $\mathcal L$, choose
a constant $K$ sufficiently large, and then choose a sufficiently
large initial generation. Set
\[
 y_i=2^i,\qquad m_i=\lceil\exp(\exp y_i)\rceil,\qquad
 J_i=2y_i,\qquad b_i=K/\mathcal L(y_{i-1}).
\]
The integral condition is equivalent, by monotonicity and doubling,
to $\sum_i1/\mathcal L(2^i)<\infty$.
Thus $b_i\to0$ and its tail sum can be made arbitrarily small.
Moreover, $\tau_i=O(e^{-y_i})$ and $e^{-J_i}\le b_i^2$ eventually,
the latter following from the polynomial upper bound on
$\mathcal L$. All curvature and matching conditions are satisfied.
Now $v_i\ge e^{y_i}$ and \eqref{three:deficit-recurrence} implies
\[
 D_i\le O(i)+\frac{C}{K}\sum_{j\le i+1}y_j^2\mathcal L(y_{j-1})
       \le O(i)+\frac{C'}K y_i^2\mathcal L(y_i).
\]
The last inequality follows from monotonicity and the geometric
series for $y_j^2$. Choose $K>4C'$. Then
\[
 \log\bigl(N_i g_{\mathcal L}(S_{i+1})\bigr)
   =-D_i+(\log u_i)^2\mathcal L(\log u_i)\longrightarrow\infty.
\]
Apply Lemma~\ref{three:tree-gauge} to obtain infinite measure.
\end{proof}

For $q\ge1$ take the product with a fixed flat $(q-1)$-torus.
Every tangent cone of the torus is $\R^{q-1}$, so the two tangent
cones obtained this way have ranks $q-1$ and $q$ on
$E_q^{\mathrm{prod}}=E_{\rm row}\times\mathbb T^{q-1}\subset M_q$, where
$E_{\rm row}=E$ is the set constructed above. The product assertion
concerns this set in dimension $q+2$. Keep the monotonicity
and doubling assumptions on $\mathcal L$ and assume only that
$g_q(r)=r^q\exp(x^2\mathcal L(x))$ is a continuous nondecreasing
gauge. We prove the gauge criterion under these hypotheses.
For necessity, cover the torus by $O(S_i^{-(q-1)})$ balls of
radius $S_i$ and use the cylinders in
Lemma~\ref{three:tree-gauge}. For each fixed $C\ge1$, eventual
monotonicity of $x^2\mathcal L(x)$ gives $g_q(Cr)\le C^qg_q(r)$
for all sufficiently small $r$. Therefore
\[
  \HH^{g_q}(E_q^{\mathrm{prod}})
 \le C\liminf_i N_{i-1}S_i^{-(q-1)}g_q(S_i).
\]
Positivity implies the same bound
$D_i\le(\log u_i)^2\mathcal L(\log u_i)+O(1)$ used in the
necessity proof above. The recurrence argument proves
\eqref{three:gauge-integral} without any monotonicity assumption
on $r^{1-q}g_q(r)$.

For sufficiency, choose a nonnegative smooth function $\psi$
supported in $(1,2)$ with integral one and set
\[
 \widetilde{\mathcal L}(x)
 =\int_1^2\mathcal L(x/t)\psi(t)\,dt.
\]
For all sufficiently large $x$, this function is nondecreasing
and doubling, with $C_{\mathcal L}^{-1}\mathcal L(x)
 \le\widetilde{\mathcal L}(x)\le\mathcal L(x)$.
Changing variables to $y=x/t$ expresses the integral with
kernel $x\psi(x/y)/y^2$. Differentiating this smooth kernel gives
$|\widetilde{\mathcal L}'(x)|\le C_\psi\mathcal L(x)/x$.
Thus, for $\widetilde F(x)=x^2\widetilde{\mathcal L}(x)$,
\[
 0\le\widetilde F'(x)\le Cx\mathcal L(x),\qquad
 \frac{\widetilde F'(\log u)}u\longrightarrow0.
\]
The limit follows from the polynomial growth of a doubling
function. It also gives $\widetilde F(\log u)=o(u)$.
Consequently
$\widetilde g_1(r)=r\exp(\widetilde F(\log\log(1/r)))$
is a continuous increasing gauge near zero.
The integral condition holds for $\widetilde{\mathcal L}$,
so Proposition~\ref{three:gauge-budget} constructs a tree with
$\HH^{\widetilde g_1}(E)=\infty$.
Normalized torus volume satisfies $\nu(B_r)\le Cr^{q-1}$.
A product ball lies in the product of the two balls of the same radius.
Thus the upper bound on ball masses in the proof of
Lemma~\ref{three:tree-gauge} gives, for large $i_1$,
\[
 (\mu_E\times\nu)(B_r)\le C r^{q-1}\widetilde g_1(r)/D
 \quad(0<r\le S_{i_1}),\qquad
 D=\inf_{i\ge i_1}N_{i-1}\widetilde g_1(S_i).
\]
Here $D\to\infty$ as $i_1\to\infty$ by \eqref{three:gauge-liminf}.
Since $\widetilde g_q(r)=r^{q-1}\widetilde g_1(r)\le g_q(r)$ near zero,
the mass distribution principle gives
$\HH^{g_q}(E_q^{\mathrm{prod}})\ge\HH^{\widetilde g_q}(E_q^{\mathrm{prod}})=\infty$.
This proves the gauge criterion for every
codimension-two index $q=n-2$. Necessity holds under the
parameter constraints \eqref{three:budget}.
% ----- end of sections/sec4_three_dimensional -----
% ----- sections/sec5_high_dimensional -----
\section{Extremal mixed sets on \texorpdfstring{$S^n$}{S\unichar{8319}} via hypersurface graphs}\label{high:section}

Put $p=n-2\ge2$. We use coordinates
$(z,w,y)\in
\R^p\times\R^2\times\R$, with $\rho=|w|$. We represent the
hypersurface as a graph. In coordinates centered at a grid point, the
height function on a small ball is the restriction of a norm on
$\R^{p+2}$. The Hessian of $|z|$ is positive in angular directions and
thus contributes to the convexity of the graph.

Fix a nondegenerate compact interval $I=[a_-,a_+]\subset(0,1)$ of
normalized link volumes, sufficiently close to one. Solving the volume
constraint for all $a\in I$ determines an interval of coefficients.
The estimates for the links and necks are uniform in $a$, the path
parameter, and the smoothing parameter, with constants depending only
on $n$ and $I$. On the unit sphere in \(\R^p\times\R^2\), write
\[
 |z|=\cos\psi,\qquad |w|=\sin\psi,\qquad
 0\le\psi\le\pi/2.
\]
For $0<\varepsilon<1/4$, set
\[
 J=1+\log(1/\varepsilon),\quad R_\varepsilon=\varepsilon+\sin\psi,
 \quad H_s=(\sin^2\psi+s^2\cos^2\psi)^{1/2},
\]
and extend the $H_s$ homogeneously of degree one. Define
\begin{equation}\label{high:average}
 H_*=\frac{1}{3}\left(H_1+H_\varepsilon+
 \frac{1}{J-1}\int_\varepsilon^1 H_s\,\frac{ds}{s}\right),
 \qquad H=(1-\beta)H_j+\beta H_*,\quad j\in\{1,\varepsilon\}.
\end{equation}
The two segments, with their orientations suitably chosen, connect a
round link to the link of the exact graph
\(y=c\sqrt{\rho^2+\varepsilon^2|z|^2}\).

The link of a cone is its intersection with the unit sphere in the
ambient Euclidean space. Put
\[
 K=cH,\quad L=(1+K^2)^{-1/2},\quad
 D=L^2(K')^2,\quad G=L^2(1+D),\quad Z=L\cos\psi,\quad F=L\sin\psi.
\]
Direct differentiation of the parametrization
\(L(\cos\psi\,\omega,\sin\psi\,e^{i\vartheta},K)\)
gives the link metric
\begin{equation}\label{high:linkmetric}
 h=G\,d\psi^2+Z^2g_{S^{p-1}}+F^2d\vartheta^2.
\end{equation}
The cancellation of the cross term follows from
\(L'/L=-KK'/(1+K^2)\). The remaining meridional coefficient is
\(L^2+L^4(K')^2\), which is $G$.

Write $w_{\rm vol}=\sqrt G Z^{p-1}F$ for the volume density. Set $t=c^2$ and
write $\mathcal A(t)$ for the volume divided by $|S^{p+1}|$, with
the dependence on the link path understood. From \eqref{high:linkmetric},
\[
 \mathcal A(t)=\fint_{S^{p+1}}
 (1+tH^2)^{-(p+1)/2}
 \left(1+\frac{t(H')^2}{1+tH^2}\right)^{1/2}.
\]
Here $\mathcal A(0)=1$, and $\mathcal A'(0)$ equals
\[
 \frac{1}{2}\fint_{S^{p+1}}
       \big((H')^2-(p+1)H^2\big).
\]
Since $H\ge\sin\psi$, $|H'|\le\cos\psi$, and
\(\fint\sin^2\psi=2/(p+2)\), this derivative is at most $-1/2$.
The integrand has uniformly bounded derivatives up to order two
in $(t,\beta)$ for $0\le t\le1$ since $H$, $H'$, and their path
derivatives are bounded. Hence for some $t_0>0$ and $M<\infty$
depending only on $n$ we have
$1/4\le-\mathcal A'(t)\le M$ on $[0,t_0]$.
Choose $I$ with $1-a_-<t_0/4$. For every $a\in I$ and either
segment there is a unique solution of $\mathcal A(c^2)=a$ with
$0<c^2<t_0$. All these coefficients belong to the common interval
\[
 I_c=\left[\sqrt{(1-a_+)/M},\,2\sqrt{1-a_-}\right].
\]
Its upper endpoint can be made as small as needed for the graph
estimates below. Its lower endpoint is positive once $I$ is fixed. The
coefficients lie in this interval along the entire path, including
both endpoints. Indeed, for the round end $c^2=a^{-2/(p+1)}-1$, while
at the graph end $c^2\to a^{-2}-1$ as $\varepsilon\downarrow0$ by the
product volume computation in \eqref{high:density} below. Implicit
differentiation on $I_c$ now gives
\begin{equation}\label{high:cderivatives}
 |c_\beta|+|c_{\beta\beta}|\le C.
\end{equation}

Let $\kappa_\psi,\kappa_\vartheta,\kappa_z$ denote the spherical
principal curvatures of the link. The Euclidean Hessian of $H_s$ has
one zero eigenvalue in the radial direction. The remaining
eigenvalues, with the last repeated $p-1$ times, are
\[
 \frac{s^2}{H_s^3},\qquad \frac{1}{H_s},\qquad \frac{s^2}{H_s}.
\]
This follows either by differentiating the norm twice or by using
\(D^2\sqrt Q=D^2Q/(2\sqrt Q)-dQ\otimes dQ/(4Q^{3/2})\)
for $Q=\rho^2+s^2|z|^2$. Let $\langle f_s\rangle_j$ denote the
average with the weights of $H_s$ in \eqref{high:average}, including
the endpoint masses, and put $D_0=\sqrt{1+D}$. Then
\[
 \kappa_\psi=\frac{c}{D_0^3}\left\langle\frac{s^2}{H_s^3}\right\rangle_j,
 \quad \kappa_\vartheta=\frac{c}{D_0}\left\langle\frac1{H_s}\right\rangle_j,
 \quad \kappa_z=\frac{c}{D_0}\left\langle\frac{s^2}{H_s}\right\rangle_j.
\]
Indeed, at the base point $L\xi$ with
$\xi=(\cos\psi\,\omega,\sin\psi\,e^{i\vartheta})$, the Hessian is
$1/L$ times its value at $\xi$ and annihilates the radial component
$L'\xi$. The graph normal is tangent to the ambient unit sphere and
its normalization divisor is $\sqrt{1+K^2+(K')^2}=D_0/L$. Dividing
the resulting second fundamental form by $L^2D_0^2$ in the meridional
direction and by $L^2$ in unit angular directions on the base sphere
gives the formulas.

Direct integration yields
\[
 \int_\varepsilon^1\frac{s^2}{H_s^3}\,\frac{ds}{s}
 =\frac{1/H_\varepsilon-1}{\cos^2\psi}
 =\frac{1-\varepsilon^2}{H_\varepsilon(1+H_\varepsilon)},
\]
where the last expression extends to $\psi=\pi/2$. In particular, for
$j=\varepsilon$,
\[
 \frac{D_0^3}{c}\kappa_\psi
 =\left(1-\frac{2\beta}{3}\right)\frac{\varepsilon^2}{H_\varepsilon^3}
  +\frac{\beta}{3}
  +\frac{\beta(1-\varepsilon^2)}
   {3(J-1)H_\varepsilon(1+H_\varepsilon)}.
\]
The coefficient of $H_\varepsilon$ is at least $1/3$ and equals one
at $\beta=0$. The term $\beta/3$ comes from $H_1$ and gives a bound
independent of $J$ at fixed interior latitudes. On the round segment
the coefficient of $H_1$ is at least $1/3$. Since
$R_\varepsilon/2\le H_\varepsilon\le R_\varepsilon$ and $D_0\asymp1$,
we obtain on the round segment
\begin{equation}\label{high:curvature-round}
 \kappa_z\ge c_0,\quad
 \kappa_\psi\ge c_0(1+\beta/(JR_\varepsilon)),\quad
 \kappa_\vartheta\ge c_0(1+\beta/R_\varepsilon),
\end{equation}
and on the graph segment
\begin{equation}\label{high:curvature-susp}
 \kappa_z\ge c_0(\varepsilon^2+\beta),\quad
 \kappa_\vartheta\ge c_0/R_\varepsilon,\quad
 \kappa_\psi\ge c_0\left(\frac{\varepsilon^2}{R_\varepsilon^3}
                  +\frac{\beta}{JR_\varepsilon}+\beta\right).
\end{equation}

In a principal frame the Gauss equation in the unit sphere gives
\[
 M_i:=\Ric_h(e_i,e_i)-p=\kappa_i\sum_{k\ne i}\kappa_k,
 \qquad \Pi:=\kappa_\psi\kappa_\vartheta.
\]
Set $\delta_1=1$ and $\delta_\varepsilon=\varepsilon^2+\beta$.
Both $\Pi$ and $\kappa_z\kappa_\vartheta$ are bounded below by a
positive multiple of $\delta_j$ since $R_\varepsilon\le5/4$.
The first product occurs in $M_\psi$ and $M_\vartheta$, the second
in every $M_z$, even for $p=2$. Thus, decreasing $c_0$ if necessary,
\[
 M_i\ge c_0\delta_j,\qquad M_\psi\ge\Pi.
\]

To fix the volume form itself, solve the one-dimensional continuity
equation by the vector field
\begin{equation}\label{high:moser}
 X(\psi)=-\frac{1}{w_{\rm vol}(\psi)}\int_0^\psi \partial_\beta w_{\rm vol}(t)\,dt.
\end{equation}
The total integral of $\partial_\beta w_{\rm vol}$ vanishes. At the other endpoint one
may therefore use the integral from $\psi$ to $\pi/2$. The vector
field is smooth at both singular orbits. In fact the cap volume is a
positive smooth even factor times $\psi^2$ at $\psi=0$ and times
$(\pi/2-\psi)^p$ at the other endpoint. The associated radial
reparametrizations have smooth odd expansions, with positive linear
coefficient. Solve $\partial_\beta P=X\circ P$ starting from the
identity on the round segment, with $\beta$ increasing from zero to
one. Continue from the same map at the averaged link on the graph
segment, now decreasing $\beta$ to zero. Parametrize the whole forward
path by $\lambda\in[0,1]$, writing $P_\lambda$ for the resulting map
and $\omega_\lambda$ for the volume form before pullback. The identity
$\partial_\beta w_{\rm vol}+(w_{\rm vol}X)'=0$ gives $P_\lambda^*\omega_\lambda=\omega_0$.
Starting in the original graph coordinates for the reverse path, use
\[
 Q_s=P_{1-s}\circ P_1^{-1},\qquad Q_0=\operatorname{Id},\qquad
 Q_s^*\omega_{1-s}=(P_1^{-1})^*\omega_0=\omega_1.
\]
Thus the reverse family of transported links is the forward family
in reverse order with a single, time-independent change of coordinates
by $P_1^{-1}$. We prescribe the warping slope $A'$ separately below.
In particular, writing $h^{\rm f}_\lambda=P_\lambda^*h_\lambda$
for the forward pullback of the original link, we have
\[
 h^{\rm rev}_s=(P_1^{-1})^*h^{\rm f}_{1-s}.
\]
At the graph end this is the graph metric in its own angles.
At the round end $P_1^{-1}$ identifies the angular variables with
the standard round ones. We use these identifications at each
insertion, including the longer collars in the frequency examples.
The radial variable is unchanged by either angular identification.

For either orientation write $h$ for the pulled-back metric. Its volume
form is fixed, so $V=h^{-1}h_\beta/2$ has zero trace. In instantaneous
link coordinates its eigenvalues are
\begin{align*}
 v_\psi&=(\partial_\beta+X\partial_\psi)\log\sqrt G+X',\\
 v_z&=(\partial_\beta+X\partial_\psi)\log Z,\\
 v_\vartheta&=(\partial_\beta+X\partial_\psi)\log F.
\end{align*}
They satisfy
\begin{equation}\label{high:velocity}
 \tr V=0,\quad |V|+|\partial_\beta V|\le C,\qquad
 |\divg V|\le
 \begin{cases}C(1+\beta/R_\varepsilon),&j=1,\\
 C/R_\varepsilon,&j=\varepsilon.
 \end{cases}
\end{equation}
The derivative is taken in the transported coordinates. Near the orbit
where the circle collapses, write $w_{\rm vol}=\psi e^S$ and $X=-\psi B$.
Equation \eqref{high:moser} becomes
\[
 B=\int_0^1t\exp(S(t\psi)-S(\psi))S_\beta(t\psi)\,dt.
\]
For the following estimates put $\alpha=\beta$ on the round
segment and $\alpha=1$ on the other segment. The density gives
\[
 S=(p+1)\log L+\frac12\log(1+D)
             +(p-1)\log\cos\psi+\log(\sin\psi/\psi).
\]
On the round segment, direct differentiation of
\eqref{high:average} gives
$K'=O(\beta)$, $K''=O(\beta/R_\varepsilon)$,
$K'''=O(\beta/R_\varepsilon^2)$,
$K_\beta'=O(1)$, $K_\beta''=O(R_\varepsilon^{-1})$, and
$K_\beta'''=O(R_\varepsilon^{-2})$. For the second segment
the bounds hold with the factors $\beta$ replaced by one.
The derivatives of $c$ in \eqref{high:cderivatives} contribute
bounded terms. Substitution in $D=L^2(K')^2$ and this expression
for $S$ gives
\[
 |S_\beta|+|S_{\beta\beta}|\le C,\quad
 |S'|+|S_\beta'|\le C(1+\alpha/R_\varepsilon),\quad
 |S''|+|S_\beta''|\le C(R_\varepsilon^{-1}+\alpha R_\varepsilon^{-2}).
\]
Using $t/(\varepsilon+t\psi)\le1/R_\varepsilon$ and differentiating
under the integral sign gives
\[
 |B|+|B_\beta|\le C,\quad
 |B'|+\psi|B''|\le C(1+\alpha/R_\varepsilon),\quad
 \psi|B_\beta'|\le C.
\]
For the last estimate one uses in addition
$|S_{\beta\beta}'|\le C/R_\varepsilon$, obtained by differentiating
the expression for $S$ (in particular $(K_\beta')^2$ in
$D_{\beta\beta}$ costs at most $C/R_\varepsilon$ after differentiation).
The weight $\psi t/R_\varepsilon(t\psi)$ is bounded uniformly.
In particular, $|X|+|X_\beta|\le C\psi$ and
$|X'|+|X_\beta'|+\psi|X''|\le C$. Apply
$\partial_\beta+X\partial_\psi$ to the three eigenvalue formulas.
The term $X\cot\psi=-B\psi\cot\psi$ and its transported derivative
are bounded. All terms with one or two spatial derivatives of
$\log\sqrt G$ are bounded after multiplication by $\psi$ or
$\psi^2$, respectively. This gives the two velocity bounds, and
direct spatial differentiation gives
$|v_\psi'|\le C(1+\alpha/R_\varepsilon)$.
The apparent polar singularity in the divergence cancels because
\[
 v_\psi-v_\vartheta
 =\frac{1}{2}(\partial_\beta+X\partial_\psi)\log(1+D)
       -\psi B'-B(1-\psi\cot\psi).
\]
Since $D_\beta(0)=0$, the bound
$|\partial_\psi D_\beta|\le C\alpha/R_\varepsilon$ for
$\psi\le\varepsilon$ and $|D_\beta|\le C\alpha$ for $\psi>\varepsilon$
give $|D_\beta|/\psi\le C\alpha/R_\varepsilon$ near the pole.
Together with $D'=O(\alpha^2/R_\varepsilon)$ and the bounds on
$X,B,B'$, this gives
\[
 \frac{|v_\psi-v_\vartheta|}{\psi}
 \le C\left(1+\frac{\alpha}{R_\varepsilon}\right).
\]
At the other endpoint put $y=\pi/2-\psi$. Here $H_s$ is bounded
away from zero uniformly for all $s$, so the even coefficients in
$w_{\rm vol}=y^{p-1}e^{S_+}$ have bounded derivatives through the
orders used above. The opposite cap integral gives $X=yB_+$ with
$B_+$ smooth and even in $y$ and the same uniform bounds. Thus
$X'$ and $-X\tan\psi$ have the same limit, and $D=O(y^2)$ also
after a parameter derivative. In particular $v_\psi-v_z=O(y^2)$. The divergence is a one-form with
only a meridional component. In the instantaneous link coordinates
put $e_\psi=G^{-1/2}\partial_\psi$. Then
\begin{align*}
 \sqrt G\,(\divg_h V)(e_\psi)
 &=(\divg_h V)(\partial_\psi)\\
 &=v_\psi'+(p-1)\frac{Z'}{Z}(v_\psi-v_z)
             +\frac{F'}{F}(v_\psi-v_\vartheta).
\end{align*}
Since $G\asymp1$, this proves \eqref{high:velocity}.

\begin{lemma}\label{high:neck}
Fix $n\ge4$ and a target interval $I$ as above, and take the
volume-normalized path with coefficients in $I_c$. There exist
$0<b_0<1/8$ and $C_0>0$ depending only on $n,I$ such that, for
$0<b<b_0$ and $0<\varepsilon<1/4$, both orientations of the
constant-volume link path can be realized in a smooth metric
$dr^2+A(r)^2h(r)$ with nonnegative Ricci curvature. The logarithmic
length can be taken to be $C_0J^2/b$ or any larger value.
A forward neck can start at
slope $1+2b$ at its round end and finish at slope $1$ at its exact
graph end. For every graph-end slope $s_0\in[1/2,1]$, the reverse
neck can finish at round-end slope $s_0-2b$.
All reverse-neck slopes lie in $(1/4,1]$.
All end collars are exact cones
up to an affine translation of their radial variable.
\end{lemma}

\begin{proof}
Set $t=\log r$, $m=p+1$, and $U=\dot\beta V$. The slice shape operator
is $(A'/A)\operatorname{Id}+U/r$. The trace of $U$ is zero. Let $e_j$
be an $h$-orthonormal frame and $E_j=e_j/A$ the orthonormal frame for
the slice metric $\gamma=A^2h$. The two metrics on the slice have the
same Levi-Civita connection. In coordinates, the Codazzi equation
gives $r^2\Ric(\partial_r,\partial_j)=r(\divg_h U)(\partial_j)$.
Evaluating the mixed block on $E_j$ and writing the tangential block
as an endomorphism, we obtain
\begin{align}
 r^2\Ric_{rr}&=-m(r/A)\dot A'-\tr U^2,\label{high:neckradial}\\
 r^2\Ric(\partial_r,E_j)&=(r/A)(\divg_h U)(e_j),\label{high:neckmixed}\\
 r^2\Ric^\top
 &=(r/A)^2\{\Ric_h^\sharp-p(A')^2\operatorname{Id}\}
       -(r/A)\dot A'\operatorname{Id}\notag\\
 &\qquad-\dot U+(1-mrA'/A)U.\label{high:necktangent}
\end{align}
The last two terms in \eqref{high:necktangent} come from
\[
 -r^2\partial_r(U/r)-r^2(mA'/A)(U/r)
 =-\dot U+(1-mrA'/A)U.
\]
The quadratic $U^2$ terms cancel in the tangential endomorphism
formula and leave $-\tr U^2$ in the radial component.

Fix a smooth nondecreasing cutoff $\zeta$ on $[0,1]$ from zero to one,
constant near both ends, and a nonnegative smooth function $\kappa$
supported in $(0,1)$ with integral one and
$\kappa_*:=\min_{\supp\zeta'}\kappa>0$. For $C_1\ge1$ use three
successive intervals of logarithmic lengths
\[
 L_1=C_1J/b,\qquad L_2=C_1J^2/b,\qquad L_3=C_1/b.
\]
Writing $x\in[0,1]$ for fractional time on each interval, take in order
\[
 \beta=\zeta(x),\qquad
 \beta=\exp(-2(J-1)\zeta(x)),\qquad
 \beta=\varepsilon^2(1-\zeta(x)).
\]
The first interval traverses the round segment and the last two
traverse the graph segment, meeting at $\beta=\varepsilon^2$. Set
$\nu=-\dot A'$. Start with $A'=1+2b$ and take $\nu=b\kappa(x)/L_1$
on the round segment, then $A'=1+b\beta$ on the graph segment.

For the reverse neck traverse the three intervals in reverse order
and replace $x$ by $1-x$ in the formulas for $\beta$. Use the maps
$Q_s$ above, with $s$ the reversed path parameter. On the graph
segment set $A'=s_0-b\beta$, then take $\nu=b\kappa(1-x)/L_1$ on the
round segment, decreasing $A'$ from $s_0-b$ to $s_0-2b$. Thus
$\nu=b|\dot\beta|$ on the graph segment in either direction.
The links and slopes are constant near every junction and agree
across it. Integrate $A'$ continuously with $A(r_0)=A'(r_0)r_0$.
Then $1/4<A/r\le1$ in reverse and $1\le A/r\le1+2b$ going forward.
If the forward neck starts after a smooth concave round cap with
initial slope the reciprocal of the round link radius, the upper
bound can be enlarged to that reciprocal. In all cases $u:=r/A\asymp1$.

Direct differentiation gives the following upper bounds in either
direction, indexed by the interval lengths,
\[
 \begin{array}{c|ccc}
 &L_1&L_2&L_3\\ \hline
 |\dot\beta| & C/L_1 & Cb\beta/(C_1J)& Cb\varepsilon^2/C_1\\
 |\ddot\beta| & C/L_1^2 & Cb^2\beta/(C_1^2J^2)& Cb^2\varepsilon^2/C_1^2
 \end{array}
\]
Let $T_i$ denote the diagonal entries of $r^2\Ric^\top$ in the
principal directions, which also diagonalize $U$ and $\dot U$.
Here $( (A')^2-1)_+\le5b\delta_j$ and
$|\dot\beta|+|\ddot\beta|+\dot\beta^2\le Cb\delta_j$.
Since $\nu\ge0$ and $\dot U=\ddot\beta V+\dot\beta^2\partial_\beta V$,
\eqref{high:velocity} and \eqref{high:necktangent} give, for
sufficiently small $b_0$ independently of $C_1\ge1$,
\[
 T_i\ge u^2 M_i-Cb\delta_j\ge\tfrac12u^2M_i>0,\qquad
 T_\psi\ge\tfrac12u^2\Pi.
\]

Only $B_r:=r^2\Ric(\partial_r,E_\psi)$ can be nonzero in the mixed
block. By \eqref{high:curvature-round}, \eqref{high:curvature-susp}
and \eqref{high:velocity},
\[
 \frac{B_r^2}{T_\psi}\le
 2\dot\beta^2\,\frac{|\divg_h V|^2}{\Pi},\qquad
 \frac{|\divg_h V|^2}{\Pi}\le
 \begin{cases}
 C\dfrac{1+\beta/R_\varepsilon}{1+\beta/(JR_\varepsilon)}, & j=1,\\[5pt]
 \dfrac{C}{\varepsilon^2/R_\varepsilon^2+\beta R_\varepsilon+\beta/J},
 &j=\varepsilon.
 \end{cases}
\]
Put $\Phi_1=J$ and
$\Phi_\varepsilon=\min\{J/\beta,\varepsilon^{-2}\}$, with
$\Phi_\varepsilon=\varepsilon^{-2}$ at $\beta=0$. The last quotient
is bounded by $C\Phi_j$ and $\Phi_j\ge1$. Including $\tr U^2$ in
the error, we obtain
\[
 r^2\Ric_{rr}-\frac{B_r^2}{T_\psi}
 \ge mu\nu-C\Phi_j\dot\beta^2.
\]
On the round segment $J\dot\beta^2\le C\nu/(\kappa_*C_1)$ by the
support condition on $\zeta'$, also after reflection. On the graph
segment $\Phi_\varepsilon|\dot\beta|\le Cb/C_1$, using $J/\beta$
on the exponential interval and $\varepsilon^{-2}$ on the last
forward interval. Hence $\Phi_\varepsilon\dot\beta^2\le C\nu/C_1$
even when the velocity vanishes. Choosing $C_1$ sufficiently large
after fixing the cutoffs proves nonnegativity of the full Ricci
tensor by the Schur complement,
\[
 r^2\Ric_{rr}-\frac{B_r^2}{T_\psi}\ge\tfrac12mu\nu\ge0.
\]

On every segment with fixed link we have $U=0$. The radial and
tangential conditions in
\eqref{high:neckradial}--\eqref{high:necktangent} are exactly
\[
 A''\le0,\qquad
 \Ric_h\ge\bigl(p(A')^2+AA''\bigr)h.
\]
On the reverse neck $0<A'\le1$, so the Gauss bound $\Ric_h\ge ph$
suffices. On the forward segment from the round link to the averaged
link, use the uniform curvature margin $c_0h$ and choose $b_0$ so that
$p((1+2b_0)^2-1)<c_0$. On the segment from the averaged link to the
graph link, the term $p((1+b\beta)^2-1)\le3pb\beta$ is absorbed by
$c_0(\varepsilon^2+\beta)$ after shrinking $b_0$. At the graph
endpoint the slope is exactly one. The same estimates apply to any
intervals with fixed link inserted at the junctions.

In particular, after enlarging $C_0$ we may prescribe any total
logarithmic length $T\ge C_0 J^2/b$. Choose a transition interval of
logarithmic length at most $T/2$ and divide the remaining length
equally between the initial and final affine collars. Both collars
then have logarithmic length at least $T/4$. Here length is measured
in $\log(r/r_0)$ for the coordinate used in the differential
equations. The geometric cone radius on a collar of slope $s$ is
$A/s$, which is uniformly comparable to $r$.
\end{proof}

In units of the outer block take an $m$ by $\cdots$ by $m$ grid
centered at the origin, of spacing $l=(32\sqrt p\,m)^{-1}$.
All centers lie in $|z|<1/32$. Here $m$ denotes the
number of sites per coordinate. We first divide all lengths by $l$
so the spacing is one. The spatial cutoff $\beta(z)$ below is
independent of the path parameter used to interpolate the links.
Fix a smooth nondecreasing cutoff $\chi_0$ equal to zero for
$R\le1/4$ and one for $R\ge1/3$. In each disjoint $1/3$-ball
put $R=|z-z_\alpha|$ and $\beta=(1-\chi_0(R))R+\chi_0(R)$.
Set $\beta=1$ elsewhere. The square $\beta^2$ is smooth. On
each interpolation annulus $1/4\le\beta\le1$ and
$|D\beta|+|D^2\beta|\le C_{\chi_0}$.

For the grid we impose the additional restriction
$0<\varepsilon\le\varepsilon_0<1/4$. Fix the dimension and the spatial cutoff profiles,
then take $I$ sufficiently close to one for \eqref{high:radialsquare}
below. With $I$ fixed, choose the cutoff in the height variable
and decrease $\varepsilon_0$ as needed for the trace estimate. The thresholds $\varepsilon_0$ and $\tau_0$ for
the two smallness conditions are independent of the grid size. At
each generation we choose $m$ and $\varepsilon$ jointly so that
$\varepsilon\le\varepsilon_0$ and the cumulative tail error
$\tau=\varepsilon(1+\log(1/l))\le\tau_0$.
With $c_*$ the graph endpoint coefficient in $I_c$, put
\begin{equation}\label{high:height}
 \mathfrak h(z,w)=c_*\sqrt{\rho^2+\varepsilon^2\beta(z)^2},
 \qquad g_{ij}=\delta_{ij}+\mathfrak h_i\mathfrak h_j.
\end{equation}
Near a center this is the exact convex cone used in
Lemma~\ref{high:neck}. Replace its tip by the forward neck and a
round cap. Start the neck at radius $e^{-2T}$ and take its
logarithmic length to be $T$. The outer graph radius $A$ at its
end is comparable to $e^{-T}$. Use this radius for the identification
with the cone, absorbing the affine shift in the radial coordinate.
The two metrics coincide on an open collar.

On the interpolation annuli, write
$F(v,t)=c_*\sqrt{|v|^2+\varepsilon^2t^2}$. The chain rule gives
\[
 D^2\mathfrak h=(D(w,\beta))^*D^2F\,D(w,\beta)
                    +F_tD^2\beta.
\]
The first term is positive semidefinite and
$0\le F_t\le C\varepsilon^2/(\rho+\varepsilon)$. The second
fundamental form is $D^2\mathfrak h/\sqrt{1+|D\mathfrak h|^2}$.
It therefore satisfies
\begin{equation}\label{high:secondfundamental}
 \kappa_{\min}\ge-\frac{C\varepsilon^2}{\rho+\varepsilon},\quad
 |\mathrm{II}|\le \frac{C}{\rho+\varepsilon},\quad
 \mathrm{II}(e_\vartheta,e_\vartheta)
       \ge \frac{c}{\rho+\varepsilon}.
\end{equation}
The last bound follows by differentiating twice in the circular
direction. In a principal frame the Euclidean Gauss equation reads
\(\Ric(e_i,e_i)=\kappa_i\sum_{j\ne i}\kappa_j\).
Each potentially negative product in this sum is bounded in modulus
by $C\varepsilon^2/(\rho+\varepsilon)^2$, so
\[
 \Ric_g\ge-\frac{C\varepsilon^2}{(\rho+\varepsilon)^2}g.
\]

The graph Christoffel symbols are
\(\Gamma_{ij}^k=\mathfrak h_{ij}\mathfrak h_k/(1+|D\mathfrak h|^2)\).
Write $W=(1+|D\mathfrak h|^2)^{1/2}\asymp1$. Taking the trace of
$\Hess_g\mathfrak h=\mathrm{II}/W$ in an orthonormal frame containing
$e_\vartheta$, the circular direction contributes at least
$c/(\rho+\varepsilon)$ and each other direction contributes at
least $-C\varepsilon^2/(\rho+\varepsilon)$ by
\eqref{high:secondfundamental}. Hence
\[
 \Delta_g\mathfrak h\ge
 \frac{c-(n-1)C\varepsilon^2}{\rho+\varepsilon}.
\]
At the axis the same bound holds by continuity. Choose
$(n-1)C\varepsilon_0^2\le c/2$. Renaming the positive constant,
we obtain
\begin{equation}\label{high:height-hessian}
 \Hess_g\mathfrak h=\frac{D^2\mathfrak h}{1+|D\mathfrak h|^2},
 \quad \Delta_g\mathfrak h\ge \frac{c}{\rho+\varepsilon},
 \quad \Hess_g\mathfrak h\ge
          -\frac{C\varepsilon^2}{\rho+\varepsilon}g.
\end{equation}
Choose $\Phi(t)=\varepsilon\Phi_1(t/\varepsilon)$, where $\Phi_1$
is smooth, convex, and nondecreasing, vanishes below $c_2$, and has
derivative one above $2c_2$. Choose $c_2$ so small that
$\mathfrak h\ge2c_2\varepsilon$ on every nonconvex interpolation
annulus and on the constant-$\beta$ region. Set
\(U=K\varepsilon\Phi(\mathfrak h)\). For
$\widehat g=e^{-2U}g$, in dimension $p+2$,
\begin{equation}\label{high:conformal}
 \Ric_{\widehat g}=\Ric_g+p\Hess U+\Delta U\,g
                      +p(dU\otimes dU-|dU|^2g).
\end{equation}
We distinguish three regions for $\rho\le3$. Where $\Phi'=1$,
\eqref{high:height-hessian} gives
$\Delta U\ge cK\varepsilon/(\rho+\varepsilon)$. On the convex portions
the same lower bound follows from the circular Hessian, since
$\beta\le C$. The negative part of $p\Hess U$ is at most
$CK\varepsilon^3/(\rho+\varepsilon)$ and
$|dU|^2\le CK^2\varepsilon^2$. Relative to the lower bound for
$\Delta U$, the negative contributions from $\Ric_g$, the Hessian, and
the squared gradient are bounded respectively by $C/K$,
$C\varepsilon^2$, and $CK\varepsilon$. First take $K$ large and then
$\varepsilon$ small.

Where $0<\Phi'<1$ the graph is convex. Its Ricci tensor is
nonnegative, and the chain rule gives
\[
 \Hess U\ge0,\qquad
 \Delta U\ge\frac{cK\varepsilon\Phi'}{\rho+\varepsilon},
 \qquad |dU|^2\le CK^2\varepsilon^2(\Phi')^2.
\]
This estimate controls the negative gradient term uniformly down to
$\Phi'=0$. Where $\Phi'=0$ the correction vanishes and the unmodified
metric has nonnegative Ricci curvature. In fact $\mathfrak h\le C u$
on a homogeneous child cone of radius $u$, so $U$ extends by zero
across the entire replacement when $e^{-T}\ll\varepsilon$. Finally cut
the height smoothly to $c_*\rho$ on $1\le\rho\le2$, using a fixed
cutoff $\chi$ equal to zero up to one and one from two onwards. The
added $C^2$ error is $O(\varepsilon^2)$, and the region lies in
$\Phi'=1$. The positive lower bound for the scalar term there absorbs
this error. All constants are independent of the number of grid
points.

\begin{remark}\label{high:trace-obstruction}
The condition $0<\varepsilon<1/4$ used in the neck construction
does not by itself imply
\eqref{high:height-hessian}. Take $p=2$, $\varepsilon=6/25$, and
$0<c_*\le1/20$. Let $a_1=1/4$, $a_2=1/3$, and suppose a smooth
positive radial profile on this interval joins $\beta=R$ to
$\beta=1$. At $w=0$ put $B=1+c_*^2\varepsilon^2(\beta')^2$.
The inverse radial coefficient is $1/B$ and the other three
coefficients in the Euclidean polar frame are one. Hence
\[
 \Delta_g\mathfrak h=\frac{c_*}{B}
 \left[\frac{2}{\varepsilon\beta}
       +\varepsilon\left(\frac{\beta''}{B}+\frac{\beta'}R\right)\right].
\]
After the last point $\alpha$ with $\beta(\alpha)=1/4$, suppose
the trace were nonnegative wherever $\beta'>0$. On each such
component put $Y=\beta'/\sqrt B$. Since $Y'=\beta''/B^{3/2}$,
\[
 (RY)'\ge-\frac{2R}{\varepsilon^2\beta\sqrt B}
          \ge-\frac{8R}{\varepsilon^2}.
\]
At its right endpoint $Y=0$, including when that endpoint is
$a_2$. Integrating backwards gives
$Y\le4(a_2^2/R-R)/\varepsilon^2\le4375/324$, so
$\beta'=Y/\sqrt{1-c_*^2\varepsilon^2Y^2}\le1.014Y$ there.
Integrating the positive part yields the contradiction
\[
 \frac34\le\int_\alpha^{a_2}(\beta')_+\,dR
 \le \frac{4.056}{\varepsilon^2}
 \left(a_2^2\log\frac{a_2}{a_1}-\frac{a_2^2-a_1^2}{2}\right)
 <0.540.
\]
The last inequality follows by bounding $\log(4/3)$ above by
$2(x+x^3/3+x^5/(5(1-x^2)))$ at $x=1/7$.
At a point where $\beta'>0$ and the trace is negative, the radial
principal curvature is negative and the other three are positive.
Where $\Phi'=1$ the radial Hessian and the trace terms in
\eqref{high:conformal} are both negative there. Thus the conformal
change also fails to restore nonnegative radial Ricci curvature
for these parameters.
\end{remark}

Return to the length scale of the outer block. The physical profile is
$l\beta(z/l)$, equal to $l$ in the empty region. In this region let
$w$ now denote the scalar normal distance. For fixed $e\in[0,1]$ put
\[
 \mathfrak h_e=\mathfrak h_0+
 e\chi(\rho/l)(c_*\rho-\mathfrak h_0),\quad
 \mathfrak h_0=c_*\sqrt{\rho^2+\varepsilon^2l^2},\quad
 v=eK\varepsilon\Phi(\mathfrak h_e/l).
\]
Here and in the next two formulas, a prime on $\mathfrak h_e$ denotes
differentiation with respect to $\rho$. Let $w_e(0)=0$ and introduce the normal
distance coordinate $w=w_e(\rho)$ by
$dw=\exp(-v)\sqrt{1+(\mathfrak h_e')^2}\,d\rho$. Then the metric is
\begin{equation}\label{high:doublewarp}
 dw^2+A^2|dz|^2+D^2d\vartheta^2,\qquad A=\exp(-v),\quad D=\rho \exp(-v).
\end{equation}
For each fixed $e$, the metric has nonnegative Ricci curvature up to
$\rho=3l$. In cell units, with $t=\rho/l$, use
\[
 t-\sqrt{t^2+\varepsilon^2}
       =-\varepsilon^2/(t+\sqrt{t^2+\varepsilon^2}).
\]
On $1\le t\le2$ the perturbation of the convex height is
$O(e\varepsilon^2)$ through two derivatives. Thus Gauss gives a
Ricci lower bound $-Ce\varepsilon^2 g$ and the circular curvature
retains a uniform positive lower bound. In \eqref{high:conformal}
the linear part is at least $ceK\varepsilon g$ and the quadratic loss
at most $C(eK\varepsilon)^2g$. This comparison includes $e=0$.
Outside this annulus the height is convex, so the preceding
gradient estimate applies with $eK$ in place of $K$. At $e=0$
the product graph is unchanged. In the
nonempty part of the grid the height is already $c_*\rho$ for
$\rho\ge2l$, so the $e=1$ collar can also be used above every cell,
with the same choice of radial origin from the empty region.

Primes on $A,D$ denote $w$ derivatives. On a collar near
$\rho=3l$, $A'\le0$, $A''\le0$, $D'>0$,
$D''\le0$. These signs follow from
\[
 A'=-v_\rho/\sqrt{1+(\mathfrak h_e')^2},\quad
 D'=(1-\rho v_\rho)/\sqrt{1+(\mathfrak h_e')^2},
 \quad\mathfrak h_e''=(1-e)\mathfrak h_0''\ge0.
\]
The Ricci entries in the $w$, $z$, and circular directions are
\begin{equation}\label{high:doublewarp-ricci}
\begin{gathered}
 -pA''/A-D''/D,\qquad
 -A''/A-(p-1)(A'/A)^2-A'D'/(AD),\\
 -D''/D-pA'D'/(AD).
\end{gathered}
\end{equation}
Extend the initial formulas slightly beyond $3l$, and write
$a_{\mathrm{in}}(e,w),d_{\mathrm{in}}(e,w)$ for their respective second
derivatives with respect to $w$. Starting at
$w=w_e(3l)$ use a smooth increasing cutoff $\xi$ from zero to one
on an interval of length $c l$ with fixed small $c>0$. Keep it
constant near each end. With the values and first derivatives of
the initial metric as data solve
\begin{align*}
 A''&=(1-\xi)a_{\mathrm{in}}(e,w)+\xi\{-(p-1)A'^2/A-A'D'/D\},\\
 D''&=(1-\xi)d_{\mathrm{in}}(e,w)+\xi\{pA'D'/A+(1-e)D_0''\}.
\end{align*}
Here $D_0$ is the radius of the unmodified graph expressed
in its normal distance coordinate. The $\xi$ contribution to the first entry of
\eqref{high:doublewarp-ricci} is
$p(p-1)(A'/A)^2-(1-e)D_0''/D\ge0$ before multiplication
by $\xi$. The full horizontal entry is
\[
 (1-\xi)\left[-a_{\mathrm{in}}(e,w)/A+(-A'/A)(D'/D+(p-1)A'/A)\right]\ge0,
\]
using $a_{\mathrm{in}}(e,w)\le0$ and making $|A'|D/A$ small compared
with $D'$. With $a_1=A'/A$, $a_2=D'/D$, the circular entry is
\[
 (1-\xi)(-d_{\mathrm{in}}/D-pa_1a_2)
       +\xi(-2pa_1a_2-(1-e)D_0''/D)\ge0.
\]
Here $D_0''\le0$ by convexity of the original height.
The signs $A'\le0$ and $D'>0$ persist. Indeed, the
right-hand side of the first equation is nonpositive at $A'=0$. After
changing variables to $(w-w_e(3l))/l$ and replacing $D$ by $D/l$, the
initial quantities $A-1$, $lA'$, $D'-a_{\rm g}$, $l^2a_{\mathrm{in}}(e,w)$,
and $l d_{\mathrm{in}}(e,w)$ are $O(\varepsilon)$, where
$a_{\rm g}=(1+c_*^2)^{-1/2}$. The bounds hold also after one or two
parameter derivatives. In these variables $D/l$ stays bounded away
from zero. Smooth dependence on the data over this fixed interval
gives the same bounds for $A-1,lA',D'-a_{\rm g}$ throughout the transition.
At $e=0$ we have $a_{\mathrm{in}}(0,w)=0$ and
$d_{\mathrm{in}}(0,w)=D_0''(w)$, so the solution is exactly $A=1$,
$D=D_0$ by uniqueness.
The moving initial value $w_e(3l)/l$ is $3/a_{\rm g}+O(\varepsilon)$
with first two $e$ derivatives $O(\varepsilon)$ by the speed formula.
Indeed the integral of the unweighted speed minus $1/a_{\rm g}$ is
$O(\varepsilon)$ in cell units by splitting at $t=\varepsilon$
and integrating $O(\varepsilon^2/t^2)$ above it. The exponential
weight and its parameter derivatives cost $O(\varepsilon)$.
In the shifted variable $y=(w-w_e(3l))/l$ the reference solution is
$(1,3+a_{\rm g}y)$ for $(A,D/l)$. The rescaled equations have bounded
derivatives near this solution, so the estimates also hold after
returning to fixed $w$ by the chain rule.

Beyond that collar,
\begin{equation}\label{high:tail}
 A^{p-1}A'D=-k_e,\qquad (D'/A^p)'=(1-e)D_0''/A^p.
\end{equation}
The number $a_{\rm g}$ is the limiting derivative of the circle radius on
the unmodified graph with $e=0$. Indeed, on this graph
\[
 D=\rho,\qquad
 \frac{dw}{d\rho}
 =\sqrt{1+\frac{c_*^2\rho^2}{\rho^2+\varepsilon^2l^2}},
 \qquad D',\ D/w\longrightarrow a_{\rm g}
 \quad\text{as }\rho/(\varepsilon l)\longrightarrow\infty.
\]
This is the slope of the original graph. The separate construction
in Section~\ref{cap:section} uses a corrected slope. The quantities $k_e$, $\partial_e k_e$, and
$\partial_e^2 k_e$ are $O(\varepsilon)$. Integration under the
bootstrap bounds $A\asymp1$, $D\asymp w$ gives, for $l\lesssim w\le2$,
\begin{equation}\label{high:tailcontrol}
 |A-1|+|D'-a_{\rm g}|+|D/w-a_{\rm g}|\le C\tau,\quad
 |wA'|\le C\varepsilon,\quad
 \tau=\varepsilon(1+\log(1/l)).
\end{equation}
Differentiating the formula for normal distance gives
$|D_0''|\le C\varepsilon^2l^2/w^3$ for $w\ge l$. Thus $D'/A^p$ changes
by $O(\varepsilon^2)$ along the tail, and the first equation gives
$|A-1|\le C\varepsilon(1+\log(w/l))$. Together with the collar data
these estimates improve the bootstrap for sufficiently small $\tau$.
The bounds in \eqref{high:tailcontrol} hold also for the first two $e$
derivatives at fixed $w$. To see the uniformity, integrate
$(A^p)'=-pk_e/D$ from a common point $w=C l$ beyond all collars.
Differentiation gives an initial error $O(\varepsilon)$ and an
integral bounded by $C\varepsilon\int_l^2(1+|\partial_e(D/w)|)\,dw/w$.
The second equation bounds the derivative of $D/w$ by a fixed multiple
of $\varepsilon+\sup|\partial_e A|$. Absorb the term with coefficient
$C\tau$ into the left-hand side. A second differentiation gives the
same inequalities with additional products already bounded by the
first-derivative estimates.

Now let $e=e(z)$ equal one on $|z|\le1/8$ and zero for $|z|\ge1/4$,
with bounded first two derivatives. On the intervening empty strip
define the metric by inserting $e(z)$ into $A,D$ in
\eqref{high:doublewarp} at fixed $w$. Identify the two boundaries
using $w_1(\rho)$ and $w_0(\rho)$ on the collars near the axis. Put
$a_1=A_w/A$, $a_2=D_w/D$. The only mixed components that can be
nonzero are
\begin{equation}\label{high:codazzi}
 \Ric_{wj}=-(p-1)\partial_j a_1-\partial_j a_2
                  +(a_1-a_2)\partial_j\log D.
\end{equation}
Indeed, the slice shape operator has eigenvalues $a_1$ on the
$p$-dimensional base and $a_2$ on the circle. Its divergence minus
the derivative of its trace is exactly \eqref{high:codazzi}, since
the circle connection contributes
$(a_1-a_2)\partial_j\log D$. The $ww$ entry is unchanged from
the fixed-parameter formula. Put $\bar g=A^2|dz|^2$ and $b_D=\log(D/w)$.
The additional terms on the horizontal space and the unit circle
direction, respectively, are the intrinsic Ricci terms of the slice,
\[
 \Ric_{\bar g}-\Hess_{\bar g}b_D-db_D\otimes db_D,\qquad
 -\Delta_{\bar g} b_D-|\nabla b_D|_{\bar g}^2 ,
\]
where all derivatives are in $z$. Terms with just one circle index
vanish by reflection.

Near the axis, division by $w$ requires more precise estimates. For
$w\le\varepsilon l$ and $j=1,2$ one has
\[
 |\partial_e^j D_w|+|\partial_e^j(D/w)|\le Cw^2/l^2,\qquad
 |\partial_e^j A|+w|\partial_e^j A_w|\le C\varepsilon^2.
\]
After rescaling lengths by dividing by $\varepsilon l$, the parameter
enters only through the factor $e\varepsilon^2$ in the exponent. The
inverse radial map is smooth and odd with uniform derivative bounds on
this fixed interval. Moreover, $D_w(0)=1$ for every $e$, and evenness also gives
$|\partial_e^j A_w|\le Cw/l^2$. For $\varepsilon l\le w\le C l$ the
corresponding bounds are
\[
 |\partial_e^j D_w|+|\partial_e^j(D/w)|+
 |\partial_e^j A|+w|\partial_e^j A_w|\le C\varepsilon w/l.
\]
To verify these bounds between the axis and the collar, put
$t=\rho/l$. At fixed $t\gtrsim\varepsilon$ the exponent and its first
two parameter derivatives are $O(\varepsilon t)$, also after applying
$t\partial_t$ up to twice. The slope of the height depends on $e$ only
for $t\ge1$, with variation $O(\varepsilon^2)$ there. Write
$w/l=\int_0^t J_e(s)\,ds$ for the normal speed integral. Then
$J_e\asymp1$, $|t\partial_tJ_e|\le C$, and
$|\partial_e^jJ_e|\le C\varepsilon(t+\varepsilon)$. Thus the portion
$t\le\varepsilon$ costs at most $C\varepsilon^3$ after differentiation.
Implicit differentiation twice at fixed $w$ gives
$|\partial_e^j t|\le C\varepsilon t^2$ for $t\gtrsim\varepsilon$.
Substitute in $A,D$ and their derivative formulas and use the fixed
interval estimates on the collar.

In particular $D/w\asymp1$, $a_2\ge c/w$, $w|a_1|\le C\tau$.
Writing $a_2=D_w/[w(D/w)]$ and using \eqref{high:tailcontrol}
on the tail, we find, for $j=1,2$ and a fixed $C_l$ beyond the
rescaled collars,
\[
 |\partial_e^j a_1|+|\partial_e^j a_2|+
        w^{-1}|\partial_e^j b_D|\le C
 \begin{cases}
 w/l^2,&0<w\le\varepsilon l,\\
 \varepsilon/l,&\varepsilon l\le w\le C_l l,\\
 \tau/w,&C_l l\le w\le2 .
 \end{cases}
\]
Hence the extra tangential terms have norm $O(\tau)$, whereas
\eqref{high:codazzi} gives the mixed norm bound $C\tau/(w+l)$.
The latter estimate must retain the denominator even on the tail,
where the fixed-parameter horizontal Ricci entry vanishes.

Take a nonnegative cutoff $\zeta(z)$ supported in
$1/12<|z|<1/3$ and equal to one on the support of the derivatives
of $e$, and add the conformal
potential
\[
 K'\tau\zeta(z)(\sqrt{w^2+l^2}-l).
\]
Write $F_l=\sqrt{w^2+l^2}-l$. In the orthonormal splitting the
Hessian of $F_l$ has entries $F_l''\ge0$, $F_l'a_1$ and $F_l'a_2$.
The last is at least $c/(w+l)$ and $|F_l'a_1|\le C\tau/(w+l)$.
Thus for small $\tau$ the linear part of \eqref{high:conformal}
from the undifferentiated cutoff dominates
$cK'\tau\zeta g/(w+l)$. On $\supp de$ this absorbs the entire
mixed block by $2|xy|\le x^2+y^2$ once $K'$ is fixed sufficiently
large. Elsewhere this block vanishes before the correction.
The Hessian terms differentiating $\zeta$, before multiplication by
$K'\tau$, are
\[
 (F_l'-a_1F_l)d\zeta,\qquad F_l\Hess_{\bar g}\zeta,\qquad
 F_l\langle db_D,d\zeta\rangle_{\bar g}
\]
in the mixed, horizontal and unit circular entries. These are bounded
since $F_l\le w$ and $F_l'\le1$. The squared gradient is
$O((K'\tau)^2)$. Thus after fixing $K'$ and decreasing $\tau_0$
the full Ricci tensor is bounded below by $-C\tau g$.

Outside the empty collar interpolate the physical profile $\beta$
from $l$ to $|z|$ on $1/2<|z|<3/4$ by a fixed convex combination
with smooth radial weights. Thus $l\le\beta\le1$ there and the
first three derivatives are bounded uniformly in $l$. The negative
part of the height Hessian is now bounded by
$C\varepsilon^2\beta/(\rho+\varepsilon\beta)$, whereas the circular
entry is at least $c/(\rho+\varepsilon\beta)$. Decrease
$\varepsilon_0$ if necessary for this fixed profile as well.
On the nonconvex part the same trace and Gauss estimates give
\[
 \Ric\ge-\frac{C\varepsilon^2\beta}{(\rho+\varepsilon\beta)^2}g,
 \quad \Hess\mathfrak h\ge
 -\frac{C\varepsilon^2\beta}{\rho+\varepsilon\beta}g,
 \quad \Delta\mathfrak h\ge \frac{c}{\rho+\varepsilon\beta}.
\]
A potential $K\varepsilon\zeta_0(z)\mathfrak h$ absorbs the
negative part where $\zeta_0=1$. Indeed on the bounded region
the ratios of the three losses to $K\varepsilon\Delta\mathfrak h$
are at most $C/K$, $C\varepsilon^2$ and $CK\varepsilon$, using
$\varepsilon\beta/(\rho+\varepsilon\beta)\le1$. Use a single $K$
satisfying both this and the cell requirement before decreasing
$\varepsilon_0$.
Take $\zeta_0=1$ throughout the interpolation and supported in
$3/8<|z|<7/8$. Its derivatives occur in convex regions and leave
$O(\varepsilon)$ errors. Indeed, derivatives of the cutoff contribute
bounded terms paired with $d\mathfrak h$ or with
$\mathfrak h\nabla^2 z_j$, which are uniformly bounded by the graph
Christoffel formula.

At fixed positive height identify the normal chart with the graph
chart by $\rho=D_0(w)$. They coincide on the unmodified $e=0$ strip.
On $1/2\le\rho\le1$ all metrics, including the potentials just
introduced, differ in $C^2$ by $O(\tau)$ from
$|dz|^2+a_{\rm g}^{-2}d\rho^2+\rho^2d\vartheta^2$ on $|z|\le1$. For the
normal chart use \eqref{high:tailcontrol}, its parameter derivatives,
and the equations for $A'',D''$. Here $D_0-a_{\rm g}w=O(\varepsilon l)$
and $|D_0'-a_{\rm g}|+|D_0''|=O(\varepsilon^2l^2)$.
On the graph side, rationalizing the square root shows that
the height differs from $c_*\rho$ by $O(\varepsilon^2)$ through
\emph{three} derivatives, using the uniform profile bounds. This
also holds for the target exterior cone with $\beta=|z|$, since
only $\beta^2$ occurs. Interpolate the metric tensors to that cone
by a fixed smooth cutoff in this height range. The reference metric
is flat here. The coordinate formula for
curvature bounds the negative part of the Ricci tensor by $C\tau$. For
$|z|\ge1$ the metrics already agree, including near the axis. Thus the
resulting metric equals the exterior cone outside a fixed ball.

Finally we absorb these bounded errors without changing the
inner necks. Write $\mathcal D_g P=p\Hess_g P+(\Delta_gP)g$.
With $w_\perp$ denoting the original two transverse Euclidean
coordinates, $\rho=|w_\perp|$, the graph formula gives
\begin{equation}\label{high:radialsquare}
 \Hess_g\rho^2=2|dw_\perp|^2
       -\frac{2\rho\mathfrak h_\rho}{1+|D\mathfrak h|^2}
                    D^2\mathfrak h.
\end{equation}
We have $|\rho D^2\mathfrak h|+|D\mathfrak h|\le Cc_*$, also
on the height cutoff. The trace of $|dw_\perp|^2$ is
$2-|D_\perp\mathfrak h|^2/(1+|D\mathfrak h|^2)$. Hence
$\mathcal D_g\rho^2\ge(4-Cc_*^2)g$ with $C$ depending only on
the fixed profiles and the dimension. This is where we need
$I$ close to one. For any earlier potential $V$ we use the identity
\[
 \mathcal D_{e^{-2V}g}P-\mathcal D_gP
 =p(dV\otimes dP+dP\otimes dV-2\langle dV,dP\rangle_g g).
\]
Thus the cell change costs $O(\varepsilon)$ since
$|dU|\le C\varepsilon/l$ and $|dP|\le C\rho$ for $\rho\le3l$.
The macroscopic potentials cost $O(\tau)$.

In the normal chart take $P=D_0(w)^2$. Before the macroscopic
correction the Hessian entries are $P''$, $P'a_1$ and $P'a_2$,
even for variable $e(z)$, since $g_{ww}=1$ and $g_{wj}=0$.
Put $d_0=\varepsilon l$, $\rho=D_0(w)$ and
$H_0=(1+c_*^2)\rho^2+d_0^2$. Direct inversion gives
\[
 D_0'^2=\frac{\rho^2+d_0^2}{H_0},\qquad
 D_0''=-\frac{c_*^2\rho d_0^2}{H_0^2},\qquad
 P''=2a_{\rm g}^2\left(1+\frac{c_*^2 d_0^4}{H_0^2}\right).
\]
Since $0\le P'\le2w$, the horizontal entry is $O(\tau)$ and
the circular entry is nonnegative. Thus $\mathcal D_g P$ has a
uniform positive lower bound relative to $g$. In the upper
interpolation $P=\rho^2$, and the corresponding bound is
$4a_{\rm g}^2-O(\tau)$ by the $C^2$ comparison with the flat reference.

On the $e=1$ side set $G_1=D_0\circ w_1$ and use
\[
 P=G_1(\rho)^2+\zeta_1(z)\chi_1(\rho/l)
                    \big(\rho^2-G_1(\rho)^2\big),
\]
where $\zeta_1=1$ on $|z|\le1/16$, $\zeta_1=0$ on $|z|\ge1/12$,
and $\chi_1$ decreases from one to zero on $[2,5/2]$.
Over nonempty cells the formula just means $P=\rho^2$ up to $2l$.
Where $\zeta_1$ varies, $1/32+l/3<1/16$ places us in the empty
strip. There $w_1$ is defined all the way to the axis and a comparison
is required even for $0<\rho<2l$.

For $\sigma_j=w_j'$ we have throughout $0<\rho\le3l$ in the
empty chart
\[
 |\sigma_1-\sigma_0|+\rho|\sigma_1'-\sigma_0'|\le C\varepsilon,\quad
 \rho|\sigma_0'|+\rho^2|\sigma_0''|\le C,\quad \sigma_j\asymp1.
\]
Indeed below $l$, $\sigma_1=e^{-v}\sigma_0$ with
$|v|+\rho|v_\rho|\le C\varepsilon$. Above $l$ the same bound on $v$
holds and the two height slopes differ by $O(\varepsilon^2)$ also
after applying $\rho\partial_\rho$. The remaining bounds follow
from the explicit speed $\sigma_0$. Integration gives
$|w_1-w_0|\le C\varepsilon\rho$. Differentiating
$w_0(G_1)=w_1$ twice and using $G_1\asymp\rho$ gives
\[
 |G_1-\rho|+\rho|G_1'-1|+\rho^2|G_1''|\le C\varepsilon\rho,\qquad
 |\partial_\rho^j(G_1^2-\rho^2)|\le C\varepsilon\rho^{2-j}
 \quad(0\le j\le2).
\]
In particular the angular part of the Cartesian Hessian costs
$|(G_1^2-\rho^2)'|/\rho=O(\varepsilon)$. Derivatives of $\chi_1$
cost $O(l^{-j})$ only at $\rho\asymp l$, and derivatives of $\zeta_1$
are bounded. The connection costs $O(1/\rho)$ times $O(\varepsilon\rho)$
in the Hessian error. Thus the interpolation costs $O(\varepsilon)$
in $\mathcal D_g$. This gives a single $P$ with bounded gradient
and $\mathcal D_gP\ge c g$ on the bounded region outside the
replaced pieces.

We also need a radial coordinate for distance comparisons. In the
central strip $|z|<1/16$ use $\varrho=\sqrt P$. On the graph it
equals $\rho$ up to $2l$, and in the upper chart it equals $D_0(w)$
from $\rho=5l/2$ onwards. The two expressions are joined on the
common collar by
\[
 \varrho^2=\chi_1(\rho/l)\rho^2+
     (1-\chi_1(\rho/l))D_0(w_1(\rho))^2.
\]
In particular, this coordinate uses the actual transition map
$w=w_1(\rho)$ above the cells. The two unmodified radial functions
need not agree at $\rho=3l$.

For fixed $c_*$ the preceding comparison on $2l\le\rho\le3l$
gives, for $j=0,1,2$,
\[
 |\partial_\rho^j(w_1-w_0)|+
 |\partial_\rho^j(G_1-\rho)|\le C\varepsilon l^{1-j}.
\]
Thus on the transition region
\[
 |\varrho-\rho|+l|\partial_\rho\varrho-1|
       +l^2|\partial_\rho^2\varrho|\le C\varepsilon l.
\]
Thus $\varrho$ is strictly increasing across the overlap, agrees with
the chart formulas on collars of both ends, and is uniformly Lipschitz
up to the axis, where its square is smooth. In fact, the difference
between the two radial coordinates before interpolation is of first
order in the smoothing parameter. For $e=1$ and $t=\rho/l\in[0,3]$
we have $v=Kc_*\varepsilon t+O(\varepsilon^2)$, so
$\exp(-v)=1-Kc_*\varepsilon t+O(\varepsilon^2)$.
The unweighted normal speeds differ by $O(\varepsilon^2)$ and
approach $\sqrt{1+c_*^2}$ away from $t=0$. Integrating their weighted
difference and using $D_0'(w_0(3l))=a_{\rm g}+O(\varepsilon^2)$ gives
\[
  D_0(w_1(3l))/l-3=-\tfrac92 Kc_*\varepsilon+o(\varepsilon).
\]

On each inner cone with fixed link, measure $u$ in units of the outer
block. Take $u_f=C_f' l e^{-T}$ beyond the forward neck, with $C_f'$
fixed sufficiently large. Up to $u=c_4\varepsilon l$ the graph is
homogeneous and the potential $U$ vanishes, for fixed small $c_4>0$.
Set $Q=0$ up to $2u_f$ and use $Q'(u)=2u\eta(u/u_f)$, where $\eta$ is
a smooth nondecreasing cutoff from zero to one on $[2,4]$. The Hessian
entries are $Q''$ and $Q'/u$, so $\Hess Q\ge0$ and
$|dQ|^2\le C\Delta Q$. Where the cutoff has reached one, $Q=u^2-C_f$
with the same constant $C_f=O(u_f^2)$ in every cell. Interpolate to
$P-C_f=\rho^2-C_f$ on $4u_f<u<c_4\varepsilon l$ by a flat cutoff in
$\log u$. Its logarithmic width is
\[
 B_f=\log\frac{c_4\varepsilon l}{4u_f}
     =T-\log(1/\varepsilon)+O(1).
\]
The $l$ factors cancel, so a uniform lower bound on
$T-\log(1/\varepsilon)$ suffices for any prescribed lower bound
on $B_f$. The
difference of the functions is $O(u^2)$ and its gradient is $O(u)$.
The Hessian of the cutoff is bounded by $C/(B_fu^2)$ since
$\Hess u=(g-du^2)/u$ on a cone. The interpolation introduces an error
of order $O(B_f^{-1})$ in $\mathcal D_g$, so the positive lower bound
persists. Use $Q=P-C_f$ elsewhere. In the exterior exact cone perform
the reverse interpolation to $u^2-C_f$ on a fixed annulus with
sufficiently large logarithmic width. Here $u$ is the exterior cone
radius. Denote the fixed outer radius by $U_b$.

Let $g$ now denote the metric before the final correction.
Up to $U_b$ put $\lambda=C_Q\tau$ and use $e^{-2\lambda Q}g$.
On the replacements and up to $2u_f$ we have $Q=0$ and
$\Ric_g\ge0$. On $2u_f\le u\le4u_f$ the metric is still the
unmodified convex cone. With $x=u/u_f$ we have
\[
 \Delta Q=2n\eta(x)+2x\eta'(x),\qquad
 |dQ|^2=4u^2\eta(x)^2\le(2u^2/n)\Delta Q.
\]
Since $\Hess Q\ge0$, the increment in \eqref{high:conformal} is
at least $\lambda(1-2p\lambda u^2/n)\Delta Q\,g$. This is
nonnegative for small $\lambda$ even at points where $\Delta Q=0$.

On the rest of the region up to $U_b$, including both logarithmic
interpolations, $\mathcal D_gQ\ge\delta g$ for a uniform $\delta>0$.
Indeed $\mathcal D_g u^2=4(n-1)g$ on either cone and the cutoff
errors can be made smaller than half the smaller endpoint bound.
Write $M_Q$ for a uniform gradient bound there and $C_{\rm err}$
for the combined error constant in $\Ric_g\ge-C_{\rm err}\tau g$.
Then
\[
 \Ric_{e^{-2\lambda Q}g}\ge
 \tau\big(C_Q\delta-C_{\rm err}-p C_Q^2\tau M_Q^2\big)g.
\]
Fix $K,K'$, a lower bound for $B_f$ and the outer annulus ending
at $U_b$, in this order. Take $C_Q\delta\ge2C_{\rm err}$ and then decrease
$\tau_0$ so that $2pC_Q\tau_0 M_Q^2\le\delta$.

Continue $v=\lambda Q$ beyond $U_b$ by
$(uv')'=4\lambda u\chi_{\rm out}$, where the smooth cutoff lies in
$[0,1]$, equals one near $U_b$ and vanishes from $2U_b$ onwards.
Thus $uv'$ increases to a constant
\[
 \gamma=2\lambda U_b^2+4\lambda\int_{U_b}^{2U_b}t\chi_{\rm out}(t)\,dt
       =C_3\tau\le8\lambda U_b^2<1/2
\]
after a final decrease of $\tau_0$. In arc length $ds=e^{-v}du$
the radius $f=ue^{-v}$ satisfies $f_s=1-uv'$ and
$f_{ss}=-e^v(uv')'\le0$. The radial curvature is $-f_{ss}/f$
and the tangential curvature is $(K_h-f_s^2)/f^2$, both nonnegative
since the convex cone link has sectional curvature $K_h\ge1$.
The exterior ends in an affine cone of slope $1-\gamma$.

For smoothness at the axis use the original normal chart.
Here $A$ is smooth and even and $D=w+w^3B(z,w^2)$ with $B$ smooth.
For $x=(w\cos\vartheta,w\sin\vartheta)$ we have
\[
 dw^2+D^2d\vartheta^2=|dx|^2+
      \frac{D^2-w^2}{w^4}(x_1\,dx_2-x_2\,dx_1)^2 .
\]
The coefficient extends smoothly. The graph charts use smooth
$\beta^2$ away from the excised tips, and $G_1^2$, $F_l$ and the
potentials extend as smooth even functions of the transverse radius.
This proves smoothness and extends the tensor inequalities by
continuity without interpreting $w$ as distance after the correction.

The following choice of parameters gives estimates independent of the
number of children. Use the target interval $I$ and its coefficient
interval $I_c$ fixed above. For $i\ge i_0$ set
\begin{equation}\label{high:parameters}
\begin{gathered}
 b_i=i^{-2},\qquad \varepsilon_i=i^{-128},\qquad
 m_i=\lceil e^{i^{16}}\rceil,\\
 T_i=C_T(1+|\log\varepsilon_i|)^2/b_i,\qquad
 l_i=(32\sqrt p\,m_i)^{-1}.
\end{gathered}
\end{equation}
Take $C_T$ large enough for both orientations and use the affine
extensions in Lemma~\ref{high:neck} to give each neck length exactly
$T_i$ in logarithmic coordinates. Set
$\tau_i=\varepsilon_i(1+\log(1/l_i))=O(i^{-112})$, so
$\sum_i(b_i+\tau_i)<\infty$ and $T_i-\log(1/\varepsilon_i)\to\infty$. Let $c_i^{\mathrm{rd}}$ be the round link
radius at generation $i$. The slopes of the sphere radius with respect
to arc length agree at the junctions if
\begin{equation}\label{high:slopematch}
 c_i^{\mathrm{rd}}(1-\gamma_i-2b_i)
      =c_{i-1}^{\mathrm{rd}}(1+2b_{i-1}),\qquad \gamma_i=C_3\tau_i.
\end{equation}
The allowed round radii form the interval
$[a_-^{1/(p+1)},a_+^{1/(p+1)}]$. Start at an interior radius.
The successive logarithmic increases are at most
$C(b_{i-1}+b_i+\tau_i)$, so taking $i_0$ sufficiently large keeps
all radii in that interval. Increase $i_0$ also so that
$\varepsilon_i\le\varepsilon_0$ and $\tau_i$ satisfies all the
preceding smallness conditions, and so that
$c_i^{\mathrm{rd}}(1+2b_i)<1$, $\gamma_i<1/2$, and $b_i<b_0$ for all
$i\ge i_0$. Each reverse neck then starts with
$s_0=1-\gamma_i\in(1/2,1]$ and ends with $s_0-2b_i$, exactly as
required in \eqref{high:slopematch}.
The round radii converge to $c_\infty^{\mathrm{rd}}<1$. The graph
coefficient $c_i$ is determined by equality of link volumes.
Along any convergent subsequence of coefficients the limiting graph
off the axis is $y=c_\infty\rho$. Its metric is the product of
$\R^p$ with a flat cone of angle $2\pi(1+c_\infty^2)^{-1/2}$.
The normalized link volume equals the unit ball volume ratio,
which for this product is the angle divided by $2\pi$ by slicing.
Dominated convergence in \eqref{high:linkmetric} consequently
determines the same limit on every subsequence and gives
\begin{equation}\label{high:density}
 a=\lim_i(1+c_i^2)^{-1/2}=(c_\infty^{\mathrm{rd}})^{n-1}<1.
\end{equation}

Write $S_i$ for the physical size of the grid block and put
\[
 d_i=l_iS_i,\qquad h_i=d_i e^{-2T_i},\qquad
 t_i=\varepsilon_i h_i,\qquad
 S_{i+1}\asymp t_i e^{-T_{i+1}}.
\]
Every block has $m_i^p$ children. Use the affine cone radius measured
from the virtual round apex on each inner collar. There the physical
sphere radius is $c_i^{\mathrm{rd}}(1+2b_i)r$. The forward neck starts
at $h_i$. At a terminal site, close the collar inside the virtual
radius $r_c=\varepsilon_i^2 h_i$ by a smooth concave warping function.
Explicitly, if the requested slope is $\sigma\in(0,1)$, prescribe the
derivative to decrease smoothly from one to $\sigma$ on a unit
interval, constant near both ends. Integrate from zero and rescale
both lengths so that the final value is $\sigma r_c$. This gives a
smooth cap of diameter $O(r_c)$ with the stated affine germ and
nonnegative sectional curvature.

For the next insertion remove the region inside $t_i$.
The reverse neck starts on the exact exterior collar of the
new block at a cone radius comparable to one in its own units.
Its end radius in the round unit-sphere convention is a number
$F_{i+1}\asymp e^{T_{i+1}}$ by the prescribed length and the
bounds for $A/r$. Choose
\[
 S_{i+1}=\frac{c_i^{\mathrm{rd}}(1+2b_i)t_i}{F_{i+1}}.
\]
This proves the last scale relation and matches the sphere radii
exactly. Equation \eqref{high:slopematch} matches the derivatives.
Both germs are affine round cones, hence agree to every order after
translating arc length and identifying their unit spheres. On the
initial outer cap, the slope of the radius function decreases to $-1$,
and the function is affine near the closing point. The odd radial
expansions give smooth metrics at the poles. To see that the pieces are standard disks, use graph projection,
with an increasing transverse coordinate on overlaps and Cartesian
coordinates at the axis. For example, on the empty strip where
$e=1$ one can interpolate in $z$ between the central $\varrho$
and $D_0(w)$ before continuing with $D_0(w)$ across the variable
strip. Both functions are increasing with positive derivative and
are odd at the axis. The inner and outer homogeneous cone sections
project to ellipsoids. Positive diagonal rescaling identifies these
with spheres. The resulting angular changes preserve the orbit
coordinates and change latitude by an increasing diffeomorphism $P$
with smooth odd expansions in the distances to the two ends.
The maps $(1-s)\psi+sP(\psi)$ have the same properties. Using this
isotopy on a collar and the identity farther inside extends the
angular change over a disk. We use the identity in the round sphere
coordinates at the seam. Thus these replacements preserve the
diffeomorphism type $S^n$.

Collapse each closed region changed from generation $i$ to $i+1$ to
its own point. The two quotient length spaces agree. Each collapsed
region has intrinsic diameter at most $Ct_i$. Indeed, the reverse neck
has length $O(S_{i+1}e^{T_{i+1}})$ and the grid has diameter
$O(S_{i+1})$. For the latter bound, join each point in a cell to a
common level above $3l$ by a path of length $O(l)$ in block units,
first leaving the neck radially if necessary. At that height the axial
coefficients are uniformly bounded. The remaining outer collars have
bounded lengths in block units. Each center has an unchanged annulus
of radii between $c d_i$ and $2c d_i$ for fixed small $c$, where the
metric dominates a fixed multiple of the Euclidean graph projection.
Thus the distance between distinct collapsed points is at least
$c' d_i$. A shortest quotient path of length $D$ visits at most
$C(1+D/d_i)$ distinct collapsed points. Repeated visits can be
deleted. Lifting the path to either manifold, with any chosen lifts of
its endpoints, gives a distance error at most
\begin{equation}\label{high:distance}
 Ct_i(1+D/d_i).
\end{equation}
Relate points with the same quotient image at consecutive stages. For
paired distances $D_i,D_{i+1}$, \eqref{high:distance} gives
$D_{i+1}\le(1+Ct_i/d_i)D_i+Ct_i$ and the same estimate with the
indices on the two distances interchanged. Here
\[
 \frac{t_{i+1}}{t_i}\asymp
 l_{i+1}\varepsilon_{i+1}e^{-3T_{i+1}},\qquad
 \frac{t_i}{d_i}=\varepsilon_i e^{-2T_i}.
\]
By \eqref{high:parameters}, $T_{i+1}-T_i\to\infty$. Thus
$\sum_{j\ge i}t_j\le Ct_i$ and
$\mathfrak b_i:=\sum_{j\ge i}t_j/d_j\le Ct_i/d_i$. The products of the
multiplicative factors from $i$ onwards are at most
$\exp(C\mathfrak b_i)=1+O(\mathfrak b_i)$. Iteration gives a uniform diameter bound and, for
any $N>i$,
\[
 |D_N-D_i|\le C\left(\sum_{j\ge i}t_j+
                \min(D_i,D_N)\sum_{j\ge i}t_j/d_j\right).
\]
Thus the finite stages form a Cauchy sequence in the Gromov--Hausdorff
distance. An unchanged ball in the original cap has fixed positive
volume. Bishop--Gromov comparison and the diameter bound give a
uniform positive lower bound for all unit-ball volumes.

Apply the construction of $\Omega$ in Section~\ref{sec:three}
to these quotient relations. The last distance estimate and the
diameter bound give the required uniform convergence. Thus all
addresses $\alpha\in\prod_{j\ge i_0}\{1,\ldots,m_j\}^p$ give points
$x_\alpha=[(o_i(\alpha))_i]$ of the same compact limit $X$, where
$o_i(\alpha)$ is the terminal center for the prefix through $i$.
Indeed each successive pair has the same quotient image. Agreement
through $i$ gives $D_i=0$, hence $d_X(x_\alpha,x_{\alpha'})\le Ct_i$.
First divergence at $j$ forces a crossing of a preserved annulus
at every later stage, giving distance at least $c'd_j$. The image
$E$ is compact, and its level-$i$ cylinders are $c'd_i$-separated.

Let $\mathfrak d_L$ compare pointed closed $L$-balls by the pointed
Gromov--Hausdorff distance, and let $r^{-1}X$ denote rescaling
distances by $1/r$. For fixed $L\ge1$ and $r\ge h_i$ we have
\[
 \sup_\alpha\mathfrak d_L\bigl((r^{-1}X,x_\alpha),
                  (r^{-1}X_i,o_i(\alpha))\bigr)
 \le C_L(t_i/r+\mathfrak b_i).
\]
Indeed, take $N\to\infty$ in the paired distance bound. For pairs
with one entry in the corresponding $Lr$-ball, the other entry
overshoots by at most $C_L(t_i+r\mathfrak b_i)$. All retained entries thus
lie within $2Lr$ of their centers for large $i$. The same local
bound applies to distances between them, and trimming along
minimizing segments gives the assertion. In particular the errors
at $h_i$ and $d_i$ are $O_L(\varepsilon_i)$ and
$O_L(\varepsilon_i e^{-2T_i})$, respectively.

At stage $i$ the collar from $r_c$ to $H_i=e^{T_i/4}h_i$ is exactly
round with parameter $\sigma_i=c_i^{\mathrm{rd}}(1+2b_i)$.
Each point of the $Lh_i$-ball on this collar has virtual radius at
most $Lh_i+r_c$. A path going to $H_i$ and back would cost at least
$2(H_i-Lh_i-r_c)>2Lh_i$ for large $i$. We may therefore collapse
the cap and the corresponding tip ball of the model cone to compare
ambient distances. This costs $O(r_c)$, since both intrinsic
diameters are $O(r_c)$. Dividing by $h_i$ and comparing angular
coefficients gives a total error at most
$C_L(\varepsilon_i+\varepsilon_i^2+|\sigma_i-c_\infty^{\mathrm{rd}}|)$
in $X$ relative to the limiting round cone.

We next bound from below the length of any path from a child center to
the boundary of the central region of the grid. In block units this
region is given by $|z|<1/16$, $\varrho<1/16$ and includes all regions
inserted at the child sites. On its graph and upper charts
$(z,\varrho)$ has uniformly bounded Lipschitz constant for intrinsic
distance. On the graph this follows from projection and the lower
bounds on the conformal factors. On the overlap use the preceding
derivative estimate, and in the normal chart use $A\asymp1$ and
$D_0'\le1$. To extend across each child, choose a fixed small $c>0$
and a smooth cutoff $\chi_2$ from zero to one on $[c,2c]$. On the
unchanged annulus $cl<u<2cl$ set
\[
  (\widehat z,\widehat\varrho)
  =(z_\alpha,0)+\chi_2(u/l)(z-z_\alpha,\varrho).
\]
Keep the map constant inside and unchanged outside. Here $u$ is the
homogeneous graph radius with bounded gradient, and both
$|z-z_\alpha|$ and $\varrho$ are $O(l)$, compensating for the
$O(l^{-1})$ cutoff derivative. Thus the map is uniformly Lipschitz on
the whole region, including all regions inserted at later stages. At
its boundary the map equals $(z,\varrho)$. Since $|z_\alpha|<1/32$,
reaching the boundary from a child requires either axial or transverse
variation of at least $1/32$. Thus the length of the path up to its
first exit is at least $c' S_i$ in physical units. These estimates
apply at every later stage and pass to distances of marked points in
the limit.

Fix $L\ge1$ and use $d_i$ as unit of length. Since
$S_i/d_i=l_i^{-1}\to\infty$, every ball of radius $4L+1$ about a child
center stays in the central region for large $i$. This also localizes
all minimizing paths needed to compare distances on the radius-$L$
ball. By the preceding correspondence estimate we can work at stage
$i$. At each site cut at the physical radius $S_i u_f=C_f'd_i e^{-T_i}$,
in the common collar where $U=Q=0$, and restore the homogeneous
graph tip. Both the tip and the removed piece have intrinsic
diameter $O(d_i e^{-T_i})$ in physical units, since the forward
neck ends at radial coordinate $h_i e^{T_i}$. The unchanged annuli
still separate the sites. The quotient argument of
\eqref{high:distance} costs $O_L(e^{-T_i})$ in spacing units, since
a path of bounded length meets only $O_L(1)$ distinct collapsed
points. Pair the marked center with the restored tip.

Use the actual coordinates $(z,\varrho)$, now translated axially
to the marked site and divided by $l_i$ relative to block units.
Here $\varrho=\rho$ near each tip, with $\rho$ rescaled likewise.
In the upper chart $w,D,D_0$ are also in spacing units.
Set $\eta_i=\sqrt{\varepsilon_i}$ and use the
reference metric
\[
 g_i^{\mathrm{prod}}=|dz|^2+(1+c_i^2)d\varrho^2+
                      \varrho^2d\vartheta^2.
\]
For $\varrho\ge\eta_i$ the restored metric differs from
$g_i^{\mathrm{prod}}$ by $O_L(\varepsilon_i+\tau_i)$ in relative
quadratic form on the enlarged comparison region. In the chart near the axis, the
height has axial derivatives $O(\varepsilon_i)$ and radial derivative
$c_i+O(\varepsilon_i)$, by \eqref{high:height} and the fixed cutoff
above unit height. The coordinate transition has relative error
$O(\varepsilon_i)$ as shown above. In the upper chart $\varrho=D_0(w)$
and $w$ is at least a fixed multiple of the spacing. The normal speed
formula gives
\[
 \frac{dw}{d\varrho}=a_{\rm g}^{-1}+O(\varepsilon_i^2),\qquad
 \frac{D_0(w)}w=a_{\rm g}+O(\varepsilon_i),\qquad
 \frac{D(w)}{D_0(w)}=1+O(\tau_i),
\]
where $a_{\rm g}=(1+c_i^2)^{-1/2}$ at this stage. For the middle
estimate, the difference of the unmodified normal speed from
$a_{\rm g}^{-1}$ is bounded by $C\min(1,\varepsilon_i^2/\rho^2)$.
Its integral from zero to any transverse radius is $O(\varepsilon_i)$. The last estimate and
$A=1+O(\tau_i)$ follow from \eqref{high:tailcontrol} and the
collar bounds. All remaining conformal factors are $1+O(\tau_i)$.

In the layer $\varrho\le\eta_i$ the restored metric dominates
$(1-O(\tau_i))|dz|^2$. At $\varrho=0$ the axial length element is at
most $(1+O(\tau_i))|dz|$ by the Lipschitz bound on $\beta$. A radial
segment from the layer to the axis has length $O(\eta_i)$. For the
lower distance estimate map into the reference product by
\[
 (z,\varrho,\vartheta)\longmapsto
 (z,(\varrho-\eta_i)_+,\vartheta).
\]
This continuous map is $(1+O_L(\tau_i))$-Lipschitz by the two region
estimates, and moves the reference points by at most $C\eta_i$. For
the opposite inequality replace the portion of a reference geodesic
between its first and last visits to the layer by two radial joins and
an axial segment. The projected axial length is bounded by the length
of the omitted portion. The resulting additive error is
$O_L(\eta_i+\tau_i)$. These length comparisons also hold along the axis.
In transverse Cartesian coordinates, an absolutely continuous
curve has zero transverse velocity almost everywhere on the set
of times spent on the axis, where the axial estimates apply.
Points of the restored ball satisfy $|z|+\varrho\le C_L$ by the
uniform projection bound. Conversely, bounded coordinates are
reachable at bounded cost by axial and radial paths. All required
reference geodesics and their modifications therefore lie in a
bounded coordinate range. This fits in the central region even
for a corner site, by the uniform margin in block units. Trimming
the compared balls as before gives a total pointed error at most
\[
 C_L\bigl(t_i/d_i+\mathfrak b_i+e^{-T_i}+\eta_i+\tau_i+|a_{\rm g}-a|\bigr)=o(1)
\]
relative to the limiting product. In the reference metric the
transverse arc length variable is $\varrho/a_{\rm g}$, so only the angular
coefficient changes on replacing $a_{\rm g}$ by $a$. Combining
this limit with the round cone obtained along the other sequence of
scales, we see that at every point of $E$ the set of tangent cones
contains the two cones
\begin{equation}\label{high:twocones}
 \R^p\times C(S^1_{2\pi a}),\qquad
 C(S^{n-1}(a^{1/(n-1)})).
\end{equation}
Their densities both equal $a$ by \eqref{high:density}. The round
link has diameter strictly less than $\pi$. The cone cosine law
therefore gives diameter strictly less than two for the closed
unit ball at the apex. A line with midpoint at distance $D$ from the apex would,
after rescaling a segment of length $2t$ about that point by
$1/(t+D)$, give points of this ball at distance tending to two. In the product cone the
singular set is precisely the $p$-plane over the tip since $a<1$.
Translation of a singular point in any Euclidean factor stays in
this plane, so the splitting rank is exactly $p$.

To see how the mass is distributed between consecutive generations,
suppose two addresses first differ at $j$, with index difference
$v=\alpha_j-\alpha'_j$. Then
\[
 c d_j|v|\le d_X(x_\alpha,x_{\alpha'})\le C d_j|v|.
\]
Indeed, at every later finite stage a path staying in the central
region must move by $d_j|v|$ in the physical $\widehat z$ coordinates.
One leaving the region costs at least $c'S_j$, and
$d_j|v|\le\sqrt p\,m_jd_j=S_j/32$. For the upper bound join the
two centers at stage $j$ by going up to a common height above $3l_j$
in block units and back at cost $O(d_j)$, and horizontally at cost
$O(d_j|v|)$. The bound passes to $X$ by the paired distance estimate
since $|v|\ge1$. In particular, every level-$i$ cylinder has diameter
at most $CS_{i+1}$.

Let $\mu$ be the pushforward of the product of the uniform
distributions at each level.
A level-$i$ cylinder has mass $N_i^{-1}$, where
$N_i=\prod_{j=i_0}^i m_j^p$. If $d_{i+1}\le r\le d_i$, compare all
points of $E$ in a ball of radius $r$ to one of them. Their addresses
agree through $i-1$ for large $i$, since $d_i/d_{i-1}\to0$, and the
level-$i$ indices differ by $O(1)$. Within each of these boundedly
many parents, the level-$(i+1)$ indices lie in a box of side
$Cr/d_{i+1}$. Thus at most
$C\min\{m_{i+1}^p,(r/d_{i+1})^p\}$ children of each parent occur.
Using $m_{i+1}d_{i+1}=S_{i+1}/(32\sqrt p)$ gives
\begin{equation}\label{high:frostman}
 \mu(B_r)\le \frac{C}{N_i}
           \min\{1,(r/S_{i+1})^p\},\qquad d_{i+1}\le r\le d_i.
\end{equation}
Write $L_i=\sum_{j=i_0}^i\log m_j=i^{17}/17+O(i^{16})$ and
$\lambda_j=S_{j+1}e^{T_{j+1}}/t_j\asymp1$. The full scale loss is
\[
 \begin{aligned}
 \Delta_i&:=\log(1/S_{i+1})-L_i\\
 &=\log(1/S_{i_0})+
 \sum_{j=i_0}^i\bigl(2T_j+T_{j+1}+128\log j+
                 \log(32\sqrt p/\lambda_j)\bigr).
 \end{aligned}
\]
In particular $\Delta_i\asymp i^3\log^2 i=o(L_i)$.
For $0<s<p$ we have
$\log(N_i S_{i+1}^s)=(p-s)L_i-s\Delta_i\to\infty$.
Since $\min(1,x^p)\le x^s$, \eqref{high:frostman} implies
$\mu(B_r)\le C_s r^s$ for every small $r$, including the gap
$S_{i+1}\le r\le d_i$. The mass distribution principle yields
$\dimH E\ge p$. At the endpoint the cylinder covers give
$N_iS_{i+1}^p=e^{-p\Delta_i}\to0$, hence $\HH^p(E)=0$.
By \eqref{high:twocones} and \eqref{intro:classical-bound},
$\dimH E=\dimH M_q(X)=p$ for every $1\le q\le p$.

\begin{lemma}
\label{high:positive-approximation}
Let $n\ge4$ and let $g_N$ be the finite-stage metrics on $S^n$
constructed above. For every sequence $0<\delta_N\le1$ tending to
zero there are smooth metrics $\widehat g_N$ on the same spheres with
\[
 \Ric_{\widehat g_N}>0,\qquad
 e^{-2\delta_N}g_N\le\widehat g_N\le e^{2\delta_N}g_N.
\]
They have uniformly bounded diameters and uniformly positive unit-ball
volumes at every center. Their Gromov--Hausdorff limit is the same $X$,
with the same compact set $E$ and the two tangent cones in
\eqref{high:twocones}.
\end{lemma}
\begin{proof}
In the unchanged outer cap write the metric as
$ds^2+f(s)^2g_{S^{n-1}(1)}$, with $s$ increasing toward the
closing pole. Its smooth concave profile joins an affine collar of
positive slope to a final segment of slope $-1$. On the open cap
$f>0$. Between a point of slope $0$ and one of slope $-1/2$, the
mean value theorem gives $s_*$ with $f''(s_*)<0$ and
$|f'(s_*)|\le1/2$. At $s_*$ the radial and tangential sectional
curvatures satisfy
\[
 K_{\mathrm{rad}}=-f''/f>0,\qquad K_{\mathrm{tan}}=(1-(f')^2)/f^2>0.
\]
Thus the Ricci tensor is positive definite there. The construction
already gives $\Ric_{g_N}\ge0$ everywhere.

The Aubin--Ehrlich deformation theorem applies to a closed connected
smooth manifold with nonnegative Ricci curvature whose Ricci tensor is
positive definite at one point. See Aubin \cite[\S6, pp.~397--398]{Aubin70}
and Ehrlich \cite[Theorem~5.1]{Ehrlich76}. For the
small-deformation form, \cite[Theorem~A.2]{MRS26} gives a smooth family
starting at the given metric with positive Ricci curvature for all
sufficiently small positive times. Apply this to each fixed
$(S^n,g_N)$. By compactness and continuity at time zero, choose a positive
time for which the two tensor inequalities of the lemma hold.

Write $D=\sup_N\diam(S^n,g_N)$ and
$v_*=\inf_{N,y}\Vol_{g_N}(B^{g_N}_1(y))>0$. Length comparison gives
$e^{-\delta_N}d_{g_N}\le d_{\widehat g_N}\le e^{\delta_N}d_{g_N}$,
so $\diam(S^n,\widehat g_N)\le eD$. The identity correspondence has
distortion at most $(e^{\delta_N}-1)D$. This gives
$\dGH((S^n,g_N),(S^n,\widehat g_N))\le (e^{\delta_N}-1)D/2$
by the correspondence bound. The triangle inequality gives convergence to $X$. For each $y$, the $\widehat g_N$-unit
ball contains $B^{g_N}_{e^{-\delta_N}}(y)$. Volume-form comparison
and Bishop--Gromov comparison for $g_N$ give
\[
 \Vol_{\widehat g_N}(B^{\widehat g_N}_1(y))
 \ge e^{-n\delta_N}\Vol_{g_N}(B^{g_N}_{e^{-\delta_N}}(y))
 \ge e^{-2n\delta_N}v_*\ge e^{-2n}v_*.
\]
The set $E$, its dimension, and its tangent cones were identified
intrinsically in this limiting metric space.
\end{proof}

We now prove sharpness of the frequency bound. Fix $q$ and write
$k=q-1$ and $d_0=n-q-1$. Use the preceding
construction in dimension $d_0+2$ when $d_0\ge2$, and the construction
of Section~\ref{sec:three} with the parameters \eqref{three:parameters}
when $d_0=1$. Fix the initial generation, all slope data and a
flat $k$-torus, interpreted as a point for $k=0$. We will take
products with this torus. They preserve nonnegative Ricci curvature
at every finite stage and preserve noncollapse, since a product
unit ball contains the product of the two radius-$1/\sqrt2$ balls.
Let $Y$ be the limiting round cone in the chosen construction.
Its link has radius strictly less than one, so the singular set
of $\R^k\times Y$ is precisely $\R^k$ times the apex. As above,
this precludes splitting $\R^q$. By the proof of
Lemma~\ref{prelim:fixed-window} the pointed unit ball at the origin
has positive distance to the $q$-splitting family. Fix $b_*>0$
smaller than half this distance before choosing $\theta$.
For $0<\theta<1$, set
\[
 W_i=\frac{\theta}{1-\theta}\log m_i.
\]
Leave the geometry outside the inner round collar unchanged and
extend the collar towards its virtual apex. Write
$Y_i=C(S^{d_0+1}(\sigma_i))$ for its cone, where
$\sigma_i=\sqrt{a_i}\pi_i$ for $d_0=1$ and
$\sigma_i=c_i^{\mathrm{rd}}(1+2b_i)$ otherwise. In the radial
coordinate $u$ from this apex the sphere radius is exactly $\sigma_i u$.
Set the excision and smoothing radii to
$t_i=\varepsilon_i e^{-W_i}h_i$ and $r_{c,i}=\varepsilon_i t_i$,
respectively. In dimension three this requires first translating
$u=r+c_i/\pi_i$, since the old sphere radius was
$\sqrt{a_i}(\pi_i r+c_i)$ with $0\le c_i\le C\varepsilon_i^2h_i$.
Thus the actual logarithmic extension at the excision surface is
\[
 \log\frac{\varepsilon_i h_i+c_i/\pi_i}{t_i}
 =W_i+\log\left(1+\frac{c_i}{\pi_i\varepsilon_i h_i}\right)
 =W_i+O(\varepsilon_i).
\]
At the smoothing seam the corresponding increment is $W_i+O(1)$.
Neither error affects the limiting frequency.

To smooth the tip, take a smooth nondecreasing cutoff $\chi$ equal to
zero near $0$ and one near $1$. Put
\[
 f_i(v)=\int_0^v[1-(1-\sigma_i)\chi(w)]\,dw,\qquad
 \lambda_i=\sigma_i r_{c,i}/f_i(1).
\]
Use the warping function $\lambda_i f_i(v/\lambda_i)$ for
$0\le v\le\lambda_i$. It equals $v$ near the pole and
$\sigma_i(v-\lambda_i+r_{c,i})$ near the seam. Concavity and the
slope bounds $0<f_i'\le1$ give nonnegative sectional curvature.
Write $F_{i+1}^{\rm end}\asymp e^{T_{i+1}}$ for the terminal
sphere radius of the next reverse neck in its own units. Its
derivative with respect to arc length is $\sigma_i$ by
\eqref{three:slope-match} or \eqref{high:slopematch}, using the
reversed volume transport of Lemma~\ref{high:neck} in the latter
case. Thus $S_{i+1}=\sigma_i t_i/F_{i+1}^{\rm end}$ matches both
affine germs after translation. Neither slope recurrence involves
$W_i$, so $\sigma_i\to\sigma_\infty\in(0,1)$ with the same model
$Y=C(S^{d_0+1}(\sigma_\infty))$ for all $\theta$. In both cases
\[
 \frac{t_{i+1}}{t_i}\asymp l_{i+1}\varepsilon_{i+1}
 e^{-W_{i+1}-3T_{i+1}},\qquad
 \frac{t_i}{d_i}=\varepsilon_i e^{-W_i-2T_i}.
\]

Fix an address $\alpha$. Work at any stage $N>i$ with marked
center $x=o_N(\alpha)$ and write $F_i$ for the closed region
inserted inside $u=t_i$ at this site, including later changes.
For $d_0=1$ the successive ratios of $N_it_i$ are now bounded by
$C\varepsilon_{i+1}e^{-W_{i+1}-3T_{i+1}}$ since
$m_{i+1}l_{i+1}=1/16$. Hence the intrinsic diameter estimate
$Ct_i$ of Section~\ref{sec:three} still holds. For $d_0\ge2$
the annuli separating the sites are unchanged. Iterating
\eqref{high:distance} with the new radii for two points of $F_i$
paired with the same stage-$i$ center bounds their ambient distance
by $Ct_i$. If a minimizing path leaves $F_i$, replace the portion
from first exit to last reentry by a shortest arc in $\partial F_i$.
This costs at most $\pi\sigma_i t_i$ in total since the boundary is
round, proving the same intrinsic diameter bound. These summability
estimates give the marked compact limit as above in both cases.
The fixed outer cap and the diameter bound again give noncollapse.

Consider every radius in the interval
\[
 e^{\sqrt{W_i}}t_i\le r\le h_i/8.
\]
First compare the noncompact cone model and the first factor alone.
Pair the common annulus $t_i\le u\le2r$ identically, and relate all of
$F_i$ to the closed tip ball of radius $t_i$ in $Y_i$, pairing $x$
with the apex. Both sets have diameter $O(t_i)$. Distances on these
regions change by at most $Ct_i$. Indeed, a path that reaches $u=h_i$
and returns has length at least $2(h_i-2r)$, whereas a path through
the inner region can be chosen to have length at most $4r+Ct_i$. Thus
we can compute ambient distances in the common outer collar together
with the respective inner regions. Collapsing each inner region to a
point gives the same quotient in both cases. After deleting repeated
visits to this point, lifting a path costs at most the intrinsic
diameter of the corresponding inner region. The bounds hold for large $i$ uniformly
over the interval since $t_i/r\le e^{-\sqrt{W_i}}$.

Take the product of this correspondence with the identity on
the torus ball of radius $2r$ about the given torus point. For
large $i$ that ball, with the ambient distance, is isometric to
the Euclidean ball since $4r$ is below the injectivity radius.
The torus coordinate is retained for every pair over $F_i$.
The distortion remains at most $Ct_i$ by
\[
 \left|\sqrt{a^2+c^2}-\sqrt{b^2+c^2}\right|\le |a-b|
 \qquad(a,b,c\ge0).
\]
Both radius-$r$ product balls are covered by the regions just
compared, since a point within distance $r$ of $x$ has $u\le r+t_i$
outside $F_i$. Discard pairs for which both entries lie outside their
respective closed radius-$r$ balls. Both balls remain covered. Since
the base points are paired, any remaining exterior entry lies at most
$Ct_i$ beyond its ball. Moving it to the boundary along a minimizing
segment adds at most $2Ct_i$ to the distortion. Comparing the angular
coefficients shows that replacing $Y_i$ by $Y$ changes distances by
$O(r|\sigma_i-\sigma_\infty|)$. Thus the pointed distance of the
normalized product ball to the model ball is bounded by
\[
 C\bigl(e^{-\sqrt{W_i}}+|\sigma_i-\sigma_\infty|\bigr)=o(1)
\]
uniformly over addresses, torus points, and radii in this interval.
For fixed $i$ and $r$ let $N\to\infty$. The same bound holds at
$x_\alpha$ in the limit, with constants independent of $r$ in the
indicated range. The distance to the comparison family changes by
at most this error. Hence every radius in the interval is bad for
$b_*$ for all sufficiently large $i$.

The intervals are eventually nonempty and disjoint since
$W_i\to\infty$ and $h_{i+1}/t_i\asymp l_{i+1}e^{-3T_{i+1}}$.
The $i$th interval has logarithmic length
$W_i-\sqrt{W_i}+128\log i-\log8$. Counting only complete dyadic
shells loses at most two shells per interval. Write
$L_i=\sum_{j=i_0}^i\log m_j\sim i^{17}/17$. In both constructions
\[
 \log(S_i/t_i)=\log m_i+W_i+2T_i+128\log i+O(1),\qquad
 \log(t_i/S_{i+1})=T_{i+1}+O(1).
\]
Thus $\log(1/t_i)$ and $\log(1/S_{i+1})$ both equal
$L_i/(1-\theta)+O(i^3\log^2 i)$, since $T_j=O(j^2\log^2 j)$.
Let $A_J$ count bad shells with $1\le j\le J$. At
$J_i'=\lfloor\log_2(1/t_i)\rfloor$ all complete shells in these
intervals through $i$ have been counted, apart from a fixed initial
segment. As $\sum_{j=i_0}^i\sqrt{W_j}=O_\theta(i^9)$,
\[
 \frac{A_{J_i'}}{J_i'}\ge
 \frac{\theta L_i/(1-\theta)-O_\theta(i^9)}
      {L_i/(1-\theta)+O(i^3\log^2 i)}\longrightarrow\theta.
\]
This gives upper frequency at least $\theta$ at every address and
every torus position.

The unchanged annuli and projected coordinates give
\eqref{high:frostman} with exponent $d_0$ and
$N_i=\exp(d_0L_i)$. When $d_0=1$ combine
\eqref{three:mass-bounds} on $[S_{i+1},d_i]$ with its next instance
on $[d_{i+1},S_{i+1}]$, using
$d_{i+1}N_{i+1}=S_{i+1}N_i/16$. The counting argument only uses the
unchanged part of the row and coordinates constant on each insertion.
For every $0<s<d_0(1-\theta)$,
\[
 \log(N_i S_{i+1}^s)=
 \left(d_0-\frac{s}{1-\theta}\right)L_i+o(L_i)\longrightarrow\infty.
\]
Since $\min(1,u^{d_0})\le u^s$, the address measure of every
small ball is at most $C_s r^s$. For the product
with the normalized torus volume measure, the corresponding bound is
$C_s' r^{s+k}$. Letting $s$ increase to the endpoint yields a
dimension lower bound of
\[
 k+d_0(1-\theta)=n-2-\theta(n-q-1).
\]
The upper bound \eqref{reg:global-frequency} gives equality.
At $\theta=1$, truncate $Y$ at a fixed radius and close the outer end
with a fixed concave rotational cap. Smooth the tip at radii tending
to zero as above. In this factor, collapsing the smoothing cap and
the corresponding cone tip ball to points gives a correspondence of
vanishing distortion, since both diameters tend to zero. Take its
product with the identity on the same flat $k$-torus.
The unchanged outer region and the uniform diameter bound ensure
noncollapse of the smooth approximations with nonnegative Ricci
curvature. Every sufficiently small shell at every point
of the tip times the torus is bad for the same $b_*$, giving the
required lower bound $k$. Here the tangent cone is unique at the
tip times the torus. Equality concerns the global bound
\eqref{intro:frequency-global}.
% ----- end of sections/sec5_high_dimensional -----
% ----- sections/sec6_capacity -----
\section{Sharp packing bounds at a single scale}\label{cap:section}

We fix the thresholds in the definitions of $S^{\mathrm{all}}_{n,q}$
and $S^{\rank=q}_{n,q}$ before varying $\mathsf H=R/h$.
All constants below may depend on these thresholds. For the smooth
approximating examples we evaluate the volume ratio at the positive
scale $h/10$ in \eqref{intro:finite-density}. We use fixed smooth
cutoff functions with values in $[0,1]$, constant near each endpoint.
On an interval $[a_1,a_2]$ we evaluate them at $(r-a_1)/(a_2-a_1)$
unless otherwise specified.

Put $p=n-2$. For $q\le p$ the classes of comparison products are
nested, so $d_p\ge d_q$. At the last $q$-bad radius the ball
is therefore also $p$-bad. This supplies the test radius
$\rho_z=r_z$ at $y_z=z$ in the last assertion of
Corollary~\ref{reg:equal-capacity}. No information on $d_p$ at
larger radii is required. Hence
\begin{equation}\label{cap:upper-all}
 S^{\mathrm{all}}_{n,q}(\mathsf H)
       \le \frac{C\mathsf H^p}{1+\log\mathsf H}.
\end{equation}
By monotonicity of the volume ratio, the density gap persists
at every larger radius. The packing estimate requires no further
rank restriction on the ambient ball.

In the rank-$q$ class the centers are $h$-separated, since the
balls are disjoint and $r_z>h/2$. For a nonempty family,
$B_{2R}(y)$ contains a ball $B_R(z)$, so \eqref{intro:scale-volume}
gives $\HH^n(B_{2R}(y))\ge 2^{-n}v_*(2R)^n$.
Apply \eqref{pack:count} with $j=q$, $l=h$, $u=2R$,
$K_0=4c_*$ and $\eta=\eta_{\rm rank}$. Only the subinterval
$[h,2R]$ of the prescribed window $[h/10,16R]$ is used.
Since $(2R/h)^q=2^q\mathsf H^q$, we obtain
\begin{equation}\label{cap:upper-rank}
 S^{\rank=q}_{n,q}(\mathsf H)\le C\mathsf H^q.
\end{equation}

\phantomsection\label{cap:cells}%
For the lower bounds, we construct two types of graph cells using the same local model. Let
$z\in\R^j$, $w\in\R^{d+1}$, $\rho=|w|$, $m=j+d$, and $j,d\ge1$.
For the unrestricted bound $(j,d)=(p,1)$. For the fixed-rank bound
$(j,d)=(1,n-q-1)$ and we later take a product with a flat
$(q-1)$-torus. Here one choice of cell suffices for all large
$\mathsf H$. This allows the length of the neck to depend on the
smoothing parameter without any prescribed rate.

Fix $a<1$ sufficiently close to one. Intersect the graphs of
\[
 c(t)H_t,\qquad H_t=(|w|^2+t^2|z|^2)^{1/2},\qquad 0<t\le1,
\]
with the ambient unit sphere. Choose $c(t)>0$ so the link volume
divided by $|S^m|$ is $a^d$. Indeed, the volume integrand over the
round sphere, with $L=(1+c^2H_t^2)^{-1/2}$, is
$L^m(1+c^2L^2|\nabla_{S^m}H_t|^2)^{1/2}$.
Its integrated derivative at $c^2=0$, divided by $|S^m|$, is at most
\[
 \tfrac12\left(\frac{j}{m+1}-m\frac{d+1}{m+1}\right)=-d/2.
\]
Here $H_t\ge |w|$ and $|\nabla_{S^m}H_t|\le |z|$. The second derivative
in $c^2$ is uniformly bounded. Thus the small positive solution
exists, stays in a compact subinterval of $(0,\infty)$, and is
smooth for $t>0$. Dominated convergence and the product metric
of the graph $c(0)|w|$ give
\begin{equation}\label{cap:higher-density}
 (1+c(0)^2)^{-1/2}=a,\qquad a^d=(a^{d/m})^m.
\end{equation}
The cone at $t=0$ is $\R^j\times C(S^d(a))$. The link at $t=1$
is round of radius $a^{d/m}$. For every $t>0$ the graph Hessian
is positive on directions transverse to the radial kernel, so the
spherical Gauss equation gives sectional curvature strictly above one.

Fix $0<\varepsilon\ll1$. Pull the links on $[\varepsilon,1]$ back
to a common volume form. In the radial parametrization write
their volume forms as $f_t\,dV$ relative to the unit sphere.
Solve $\Delta u_t=-\partial_t f_t$ with mean zero and take the
flow of $\nabla u_t/f_t$ starting at the identity at $t=1$.
By the continuity equation the pullback volume form is constant
along the flow. The resulting diffeomorphisms are smooth and
$O(j)\times O(d+1)$-equivariant. We use the final diffeomorphism
to identify the end of the neck with the graph.
For the resulting family $h_t$ let
$\Ric_{h_t}\ge(m-1+\lambda_\varepsilon)h_t$ with
$\lambda_\varepsilon>0$. Let $B_\varepsilon\ge1$ bound its speed,
the derivative of the speed, and its divergence in the norms of
\eqref{high:neckradial}--\eqref{high:necktangent}.

Choose $0<b\le\varepsilon$ so that $(1+b)a^{d/m}<1$ and
$(m-1)((1+b)^2-1)<\lambda_\varepsilon/4$. Write $h_0=e^{-2T}$
and use $dr^2+A(r)^2 h_{t(r)}$. At the round center decrease
$A'$ smoothly from $a^{-d/m}$ to $1+b$ inside
$r_c=\varepsilon^2h_0$, taking $A(0)=0$ and a linear germ at zero.
Use the round link up to $r=h_0$. On $0\le x=\log(r/h_0)/T\le1$
take $t=1-(1-\varepsilon)\chi(x)$ with a fixed increasing
transition supported in $(1/3,2/3)$ and prescribe
$dA'/dx=-b\kappa(x)$, where
the density $\kappa\ge0$ has compact support in $(0,1)$, integral one, and a
positive lower bound on $[1/3,2/3]$. Both ends are constant in $t$
and affine in $A$. The ratio $A/r$ is bounded above and below.
On the transition interval the radial component of $r^2\Ric$ is at
least $c b/T-C B_\varepsilon^2/T^2$, the norm of the mixed block
is at most $C B_\varepsilon/T$, and the tangential block is bounded below by
$c\lambda_\varepsilon-C(B_\varepsilon+B_\varepsilon^2)/T$.
These follow from the trace-free shape formulas in
Section~\ref{high:section} with slice dimension $m$.
To keep half the tangential margin and absorb the squared mixed
norm divided by this margin into the radial entry, it suffices to take
\[
 T\ge C\left(1+\frac{B_\varepsilon+B_\varepsilon^2}{\lambda_\varepsilon}
 +\frac{B_\varepsilon^2(1+\lambda_\varepsilon^{-1})}{b}\right).
\]
Where the link is fixed, the same conclusion follows
from $A''\le0$ and the bounds on the slope. Since the final slope
equals one, the radial coordinate $U=A(r)$ agrees with the graph
radius to all orders. The slope bounds give
$0\le A(r)-r\le br+(a^{-d/m}-1)r_c$ throughout, also on the affine
extension in the graph chart. The modified region has diameter $O(e^{-T})$. We always take
$e^{-T}\ll\varepsilon^2$.

To join the cells, fix the interpolation profiles before choosing
$\varepsilon$. All subsequent bounds use $\varepsilon$ sufficiently
small depending on these profiles, the dimension, and the chosen
density. Choose a smooth nonnegative $\beta^2$ equal to
$|z-z_\alpha|^2$ for $|z-z_\alpha|\le1/4$ and equal to 1 outside
the $1/3$-balls, using a fixed positive interpolation. Centers are
at least one unit apart. Put $c_{\rm g}=c(\varepsilon)$ and write
\[
 \mathfrak h=c_{\rm g}\sqrt{\rho^2+\varepsilon^2\beta^2}.
\]
In $1<\rho<2$ cut this height smoothly to a common function,
either $c_{\rm g}\rho$ for a periodic row or
$\mathfrak h_0=c_{\rm g}\sqrt{\rho^2+\varepsilon^2}$ for an isolated
cell. The $C^2$ change there is $O(\varepsilon^2)$.
In the annuli of interpolation in $z$, the Hessian is the sum
of the pullback of the Hessian of a norm and
$c_{\rm g}\varepsilon^2\beta D^2\beta/
\sqrt{\rho^2+\varepsilon^2\beta^2}$. As in
\eqref{high:secondfundamental}, the second fundamental form
is bounded below by $-C\varepsilon^2/(\rho+\varepsilon)$,
its norm is at most $C/(\rho+\varepsilon)$, and each unit
spherical direction contributes at least $c/(\rho+\varepsilon)$.
These bounds also hold in the height transition. The Gauss
equation bounds the negative sectional curvature there by
$C\varepsilon^2/(\rho+\varepsilon)^2$. Elsewhere the unchanged
graph is convex. The estimates extend to the smooth axis in
Cartesian coordinates. In fact, on each axial ray with unit
direction $e$ let $B(t)=\beta(z_\alpha+te)$. Somewhere on
$[1/4,1/3]$ one has $B''<0$ since $B'$ falls to zero.
At $\rho=0$ the axial and transverse Hessians of the height are
$c_{\rm g}\varepsilon D^2\beta$ and
$c_{\rm g}I/(\varepsilon\beta)$, and the mixed block vanishes.
For the graph unit direction $\widehat e$ induced by $e$, Gauss gives
\[
 \Ric_{\rm graph}(\widehat e,\widehat e)
   =(d+1)c_{\rm g}^2\,\frac{B''}{B}+O(\varepsilon^2).
\]
Thus shrinking $\varepsilon$ alone leaves a negative term.

For $\rho\le4$ take a smooth convex $\Phi$ as in
Section~\ref{high:section}, zero below $c_2\varepsilon$, with derivative
one above $2c_2\varepsilon$. Take $c_2>0$ small enough that the
latter range contains every transition, and put
$v=K\varepsilon\Phi(\mathfrak h)$. The conformal factor $e^{-2v}$
is one on the inserted neck. Before adjoining flat factors the
dimension is $m+1$, so for the graph metric $g$ we use
\[
 \Ric_{e^{-2v}g}-\Ric_g=(\Delta v)g+
 (m-1)(\Hess v+dv\otimes dv-|dv|^2g).
\]
In the two transition regions the
trace of the height Hessian is bounded below by
$(c-C\varepsilon^2)/(\rho+\varepsilon)$, using a spherical
direction and \eqref{prelim:graph}. Impose $C\varepsilon^2\le c/2$.
Thus $\Delta v\ge cK\varepsilon/(2(\rho+\varepsilon))$ there.
Relative to this positive scalar, the negative parts of the old
Ricci tensor, the Hessian term and the gradient square are bounded
in operator norm by $C/K$, $C\varepsilon^2$ and $CK\varepsilon$,
respectively. Choose $K$ large and then $\varepsilon$ small.
In the convex part where
$\Phi'>0$ the lower bound has the additional factor $\Phi'$ and
the square has factor $(\Phi')^2$. The estimate thus holds even
where the derivative is small. Where the correction vanishes,
the metric is unchanged.
The argument uses only $j,d\ge1$, including $j=d=1$.

\hypertarget{cap:comparison}{}We next compare distances in the graph cells. On any bounded graph region outside the replaced tips, the
axial derivatives of the height are $O(\varepsilon)$. For
$\rho\ge\sqrt\varepsilon$ the radial derivative differs from
$c_{\rm g}$ by $O(\varepsilon)$. The metric there is uniformly close
as a quadratic form to
\[
 |dz|^2+(1+c_{\rm g}^2)d\rho^2+\rho^2g_{S^d}.
\]
For a lower length comparison use the map replacing $\rho$ by
$(\rho-\sqrt\varepsilon)_+$ in this model. Inside the layer
its only nonconstant coordinate is $z$, whose projection has
norm at most $1+O(\varepsilon)$. For the reverse comparison
replace the portion of a model minimizing segment in the layer
by two radial segments and the intervening axial segment.
A product geodesic has a single such portion, since squared
transverse radius is convex along a cone geodesic. The replacement
adds $O(\sqrt\varepsilon)$ to the length, apart from the small
multiplicative distortion. The same argument on every fixed bounded set, with
$t$ in place of $\varepsilon$, proves pointed convergence of
the homogeneous graphs to the cone at $t=0$.

For the comparison with several cells first replace each smooth
region inserted up to $U=A(e^{-T})$ by the original graph tip. The metrics
agree outside these disjoint regions. Each region has intrinsic
diameter $O(e^{-T})$ on both sides by radial travel. Given a path
of length $\ell$, replace the portion from its first entry into
a region to its last exit by a path in the corresponding region
of the other space. Repeat on the rest of the path. An endpoint
in one of these regions may be matched to any point of its
counterpart. By axial projection and the spacing of the centers,
the length of the path between successive distinct regions has
a fixed positive lower bound. Hence the total extra length is
at most $Ce^{-T}(1+\ell)$ in either direction. In the space with
the tips restored the axial segment in the thin layer is available
even across a center. This argument applies on any comparison
region containing the minimizing segments and the replacement paths
used below. At radii $s\ge s_0>0$
it gives normalized error at most $Ce^{-T}(1+s^{-1})$.

To prove a matching lower bound for \eqref{cap:upper-all} we use
$p$ independent axial coordinates. Let $\Sigma$ be a surface with metric
$g_\Sigma$, and let $u$ be any smooth function on
$\R^p\times\Sigma$. Define
\begin{equation}\label{cap:anisotropic}
 g_u=e^{-2u}|dz|^2+e^{(p-2)u}g_\Sigma.
\end{equation}
Indices $i,j$ refer to the Euclidean coordinates and indices
$a,b$ to $\Sigma$. All derivatives in the next formula are for
the reference product metric.

\begin{lemma}\label{cap:ricci-identity}
The horizontal covariant components of the Ricci tensor of
\eqref{cap:anisotropic} satisfy
\begin{equation}\label{cap:double-cancellation}
 (\Ric_{g_u})_{ij}
 =\left(\Delta_z u+e^{-pu}\Delta_\Sigma u
                   -p e^{-pu}|\nabla_\Sigma u|^2\right)\delta_{ij}
                   +p(1-p/2)u_i u_j.
\end{equation}
On a region where $|u|\le B$, the mixed block and the change
of the vertical block from its constant-rescaling value are bounded
in the reference product frame by
$C(p,B)(|\nabla^2u|+|du|^2)$, where one may take
$C(p,B)=C_p(1+e^{pB})$.
\end{lemma}

\begin{proof}
Write $g_u=e^{-2u}\widetilde g$, where
$\widetilde g=|dz|^2+e^{pu}g_\Sigma$. The Christoffel symbols
with horizontal indices are
\[
 \widetilde\Gamma_{ij}^k=\widetilde\Gamma_{ij}^a=0,
 \quad\widetilde\Gamma_{ia}^b=\frac{p}{2}u_i\delta_a^b,
 \quad\widetilde\Gamma_{ab}^i=-\frac{p}{2}u_i\widetilde g_{ab}.
\]
The purely vertical symbols differ from those of $g_\Sigma$ by
\(\frac p2(u_a\delta_b^c+u_b\delta_a^c-u^c(g_\Sigma)_{ab})\).
In the formula for $\Ric_{ij}$ the only nonzero derivative term
is $-\partial_j\widetilde\Gamma_{ia}^a=-pu_{ij}$, and the product
term is $-\widetilde\Gamma_{ia}^b\widetilde\Gamma_{jb}^a
=-p^2u_iu_j/2$. Hence
\[
 (\Ric_{\widetilde g})_{ij}=-pu_{ij}-\frac{p^2}{2}u_i u_j,
 \qquad (\Hess_{\widetilde g}u)_{ij}=u_{ij}.
\]
Since $\dim\Sigma=2$, the volume factor of $\widetilde g$ is
$e^{pu}$ and its vertical inverse factor is $e^{-pu}$. The
divergence formula therefore yields
\[
 \Delta_{\widetilde g}u=\Delta_z u+p|\nabla_z u|^2
                           +e^{-pu}\Delta_\Sigma u,
 \quad |du|_{\widetilde g}^2=|\nabla_z u|^2
                           +e^{-pu}|\nabla_\Sigma u|^2.
\]
Insert these identities into the conformal Ricci formula
\[
 \Ric_{g_u}=\Ric_{\widetilde g}+p\Hess_{\widetilde g}u
    +p\,du\otimes du+
       (\Delta_{\widetilde g}u-p|du|_{\widetilde g}^2)\widetilde g.
\]
The $u_{ij}$ terms cancel. The scalar terms involving
$|\nabla_z u|^2$ also cancel. The remaining terms are precisely
\eqref{cap:double-cancellation}. Write $D_u$ for the coefficient of
$\delta_{ij}$ there. The same connection gives
$(\Ric_{\widetilde g})_{ia}=-pu_{ia}/2$. In the vertical block it
adds $-(p/2)\Delta_\Sigma u\,g_\Sigma$ to $K_\Sigma g_\Sigma$
and $-(p/2)(\Delta_z u+p|\nabla_z u|^2)\widetilde g_{ab}$
in components. After the conformal change this gives
\[
 \begin{aligned}
 (\Ric_{g_u})_{ia}&=\tfrac p2 u_{ia}+p(1-p/2)u_i u_a,\\
 (\Ric_{g_u})_{ab}&=[K_\Sigma+(1-p/2)e^{pu}D_u](g_\Sigma)_{ab}\\
 &\quad+p(\Hess_\Sigma u)_{ab}+p(1-p)u_a u_b .
 \end{aligned}
\]
In particular the curvature term has coefficient one, independently
of $u$, and the derivative terms obey the asserted bound.
\end{proof}

In the \hyperref[cap:cells]{local graph construction}, take $(j,d)=(p,1)$, including $p=1$.
Use one isolated cell. From now through the array construction
$\zeta$ denotes a small positive real parameter in the transverse
curvature bound. Outside a fixed ball the uncorrected metric is
an exact product
\[
 |dz|^2+ds^2+f_0(s)^2d\vartheta^2,\qquad
 ds=\sqrt{1+(\mathfrak h_0')^2}\,d\rho,\qquad f_0(s)=\rho.
\]
Change the circular radius from $\rho$ to $\phi(\rho)$, where
\begin{equation}\label{cap:surface-background}
\begin{gathered}
 \phi(0)=0,\qquad \phi'(0)=1,\\
 -\phi''(t)=\zeta\,\xi(t/\varepsilon)t(1+t^2)^{-(2+\alpha)/2},
 \qquad 0<\alpha<1.
\end{gathered}
\end{equation}
Here $\xi$ is zero on $[0,1/8]$ and one on $[1/4,\infty)$.
Choose $0<\varepsilon\ll \zeta\ll1$. Then
$\phi'\ge1-C\zeta>0$ and $0<\rho\phi'/\phi\le1$.
Outside the neck write the graph metric as
$g_B+\rho^2d\vartheta^2$. The base sectional curvatures are
unchanged, and the mixed sectional form $-\Hess_B\rho/\rho$
becomes
\[
 \frac{\rho\phi'}{\phi}\frac{-\Hess_B\rho}{\rho}
           -\frac{\phi''}{\phi}\,d\rho\otimes d\rho.
\]
The multiplier lies in $[1-C\zeta,1]$ and the added form is
nonnegative. The angular Hessian of the height has the same
multiplier. The base Hessian is unchanged. Thus the lower
bounds and absorption for $v$ above hold after this modification.
It is the identity on the neck since $e^{-T}\ll\varepsilon$.

Put $f=\phi(f_0)$ and $g_\Sigma=ds^2+f^2d\vartheta^2$. The
resulting background satisfies
\begin{equation}\label{cap:background-estimates}
\begin{gathered}
 K_\Sigma=-f''/f\ge c\zeta(1+s)^{-2-\alpha},\qquad
 f'\ge c,\qquad f''\le0,\\
 |f-a_0s|\le C(\varepsilon+\zeta)(1+s)^{1-\alpha}.
\end{gathered}
\end{equation}
In this section $a_0=(1+c_{\rm g}^2)^{-1/2}\phi'(\infty)$ denotes
the limiting slope after the circular correction. For
$\rho\le\varepsilon/4$ the unmodified graph has curvature
\[
 \frac{\mathfrak h_0'\mathfrak h_0''}{\rho(1+(\mathfrak h_0')^2)^2}\ge c/\varepsilon^2,
\]
so the lower bound holds even where the cutoff in
\eqref{cap:surface-background} vanishes. Above $\varepsilon/4$ use
$f''=\phi''(f_0)(f_0')^2+\phi'f_0''$ with $f_0'\asymp1$ and
$f_0''\le0$. Writing $a_\varepsilon=(1+c_{\rm g}^2)^{-1/2}$,
integration of $0\le f_0'-a_\varepsilon\le
C\varepsilon^2/(s^2+\varepsilon^2)$ and of the prescribed $\phi''$ gives
\[
 |f_0-a_\varepsilon s|\le C\varepsilon,\qquad
 0\le \phi(\rho)-\phi'(\infty)\rho
       \le C\zeta(1+\rho)^{1-\alpha}.
\]

Choose
\begin{equation}\label{cap:ellipsoid}
 \psi'(s)=\frac{4}{f(s)}\int_0^s f(t)\,dt,\quad\psi(0)=0,
 \quad Q=|z|^2+\kappa\psi(s),\quad r=\sqrt Q,
 \quad\tfrac12\le\kappa\le2.
\end{equation}
Then $\Delta_\Sigma\psi=4$. Concavity of $f$ and $f(0)=0$
give $0\le f'(s)\int_0^s f(t)\,dt\le f(s)^2/2$, by comparison
with $\int_0^s f'(t)f(t)\,dt$. Thus $2\le\psi''\le4$.
The angular Hessian is
$\psi'f'/f$, also bounded. At zero, $f$ is smooth and odd with
$f'(0)=1$, so $\psi=s^2+O_\varepsilon(s^4)$ is smooth and even.
We have $s^2\le\psi\le2s^2$. Integrating
\eqref{cap:background-estimates} in \eqref{cap:ellipsoid} gives
\begin{equation}\label{cap:ellipsoid-error}
 |\psi'-2s|\le C(\varepsilon+\zeta)(1+s)^{1-\alpha},\qquad
 \frac{|(\psi')^2-4\psi|}{r^2}
       \le C(\varepsilon+\zeta)r^{-\alpha}\quad(r\ge R_0).
\end{equation}

Choose $R_1$ fixed and large so the graph background is an exact
product for $r\ge R_1$, uniformly in $\kappa$. Retain the height
correction up to $2R_1$. The preceding convex-region calculation
extends to this fixed range by decreasing $\varepsilon$, since
$\Delta v\ge c_{R_1}K\varepsilon\Phi'$ there on the product
and the gradient square has an extra factor $K\varepsilon\Phi'$.
On the product annulus start the anisotropic deformation with
$u=\mu G(Q)$, where $G$ is smooth, convex, and nondecreasing, is zero
for $r\le R_1$, and has derivative one for $r\ge2R_1$.
Put $\mu=C_1\varepsilon$. On $2R_1<r<3R_1$ cut the old height
potential $v(s)$ to zero and use
$e^{-2\chi(r)v(s)}g_u$. The terms created by differentiating
$\chi$ are $O(C_{R_1}\varepsilon)$ because $v$ and $dv$ are
$O_{R_1}(\varepsilon)$. The retained product Hessian of $v$
is nonnegative by convexity of $\mathfrak h_0$ in $s$ and $f'>0$.
Here $\partial_s^2\mathfrak h_0=
\mathfrak h_0''/(1+(\mathfrak h_0')^2)^2$ in terms of $\rho$
derivatives. With $B_G=G'+G''|dQ|^2$, the change of connection
in this Hessian is $O(\varepsilon\mu B_G)$.
On the annulus where $\chi=1$ the scalar $\Delta v$ absorbs the
conformal gradient square by the same argument as on the convex
graph. On the cutoff annulus, retain the nonnegative tensor
$\chi\Hess v$ of the reference product together with its nonnegative
trace taken with $g_u$. We need no smallness of $v_{ss}$ near the axis.

Fix also $R_0>4R_1$. On $R_1\le r\le R_0$ the chain rule gives
$|\nabla^2 u|\le C\mu B_G$, $|du|^2\le C\mu^2 B_G$ and
\[
 \begin{aligned}
 \Delta_z u+e^{-pu}\Delta_\Sigma u
 &=\mu(2p+4\kappa e^{-pu})G'\\
 &\quad+\mu G''\big(4|z|^2+e^{-pu}\kappa^2(\psi')^2\big)
 \ \ge c\mu B_G.
 \end{aligned}
\]
Here $0\le G'\le1$, and $B_G$ is bounded on this fixed annulus.
By Lemma~\ref{cap:ricci-identity}, before the height correction the
horizontal and vertical blocks are bounded below by $c\mu B_G I$
and $(c_{R_0}\zeta-C\mu B_G)I$, and the mixed norm is at most
$C\mu B_G$. The connection error above is $O(\varepsilon\mu B_G)$.
The remaining cutoff errors are $O_{K,R_1}(\varepsilon)$ where
$G'=1$. Choose $C_1$ large, then $\mu/\zeta$ small. This keeps
half of each positive bound (using $c_{R_0}\zeta$ vertically),
with mixed norm still at most $C\mu B_G$ after setting aside the
nonnegative forms. The Schur cost is at most
$C(\mu B_G/\zeta)\mu B_G$, absorbable even at the onset of $G'$.
At $B_G=0$ the new blocks vanish. Thus the Ricci tensor is
nonnegative, with a strict positive lower bound on
$2R_1\le r\le 3R_1$ for fixed cell parameters.

For the tail define
\[
 M=r^{p+1}u'(r)>0,\qquad A_0=M/r^{p+2},\qquad
 s_1=rM'/M.
\]
We take $R_0$ large enough for \eqref{cap:ellipsoid-error}.
For a fixed smooth nondecreasing function $\chi_0$, zero near
$[0,1]$ and one near $[2,\infty)$, write $\chi=\chi_0(r/R_0)$.
For all $r\ge R_0$ prescribe
\begin{equation}\label{cap:mass-ode}
\begin{split}
 F(r,M)&=C_2\left((\zeta+\varepsilon)r^{-\alpha}
                 +(M/\zeta)r^{\alpha-p}+Mr^{-p}\right),\\
 s_1&=(1-\chi)(p+2)+\chi F(r,M).
\end{split}
\end{equation}
This agrees on the incoming collar with $u=\mu G(r^2)$, for
which $M_0=M(R_0)=2\mu R_0^{p+2}$. The interpolated function
must control the errors in the mixed and horizontal blocks
even where $0<\chi<1$.

To extend the solution to infinity, we derive a uniform bound
on the mass. For any fixed $C_2$ let
$B_0=2^{p+2}M_0$ and $\overline F(r)=F(r,2B_0)$. Take $\zeta$
and then $\mu/\zeta$ small enough that
\[
 \sup_{r\ge R_0}\overline F(r)\le p/2,\qquad
 \int_{R_0}^{\infty}\overline F(r)\,\frac{dr}{r}\le\log(3/2).
\]
This is possible since $0<\alpha<1\le p$. As long as $M\le2B_0$,
we have $F\le s_1\le p+2$ and
$s_1\le(p+2)\mathbf 1_{[R_0,2R_0]}+\overline F$. Integrating the
equation for $\log M$ improves the bound to $M\le3B_0/2$.
Consequently the positive solution continues to infinity with
$s_1\ge F$ on the entire transition and tail. Since $M\ge M_0$,
integration of $u'=Mr^{-p-1}$ now gives
\begin{equation}\label{cap:tail-bounds}
 M_0\le M\le C\mu,\qquad u_\infty=O(\mu),\qquad
 0<u_\infty-u(r)\le C M(r)r^{-p}.
\end{equation}
Together with the fixed attaching annuli this gives $|u|\le1$
for small $\mu$. Truncating $u-u_\infty$ by cutoffs in $[0,1]$
on disjoint supports preserves this bound after the background
constant is restored. Lemma~\ref{cap:ricci-identity} thus applies
with $B=1$, independently of the number of cells and of $R/h$.

We may now set $\kappa=e^{pu_\infty}$ since the scalar equation
\eqref{cap:mass-ode} and its data in the variable $r$ are
independent of $\kappa$. The bound $u_\infty=O(\mu)$ ensures
$\kappa\in[1/2,2]$ for sufficiently small $\mu$.
For $L_\infty=\Delta_z+e^{-pu_\infty}\Delta_\Sigma$ one has
\[
 L_\infty Q=2p+4,\qquad
 |dQ|_{L_\infty}^2=4Q+\kappa((\psi')^2-4\psi).
\]
Since $u'/r=A_0$ and $u''=(s_1-p-1)A_0$, the chain rule yields
\[
 L_\infty u=A_0\left[s_1+
    (s_1-p-2)\frac{\kappa((\psi')^2-4\psi)}{4r^2}\right].
\]
The corresponding tensor identity is
\[
 \nabla^2u=\tfrac12 A_0\nabla^2Q+
 \frac{(s_1-p-2)A_0}{4r^2}dQ\otimes dQ.
\]
Throughout $r\ge R_0$, the bound $0\le s_1\le p+2$ gives
$|\nabla^2u|\le CA_0$ and $|du|^2\le CA_0Mr^{-p}$.
Replacing $e^{-pu_\infty}$ by $e^{-pu}$ in the vertical Laplacian
term introduces an error of at most $CA_0Mr^{-p}$ by
\eqref{cap:tail-bounds}.
Thus \eqref{cap:double-cancellation} and \eqref{cap:ellipsoid-error}
give the horizontal lower bound
\begin{equation}\label{cap:horizontal-positive}
 A_0\big(s_1-C(\zeta+\varepsilon)r^{-\alpha}-CMr^{-p}\big)I.
\end{equation}
The mixed norm and the vertical error are at most $CA_0$.
Since $s\le Cr$,
$A_0/K_\Sigma\le C(M/\zeta)r^{\alpha-p}$, so the vertical block
is bounded below by $(K_\Sigma/2)I$ for sufficiently small $\mu/\zeta$.
Thus the norm of the quadratic term in the Schur complement is at most
\[
 \frac{CA_0^2}{\zeta(1+s)^{-2-\alpha}}
       \le CA_0(M/\zeta)r^{\alpha-p}.
\]
The constants in these estimates use only the fixed data and the
bounds just proved with $M\le 3B_0/2$ and $s_1\le p+2$. We may
therefore fix $C_2$ larger than the error coefficients before
decreasing $\zeta$ and $\mu/\zeta$. Since $s_1\ge F$, the leading
term absorbs both the quadratic term in the Schur complement and
the two error terms in \eqref{cap:horizontal-positive} for all
$r\ge R_0$, including the interpolation region.
The argument includes $p=1$ because $\alpha<1$.

The lower bound on the interpolation is essential. For example,
suppose a different nonnegative interpolant had $s_1=0$ at an
interior radius, with positive mass and a finite $u_\infty$.
At $z=0$ we have $\Delta_z u=pA_0$ and
$(\psi')^2-4\psi\ge0$ since its derivative is
$2\psi'(\psi''-2)\ge0$. The chain rule above then gives
$e^{-pu_\infty}\Delta_\Sigma u\le-pA_0$. As $u_i=0$ there,
\eqref{cap:double-cancellation} would imply
\[
  (\Ric_{g_u})_{ii}\le pA_0(1-e^{p(u_\infty-u)})<0.
\]

To compactify the arrays, we first describe how to close a periodic
axis. The procedure applies to two different tails.
Suppose an exterior has the form
$dw^2+A(w)^2 dz^2+D(w)^2 g_{S^d}$, $z\in\R/L\mathbb Z$, $d\ge1$.
Its three Ricci entries are
\begin{equation}\label{cap:higher-warp}
\begin{gathered}
 -A''/A-dD''/D,\qquad -A''/A-dA'D'/(AD),\\
 \frac{(d-1)(1-D'^2)}{D^2}-D''/D-A'D'/(AD).
\end{gathered}
\end{equation}
Suppose at $W=200R$ the incoming germ satisfies
\[
 A'D^d=-k_{\rm tail}<0,\qquad D'=Q_1 A,\qquad
 A\asymp1,\quad D\asymp W,\quad 0<D'\le1,\quad
 W|A'|=o(1),
\]
and $400R\le L\le 1000R$. On an interval of length $W/10$
take $\xi$ smoothly from 1 to 0, flat and constant on end collars.
Use $A''=-d\xi A'D'/D$, $D'=Q_1 A$. Both base entries equal
$d(1-\xi)(-A'D'/(AD))\ge0$, and the fiber entry is nonnegative.
Since $A'$ increases but remains negative by its linear equation,
$A$ changes by $o(1)$. Next take $A''=0$ and $D'=Q_1 A\chi$
with a smooth nonincreasing cutoff from 1 to 0 over length $W/10$.
Here $D''=Q_1(A'\chi+A\chi')\le0$, and all entries remain
nonnegative. Over both intervals the total loss of $A$ is at most
$W|A'(W)|/5=o(1)$.
We now have $D$ constant, $A\asymp1$, and $-2\pi/L<A'<0$
for large $R$. Interpolate $A'$ monotonically down to $-2\pi/L$
over a sufficiently small fixed multiple of $L$ and finish linearly
at zero. In the angular coordinate $2\pi z/L$ the axial circle becomes an ordinary smooth polar disk
since its circumference has final derivative $-2\pi$.
The Ricci entries on this last piece are $-A''/A$, $-A''/A$, and
$(d-1)/D^2$. The overlapping solution germs at the junctions ensure smooth
matching of all derivatives. Nothing in $w<W$ is modified.

Choose a large spacing parameter $\mathsf L$. Where $u=u_\infty$
the product coordinates are $\bar z=e^{-u_\infty}z$,
$\bar s=e^{(p-2)u_\infty/2}s$ with
$\bar f(\bar s)=e^{(p-2)u_\infty/2} f(s)$.
Use this normalization for the common background, retaining the
slope $a_0$. Replace $u$ by
\[
 u_{\rm c}=u_\infty+\chi_{\rm c}(r/\mathsf L)(u-u_\infty),
\]
where the fixed smooth profile $\chi_{\rm c}$ takes values in
$[0,1]$, is one through $1/8$, and is zero from $1/5$ onwards.
On this annulus $|dQ|\le Cr$ and $|\nabla^2Q|\le C$ by
\eqref{cap:ellipsoid}, so $|dr|\le C$ and $|\nabla^2r|\le C/r$.
Writing $\chi=\chi_{\rm c}(r/\mathsf L)$ gives
$|d\chi|\le C/\mathsf L$ and $|\nabla^2\chi|\le C/\mathsf L^2$.
For $v_{\rm c}=u-u_\infty$, \eqref{cap:tail-bounds} and the
mass equation give
\[
 |v_{\rm c}|+\mathsf L |dv_{\rm c}|
       +\mathsf L^2|\nabla^2v_{\rm c}|\le C\mu\mathsf L^{-p}.
\]
The same estimate holds for $\chi v_{\rm c}$, since both
$v_{\rm c}\nabla^2\chi$ and the two cross terms have size
$O(\mu\mathsf L^{-p-2})$. Lemma~\ref{cap:ricci-identity} bounds
the negative Ricci error by $C\mu\mathsf L^{-p-2}$.

There is an actual loss of this order. In the original coordinates
the flux $M_{\rm c}=r^{p+1}u_{\rm c}'$ falls from at least $M_0$
to zero across the cutoff annulus. At some $r_*$ there,
$M_{\rm c}'(r_*)\le-40M_0/(3\mathsf L)$. On $s=0$, where
$\Delta_\Sigma u_{\rm c}=2\kappa u_{\rm c}'/r$,
\eqref{cap:double-cancellation} reads
\[
 (\Ric_{g_{u_{\rm c}}})_{zz}
 =\left[\frac{M_{\rm c}'}{r^{p+1}}
 +2\left(e^{p(u_\infty-u_{\rm c})}-1\right)\frac{u_{\rm c}'}{r}\right]I
 +p(1-p/2)\,d_z u_{\rm c}\otimes d_z u_{\rm c}.
\]
Apart from $M_{\rm c}'/r^{p+1}$ all terms are
$O(\mu^2\mathsf L^{-2p-2})$. Thus at $|z|=r_*$ every horizontal
direction has Ricci curvature at most $-c\mu\mathsf L^{-p-2}$ for large
$\mathsf L$. This explains the size of the common correction below.

Space the centers at least $10\mathsf L$ apart so all these
changes have disjoint supports.
Below we drop the bars on the common coordinates.
For $p=1$ use a circle of length $L=600R$ and equally spaced
centers at distances in $[10\mathsf L,20\mathsf L]$.

For $p\ge2$, place the grid on a round $S^p(P)$, where
$P=C_PW$ and $W=200R$. In each grid disk make the base exactly
Euclidean on the support of the cap. In base normal coordinates
$Z$ use the metric
\[
 g_{\rm sph}+
 \chi_{\rm b}(|Z|/\mathsf L)\chi_{\rm b}(s/\mathsf L)
 (g_{\rm Eucl}-g_{\rm sph}),
\]
where $\chi_{\rm b}$ is a fixed smooth cutoff, one up to 1 and
zero from 2 onwards. These base disks are disjoint and both cutoffs
are one on the truncated supports since $r^2\ge |z|^2+s^2/2$
before the near-identity constant rescaling. By the normal-coordinate estimates
and the product rule, the metric difference and its first two
derivatives, including the $s$ derivatives, have respective bounds
\[
 C\mathsf L^2/P^2,\qquad C\mathsf L/P^2,\qquad C/P^2.
\]
In the transverse transition region $s\asymp\mathsf L$ the connection
term in the circular direction is bounded by $C/\mathsf L$ times
the norm of the first derivative, since $f'/f\le C/s$. The resulting
curvature errors in the mixed and diagonal blocks are again
$O(P^{-2})$. For smaller $s$ the base metric is independent of $s$,
so the product structure leaves the possibly large $K_\Sigma$
unchanged. For the parameters chosen below,
$P^{-2}=o(\mu\mathsf L^{-p-2})$.

Set
\begin{equation}\label{cap:common-correction}
 k_0=K_{\rm arr}\mu\mathsf L^{-p-2}.
\end{equation}
We verify positivity of the full change under the common exponent
$v=k_0s^2$ for $s\le2\mathsf L$. First work on the flattened base
where $r\ge3R_1$ in the original cell. Write $X=u_{\rm c}-u_\infty$ in
the common coordinates, so the metric is $g=g_X$ in
\eqref{cap:anisotropic}. Set $b_s=sf'/f$, $T_s=sX_s$, and
$\mathcal R=(\Ric_{e^{-2v}g}-\Ric_g)/(2k_0)$. The volume factor
relative to the product is $e^{-2X}$, hence
$\Delta_g v=2k_0 e^{-(p-2)X}(1+b_s-pT_s)$.
Also $(\Hess_g v)_{is}=-k_0(p-2)sX_i$.
In the reference frame $\partial_{z_i},\partial_s,f^{-1}\partial_\vartheta$
the conformal formula gives
\[
 \begin{aligned}
 \mathcal R_{zz}&=e^{-pX}(1+b_s-2pT_s-2pk_0s^2)I,\\
 \mathcal R_{zs}&=-\tfrac12 p(p-2)s\nabla_z X,\\
 \mathcal R_{ss}&=p+1+b_s-\tfrac12p^2T_s,\\
 \mathcal R_{\vartheta\vartheta}
 &=1+(p+1)b_s+\tfrac12p(p-4)T_s-2pk_0s^2 .
 \end{aligned}
\]
All other mixed terms vanish. At $s=0$ use $b_s=1$ by continuity.
The cutoff estimates and \eqref{cap:tail-bounds} give
$|X|+s|dX|\le C\mu$. Since $b_s\ge0$ and
$k_0\mathsf L^2=o(1)$, the diagonal blocks are bounded below by
$cI$ for small $\mu$, and the mixed norm is $O(\mu)$.
The Schur loss is $O(\mu^2)$, so $\mathcal R\succeq c'I$.
Where the spherical metric is being restored, $X=0$ and the
derivative bounds above give a further $O(\mathsf L^2/P^2)$
error in this normalized comparison with the product.
Beyond the disks the product calculation applies directly.

Fix the cell, including $R_0$, before choosing $K_{\rm arr}$
large enough that $2c'K_{\rm arr}$ exceeds the coefficient of
the cutoff loss with room to spare. Then increase $\mathsf L$
subject to $P^{-2}=o(\mu\mathsf L^{-p-2})$ for $p\ge2$.
These estimates are pointwise and the disks are disjoint.
Inside each cell multiply $v$ by a cutoff in $r$ rising from
zero to one in a compact subannulus of $2R_1<r<3R_1$.
On the whole of $[2R_1,3R_1]$, including any overlap with the
old height cutoff, the positive margin for the fixed cell
absorbs the $O(k_0)$ error. Farther in, the new exponent vanishes.

Continue the common exponent $v=k_0s^2$ convexly between
$2\mathsf L$ and $3\mathsf L$ to an affine function of slope
$\lambda\asymp k_0\mathsf L$, by prescribing $v''$ to be $2k_0$
times a cutoff decreasing to zero. Here $f'\ge c$ and $f\asymp s$,
so $v'f'/f$ absorbs $p(v')^2$. Use the normal distance coordinate
$dw=e^{-v}ds$, normalized by extending $v=k_0s^2$ on the reference
product down to $s=0$. In this coordinate the metric is
\[
 dw^2+A^2g_{\mathrm{base}}+D^2d\vartheta^2,\qquad
 A=e^{-v},\quad D=e^{-v}f.
\]
The base is $S^p(P)$ or the axial circle. On the affine collar
$A'=-\lambda,\ A''=0,\ D'=f_s-\lambda f>0$, and
$D''=(f_{ss}-\lambda f_s)/A\le0$, where primes now refer to $w$.
Continue $v$ affinely in $s$ as $v_{\rm aff}$. For this reference
extension use $dw=e^{-v_{\rm aff}}ds$ with the incoming value of $w$.
On the next interval of $w$-length comparable to $\mathsf L$, put
\[
 D_{\rm aff}(w)=e^{-v_{\rm aff}(s)}f(s),\qquad
 E(w)=D_{\rm aff}''(w)=e^{v_{\rm aff}(s)}(f_{ss}-\lambda f_s)\le0.
\]
Here $s\asymp\mathsf L$ since $\lambda\mathsf L=o(1)$ and
$v(3\mathsf L)=o(1)$. With the incoming values and first
derivatives of $A,D$, solve
\[
 A''=\xi\big(-(p-1)A'^2/A-A'D'/D\big),\qquad
 D''=(1-\xi)E+\xi p A'D'/A,
\]
where $\xi$ is a smooth cutoff from $0$ to $1$, constant near both
ends. Thus the solution agrees with the affine model near the entrance.
Integrating $|E|\,dw=(-f_{ss}+\lambda f_s)\,ds$ on the reference
interval and using the formula for $\phi''$ gives
\[
 \int |E|\,dw\le C(\zeta\mathsf L^{-\alpha}
             +\varepsilon/\mathsf L+k_0\mathsf L^2).
\]
Start with $A\asymp1$, $D\asymp\mathsf L$ and $D'\asymp1$.
Write $a_1=-A'/A$, $b_1=D'/D$. While $b_1>(p-1)a_1$,
$(\log(-A'))'=-\xi[b_1-(p-1)a_1]$ keeps $-A'$ positive,
nonincreasing and comparable to $\lambda$. Thus $A$ changes
by $O(\lambda\mathsf L)$ and $D'$ by at most
$\int|E|\,dw+C\lambda\mathsf L=o(1)$. This maintains the bounds
and the strict inequality by continuity since
$\lambda\mathsf L=o(1)$. Substitution in
\eqref{high:doublewarp-ricci} gives the three nonnegative entries
\[
 \begin{aligned}
 R_w&=-(1-\xi)E/D+\xi p(p-1)a_1^2,\\
 R_{\rm base}&=(p-1)/(P^2 A^2)+(1-\xi)a_1[b_1-(p-1)a_1],\\
 R_\vartheta&=-(1-\xi)E/D+(1+\xi)p a_1 b_1 .
 \end{aligned}
\]
The base curvature term is omitted for $p=1$.
The two first integrals beyond the interpolation are
\begin{equation}\label{cap:array-tail}
 A^{p-1}A'D=-P_1,\qquad D'=Q_1A^p,
 \quad P_1\asymp k_0\mathsf L^2\asymp\mu\mathsf L^{-p}.
\end{equation}
Here $Q_1\asymp1$. Starting at the end $w_b\asymp\mathsf L$
of the interpolation, eliminating $w$ gives
\[
 A(w)^{2p}=A(w_b)^{2p}
   -\frac{2pP_1}{Q_1}\log\frac{D(w)}{D(w_b)} .
\]
On the tail to height $W$, as long as $P_1[1+\log(W/\mathsf L)]$
is small, we obtain
\begin{equation}\label{cap:array-error}
 |A-1|+|D'-a_0|+|D/w-a_0|
 \le C\big(P_1[1+\log(W/\mathsf L)]
             +\zeta\mathsf L^{-\alpha}+\varepsilon/\mathsf L\big).
\end{equation}
Indeed, while $A\ge1/2$ we have $D\asymp w$, so the identity
keeps $A$ close to one. Integrate $D'=Q_1A^p$ using
$|Q_1-a_0|+|D(w_b)/w_b-a_0|\le
C(P_1+\zeta\mathsf L^{-\alpha}+\varepsilon/\mathsf L)$.
These initial errors follow from the integrated slope estimates
after \eqref{cap:background-estimates}, the bound on $\int|E|\,dw$,
and $|A-1|=O(k_0\mathsf L^2)$ through the collar.
For $p=1$ apply the periodic closure above with $d=1$, since
$W|A'(W)|\le CP_1=o(1)$. The bound $D'\le1$ follows from
$D'=f_s-\lambda f\le1$ on the affine collar and $D''\le0$ thereafter.

For $p\ge2$, continue the tail formally to $2W$ and denote that
continuation by $A_t,D_t$. At $W$ we have $A_t'<0$ and
$-A_t'\asymp P_1/W$ throughout $[W,2W]$, by
\eqref{cap:array-tail} and the same smallness bound with $2W$.
Since $D_t'/D_t\asymp1/W$,
\[
 0\le A_t''=-A_t'\big(D_t'/D_t+(p-1)A_t'/A_t\big)\le CP_1/W^2.
\]
Let $\chi=\chi_{\rm s}((w-W)/W)$ with $\chi_{\rm s}$ a fixed
smooth nonincreasing profile equal to 1 near 0 and 0 near 1.
Use $A'=\chi A_t'$. Since $|A_t'|\le CP_1/W$ and
$0\le-\chi'\le C/W$, we have on $[W,2W]$
\[
 0\le A''=\chi' A_t'+\chi A_t''\le CP_1/W^2,\qquad
 |A-A(W)|\le CP_1.
\]
Prescribe
\[
 D''=-pDA''/A-\chi p(p-1)D_t(A_t'/A_t)^2
\]
with the incoming initial data. On the initial collar this is the
tail equation by the radial identity above. As long as $D>0$,
$D''\le0$ gives $D\le CW$, whence $|D''|\le CP_1/W$.
Integration gives $D'>c$, which justifies the assumption. The radial
Ricci entry is $\chi p(p-1)(D_t/D)(A_t'/A_t)^2\ge0$ and the
circular entry is nonnegative since $A'\le0$, $D'>0$, $D''\le0$.
The horizontal entry is at least
\[
 \frac{p-1}{P^2A^2}-\frac{A''}{A}-(p-1)(A'/A)^2
 \ \ge\ W^{-2}(c C_P^{-2}-CP_1).
\]
This is positive for $P_1\ll C_P^{-2}$. With $A$ constant, close the
circle factor by a concave $D$ ending in a linear segment of
slope $-1$. To do so, decrease $D'$ smoothly to $-1$ over a
short enough interval to keep $D$ positive, then continue
linearly. The metric is a smooth closed metric on
$S^p\times S^2$.

The same two volume estimates apply to this array and to the
\hyperref[cap:periodic]{periodic array constructed below}. Put $a_*=a^d$, with $d=1$ for the
present array, and let $z$ be a center of the array. In the small
ball with round links, $m=j+d$ and $r_c=\varepsilon^2h_0$. For $0<t\le h_0/10$,
$A(r)\asymp r$ and $|A(r)-r|\le C(br+r_c)$ give
\[
 \int_0^t |A(r)^m-r^m|\,dr\le C(bt^{m+1}+r_ct^m).
\]
The link volume is $a_*|S^m|$. In the presence of flat factors,
integrate the estimate over their Euclidean coordinates $Z$ using
$t=((h_0/10)^2-|Z|^2)^{1/2}$ for $|Z|<h_0/10$. The extra periods
are much larger than $h_0$. In both cases this proves
\begin{equation}\label{cap:small-test}
 |\mathcal V_{h_0/10}(z)-a_*|\le C(b+\varepsilon^2).
\end{equation}

For the large end we integrate directly on the tail. Let
$b_0=\mathsf L$ in the present array and $b_0=1$ in the periodic
array. In both constructions the tail starts at $w_b\le C b_0$.
Use axial normal coordinates $Z\in\R^{n-d-1}$ centered at the
given axial point, including the extra flat directions. Denote by
$\epsilon_{\rm out}$ an upper bound on $|A-1|+|D/w-a|$ and the
relative base metric error on $|Z|\le17R$, $w_b\le w\le17R$.
The periods and base radius ensure injectivity of these coordinates.
We make $\epsilon_{\rm out}$ small by the parameter choices below.

In each angular direction we can reach $(0,w_b)$ from the center
at cost at most $C b_0$. Travel radially to the point of the
neck boundary with the prescribed angle and centered axial
coordinate, at cost $O(e^{-T})$. Then keep the base point
and angle fixed. The slope and conformal bounds give length
$O(b_0)$ to the collar, and its distance coordinate increases
by at most $C b_0$ before the tail. Then follow the straight segment in $(Z,w)$ at that angle.
Its length is at most
$(1+C\epsilon_{\rm out})(|Z|^2+(w-w_b)^2)^{1/2}$.
Hence for $S=R,16R$ the ball $B_S(z)$ contains all angles over
\[
 w\ge w_b,\qquad |Z|^2+w^2<L_S^2,\qquad
 L_S=\frac{S-Cb_0}{1+C\epsilon_{\rm out}}.
\]
Relative to $dZ\,dw$ and unit sphere volume the Jacobian is
$A^j D^d$ times the base density, hence at least
$(a_*-C\epsilon_{\rm out})w^d$. The weight $w^d$ is the
Euclidean polar Jacobian in $d+1$ variables. Removing $w<w_b$
costs at most $CS^{n-d-1}w_b^{d+1}$, so with $\Lambda=0$,
\[
 \mathcal V_S(z)\ge
 a_*(L_S/S)^n-C\epsilon_{\rm out}-C(w_b/S)^{d+1}
 \ge a_*-C(\epsilon_{\rm out}+b_0/S).
\]
Since $b_0/R\to0$, we obtain $\Vol(B_R(z))\ge c'R^n$ with
$c'$ independent of the prescribed small errors, and
$\mathcal V_{16R}(z)\ge a_*-\nu_0/3$ by choosing
$\epsilon_{\rm out}$ small and $R/b_0$ large in this order.

Make the right-hand side of \eqref{cap:small-test} at most $\nu_0/3$.
For any last bad radius $h\in[h_0,s_0)$ with $s_0\le R$,
Bishop--Gromov gives
\begin{equation}\label{cap:endpoint-transfer}
 a_*-\nu_0/3\le\mathcal V_{16R}(z)\le\mathcal V_{h/10}(z)
 \le\mathcal V_{h_0/10}(z)\le a_*+\nu_0/3.
\end{equation}
Thus the drop is at most $2\nu_0/3$ and the gap in
\eqref{intro:finite-density} holds for $\sigma<(1-a_*)/2$ and
sufficiently small $\nu_0$.

Take $s_0=1/32$. Inside $U=1/4$ the height function before
insertion is homogeneous about each center. The modified metrics
in these disjoint regions are identical under the local coordinate
identifications. Indeed, the functions $\phi$ and $v$ are the same
in each cell, and all array corrections start farther out. By
$\phi/\rho\ge1-C\zeta$, $e^{-v}\ge1-C\varepsilon$, and the affine
shift at the neck, the distance from a center to this boundary is
at least
\[
 (1-C(\zeta+\varepsilon))/4-Ce^{-T}>4s_0.
\]
Consequently even the ambient distances in $B_{s_0}$ are determined
by the local construction. At $h_0$ the normalized ball tends to
the round cone of link radius $a^{1/(p+1)}$ as
$\varepsilon,b\to0$, $T\to\infty$. The affine offset divided by
$h_0$ is $O(\varepsilon^2)$, and the link stays round up to
$h_0 e^{T/3}>4h_0$. The ball at $s_0$ approaches the
product cone of rank $p$ as $\zeta,\varepsilon\to0$ by the
cell comparison. Choose $\delta_0$
strictly below half the $d_q$-gap of the round model. For $q<p$ we
will also require the bound on $\delta_0$ from the periodic array construction below.
For sufficiently accurate cells the inequalities at $h_0$ and $s_0$
are strict in opposite directions. Define
\[
 h=\max\{s\in[h_0,s_0]:d_q(z,s)\ge\delta_0\}.
\]
Continuity gives $h_0<h<s_0$ and $d_q(z,h)=\delta_0$.
Since all the marked small balls are isometric, $h$ is independent
of the center and of $R$. It may depend on $q$.

Given $\mathsf H$ sufficiently large, put
\begin{equation}\label{cap:spacing}
 R=\mathsf H h,\qquad
 \mathsf L=D_*(1+\log\mathsf H)^{1/p},\qquad W=200R.
\end{equation}
Take $C_P$ large, then $D_*$ large, and then $\mathsf H_0$ large
enough that $R$ and $R/\mathsf L$ exceed all the required constants
for each $\mathsf H\ge\mathsf H_0$.
For $p=1$ omit $C_P$. On the intervals in question
$P_1[1+\log(W/\mathsf L)]\le C K_{\rm arr}\mu D_*^{-p}$, and for $p\ge2$
we have $P_1\ll C_P^{-2}$ and $\mathsf L^{p+2}/P^2=o(\mu)$.
The logarithmic term in \eqref{cap:array-error} requires this
order of choices. For a fixed cell and fixed $D_*$,
\[
 P_1[1+\log(W/\mathsf L)]\asymp K_{\rm arr}\mu D_*^{-p}
       \quad(\mathsf H\to\infty),
\]
since $\log(W/\mathsf L)/\log\mathsf H\to1$. A prescribed
accuracy therefore determines the cell and array constants
before the lower bound on $\mathsf H$ is imposed. We compare
balls for all $s_0\le s\le17R$ at the chosen centers in the
central patch. We also use the tail bounds in this range for
the volume estimate.

In the product background the radial coordinate differs from
$\rho\sqrt{1+c_{\rm g}^2}$ by $O(\varepsilon)$ before the
$1+O(\mu)$ constant rescaling, by integration of the graph slope.
The circle radii differ by a relative $O(\zeta)$ from the unmodified
ones. Beyond the layer of width $C\sqrt\varepsilon$ the relative
errors in the metric coefficients are thus
$O(\sqrt\varepsilon+\zeta+\mu+|a_0-a|)$ up to the common collar,
with the additional errors of \eqref{cap:array-error} thereafter.
For the model radius use $\rho\sqrt{1+c_{\rm g}^2}$ up to $\rho=2$
and $w(\bar s(\rho))$ from $\rho=3$ to the start of the
interpolation for $A,D$. Here $\bar s$ is the rescaled coordinate
above and $w$ is defined by the reference common exponent.
On the interpolation interval and the tail, use the independent
variable $w$ itself as the model radius, with the same initial
value. On $2<\rho<3$ join the two inner formulas by a fixed smooth cutoff.
Both the value and derivative discrepancies on that annulus are
$O(\varepsilon+\mu+k_0)$, so the interpolation is increasing
and has the same derivative error. Up to the start of the interpolation for $A,D$,
the common conformal change adds $O(k_0\mathsf L^2)$. Through the
interpolation the bounds on $A'$ and $\int|E|\,dw$ above give the
same error bound as in \eqref{cap:array-error}. In a spherical patch of
radius $100R$ add $O((100R/P)^2+\mathsf L^2/P^2)$ for the base.
Within the thin layer, the axial projection and radial path bounds from
the \hyperlink{cap:comparison}{distance comparison for graph cells} still hold with these errors.
The same argument compares distances in both directions, with normalized
additive error at most $C(\sqrt\varepsilon+e^{-T})(1+s^{-1})$.
Thus the total normalized error at every selected center and
every such radius is bounded by
\[
 \begin{aligned}
 C\big[&(\sqrt\varepsilon+e^{-T})(1+s_0^{-1})+\zeta+\mu+|a_0-a|
        +k_0\mathsf L^2\\
       &+P_1(1+\log(W/\mathsf L))+\zeta\mathsf L^{-\alpha}
        +\varepsilon/\mathsf L+(100R/P)^2+\mathsf L^2/P^2\big].
 \end{aligned}
\]
Omit the last two terms for $p=1$. The bounds on the tail
and the base chart also control $\epsilon_{\rm out}$ in the
volume estimate. The number of cores crossed after removing repeated
visits is at most $C(1+s)$, independently of the array size.

Fix a grid point $y$ and select centers within axial distance $cR$ of $y$,
with $0<c\le1/10$. Joining either endpoint to the center and using a
minimizing segment between endpoints involves total length at most
$4s\le68R$. Choose the cell parameters, then $C_P$ for $p\ge2$, and
then $D_*$ so that the axial projection factor outside the cores is
at most $11/10$ for all sufficiently large $\mathsf H$. This bound
includes the fixed errors in \eqref{cap:array-error} and in the base
chart. With $T$ chosen sufficiently large in the cell construction,
we estimate each initial path segment up to its first exit from the
patch. A terminal visit to a core costs only its projected boundary
diameter $O(e^{-T})$. Thus the axial distance from $y$ is at most
\[
 cR+\tfrac{11}{10}\cdot68R+Ce^{-T}(1+68R)<100R.
\]
By the normal distance coordinate, any path to the closing collar
has length at least $W-O(\mathsf L)$. Thus the comparison stays in the
patch and below $W$, also for the circle of length $600R$.
These comparisons of paths give pointed ball approximations by
trimming the endpoints along minimizing segments if necessary.

The resulting errors can be made less than $\eta$ and
$\delta_0/2$. This verifies the condition
$d_q(y,2R)\le\eta$ on the ambient ball $B_R(y)$ and gives the desired
last bad radius at every selected center.
With $K,R_1,R_0,C_1,C_2$ fixed in that order, choose
$\zeta,\varepsilon/\zeta,b$ small and then $T$ large
for the prescribed $\nu_0,\eta$, followed by the array choices
above. The tail integral and \eqref{cap:small-test}
give \eqref{cap:endpoint-transfer} with $a_*=a$ and
\eqref{intro:scale-volume}. For $p\ge2$ take a maximal
$10\mathsf L$-separated grid containing $y$ in the axial
patch of radius $cR$. Balls of radius $10\mathsf L$ cover the patch,
so there are at least $c'(R/\mathsf L)^p$ centers.
For $p=1$ take $\lfloor L/(10\mathsf L)\rfloor$ equally spaced
centers on the circle and keep the central patch for the count.
The same path comparison along the axis puts these centers
in $B_R(y)$, and the preceding boundary estimate makes their
$h$-balls disjoint. Since
$(R/\mathsf L)^p=(h/D_*)^p\mathsf H^p/(1+\log\mathsf H)$
with $h,D_*$ fixed, we obtain
\begin{equation}\label{cap:lower-all}
 S^{\mathrm{all}}_{n,q}(\mathsf H)
      \ge \frac{c\mathsf H^p}{1+\log\mathsf H}
       \qquad(1\le q\le p).
\end{equation}

\phantomsection\label{cap:periodic}%
Assume $1\le q<p$. Now $d=n-q-1\ge2$ is the spherical fiber
dimension. In the \hyperref[cap:cells]{local graph construction}, take $(j,d)=(1,d)$. Make
$z$ periodic with integral period $L$ and use one center at
each integer modulo $L$. Thus $\beta^2$ is smooth and periodic
from the outset. Near each center it is exactly the square of
the local coordinate. Between the $1/3$-intervals it is constant.
All vertical directions and all the terms depending on $z$
are accounted for by the graph and conformal calculations there.
The cutoff to $c_{\rm g}\rho$ makes the metric independent of $z$
for $\rho\ge2$. This is the collar used below.

Put $a_\varepsilon=(1+c_{\rm g}^2)^{-1/2}$, so
$a_\varepsilon\to a$. On $2\le\rho\le4$ the exponent is
$v=\lambda\rho+\text{constant}$, $\lambda=K\varepsilon c_{\rm g}$.
In the normal distance coordinate $dw=e^{-v}d\rho/a_\varepsilon$,
with $w(2)=2/a_\varepsilon$, one has
\[
 A=e^{-v},\quad D=\rho e^{-v},\quad
 A'=-\lambda a_\varepsilon,\quad
 D'=a_\varepsilon(1-\rho\lambda),\quad
 D''=-\lambda a_\varepsilon^2/A.
\]
On a fixed subcollar, interpolate with a smooth nondecreasing
cutoff $\xi$ from 0 to 1 by
\[
 A''=-d\xi A'D'/D,\qquad
 D''=\xi(A'/A)D'-(1-\xi)\lambda a_\varepsilon^2/A.
\]
The equations at $\xi=0$ reproduce the entire incoming germ.
On this bounded interval $A=1+O(\varepsilon)$,
$-A'\asymp\varepsilon$, $D'=a_\varepsilon+O(\varepsilon)>0$,
and $D\asymp1$ by integration. The first two entries in
\eqref{cap:higher-warp} are respectively
$d(1-\xi)\lambda a_\varepsilon^2/(AD)$ and
$-d(1-\xi)A'D'/(AD)$. The last is nonnegative since
$A'\le0$, $D''\le0$, and $0<D'\le1$.
Once $\xi=1$ the first integrals become
\begin{equation}\label{cap:integrable-transverse}
 A'D^d=-k_{\rm tail},\qquad D'=Q_1A,\qquad
 k_{\rm tail}\asymp\varepsilon,\qquad Q_1=a_\varepsilon+O(\varepsilon).
\end{equation}
Write $w_0=w_b$ for the end of this interpolation. Here the exact
relation between the two radii takes the form
\[
 A(w)^2=A(w_0)^2-\frac{2k_{\rm tail}}{Q_1(d-1)}
                  [D(w_0)^{1-d}-D(w)^{1-d}].
\]
The provisional
bound $A\ge1/2$ implies $D\ge c w$ there and thereafter. Hence
\begin{equation}\label{cap:integral-no-log}
 |A(w)-A(w_0)|\le C\varepsilon\int_{w_0}^\infty t^{-d}\,dt
      =C\varepsilon\,w_0^{1-d}/(d-1).
\end{equation}
For small $\varepsilon$ this improves the provisional bound.
It follows that
$|A-1|+|D'-a_\varepsilon|+|D/w-a_\varepsilon|\le C\varepsilon$
and $|A'|\le C\varepsilon w^{-d}$ for the whole tail.
In particular, $W|A'(W)|\to0$ as $W\to\infty$, uniformly for
small cell parameters. These estimates are independent of the
number of periods.

Multiply by a flat $(q-1)$-torus, omitted for $q=1$. Its periods
will be at least $600R$. Let $Y_t$ be the graph cone from the
\hyperref[cap:cells]{local construction}. The compact family
\[
 \mathcal C=\{\R^{q-1}\times Y_t:0\le t\le1\}
\]
has no member splitting $\R^{q+1}$. Indeed, the link for $t>0$
has diameter less than $\pi$ by the strict sectional bound and
Bonnet--Myers. At $t=0$ there is exactly one additional line factor
since $\diam S^d(a)=\pi a<\pi$. A cone with link
diameter less than $\pi$ has no line by the cone cosine law applied
far out on its two ends. Every product line therefore projects
constantly to this cone factor. Compactness at $t=0$ follows
from the thin layer comparison. By the product-ball argument of
Lemma~\ref{prelim:fixed-window}, the unit balls of this family
have a uniform positive $d_{q+1}$-gap and hence a uniform positive
$d_{q+1}^{\mathrm{cone}}$-gap. Fix $\eta_{\rm rank}$ below
half the former gap. Choose $\delta_0$ also smaller than half
the $d_q$-gap of $\R^{q-1}\times Y_1$.

We prove that members of this family approximate the rescaled
balls uniformly over the prescribed range of scales. For $h_0/10\le s\le s_0=1/32$, all paths needed
for the ambient distances stay in a single modified cell in the
single-axis factor. Indeed, the distance to $U=1/4$ is at least
$(1-C\varepsilon)/4-Ce^{-T}>4s_0$ here. In the radial chart
$A(r)/r=1+O(b+r_c/r)$ outside the smooth cap,
and the radial origin in the exact cone is shifted by the affine
intercept. For any $0<\beta<1/10$, on $\beta s\le r\le4s$
the error in $A/r$ is $O(b+\varepsilon^2/\beta)$.
The ratio of the link metrics to the one at $s$ is bounded
between $\exp(\pm C B_\varepsilon\log(4/\beta)/T)$ as quadratic
forms, extending the path constantly outside the transition interval.
The exponent $v$ adds at most $O(\varepsilon)$ in this chart.
The inner region $r<\beta s$ has diameter $O(\beta s)$
in the single-axis factor. Collapse that region in this factor
before taking its product with the Euclidean ball in the other
directions. Equivalently use the product distance formula and
trim the resulting correspondence to the ball. The bound $r\le4s$
suffices since a minimizing segment has length at most $2s$, its
endpoints are within $s$ of the center, and the radial length
factor is at least $1-C\varepsilon$. The normalized error is at most
\[
 C\big[\beta+b+\varepsilon^2/\beta+\varepsilon+
 \exp(C B_\varepsilon\log(4/\beta)/T)-1\big].
\]
Thus taking $\beta$ small first, $\varepsilon,b$ small next, and
$T$ large last gives the required uniform error. At $h_0$ the comparison
uses the round model. At $s_0$ the limiting model is
$\R^q\times C(S^d(a))$.

For $s_0\le s\le17R$ at each chosen center,
the \hyperlink{cap:comparison}{distance comparison for graph cells} and \eqref{cap:integral-no-log} give the
same product model with normalized error at most
\[
 C\big[(\sqrt\varepsilon+e^{-T})(1+s_0^{-1})
                    +|a_\varepsilon-a|\big].
\]
This bound is made small in choosing the cell and is uniform
in the array length.
Indeed, the normal and axial coefficients on the outer part
differ from their limiting values by
$O(\varepsilon+|a_\varepsilon-a|)$, and the additive error
in the inner cells is $O(\sqrt{\varepsilon}+e^{-T}(1+s))$.
The radial comparison coordinate $\rho/a_\varepsilon$ meets
$w$ continuously at $\rho=2$ with one-sided derivatives differing
by $O(\varepsilon)$. As above take the product of the resulting
correspondence with the identity in the flat directions. This
preserves its distortion bound by the reverse triangle inequality
for Euclidean norms. Trim endpoints to the ball afterwards.
Choose the parameters so that the rank gap persists, these outer
balls satisfy $d_q<\min(\delta_0,\eta)$, and the distance of
the ball at scale $h_0$ from the comparison products strictly
exceeds the non-splitting threshold. These choices are uniform for all sufficiently large
$R$. We use the periodic model before closure at scales small
enough to exclude paths winding around a period. As in the unrestricted
case the local last bad radius $h\in(h_0,s_0)$ is common to the
centers and determined before choosing $R$.

For each sufficiently large $\mathsf H$ take $R=\mathsf H h$,
$L=\lceil600R\rceil$, and $W=200R$. Apply the periodic closure
above to the single-axis factor at $W$. Take all torus periods
equal to $600R$. These choices justify the preceding local
comparisons. In fact $w$ is a distance coordinate outside the
fixed collar, so any path from the central row to $W$ has length
at least $W-O(1)$. For curves staying below $W$ and outside the
collapsed cores, axial projection increases length by at most a
factor $1+O(\varepsilon)$. We estimated the errors from the cores
above. More explicitly, a competing path of length at most $34R$, completed to a loop by
two paths to the center of length at most $17R$ each, stays below
$W$. Lift the loop to the nonperiodic row, collapse the cores,
and erase any loops between visits to the same lifted core.
Reconnecting within those cores preserves both lifted endpoints. By the bound on the number of regions crossed in the
\hyperlink{cap:comparison}{comparison of paths}, the axial
displacement, including the additional length required to lift
the path back, is at most
$(1+C\varepsilon)68R+Ce^{-T}(1+68R)<L$. A nonzero torus winding
likewise requires length at least $600R$. The loop therefore has
zero winding in all these coordinates. The closing region and
periodic identifications preserve the distances used in the estimates.

For the prescribed errors choose the cell and hence $h>0$ first,
then increase $\mathsf H_0$ to ensure that $R=\mathsf H h$ is
uniformly large. The tail patch used above includes the flat
coordinates and has volume factor $AD^d$. This proves
\eqref{intro:scale-volume}. On this tail we can take
$\epsilon_{\rm out}\le C(\varepsilon+|a_\varepsilon-a|)$.
Thus the direct integral with $a_*=a^d$ and $b_0=1$, together
with \eqref{cap:small-test}, gives \eqref{cap:endpoint-transfer}
and both bounds in \eqref{intro:finite-density}. Since $h\ge h_0$,
the two comparison ranges cover the entire interval $[h/10,16R]$
required for the rank gap.
The condition on the ambient ball holds at a center of the row. About
this center take an axial segment of length $cR$ and a torus ball
of radius $cR$. All corresponding centers lie in $B_R(y)$ for
a sufficiently small fixed $c$. For each of at least $c'R$ axial
centers choose at least $c'(R/h)^{q-1}$ torus points separated
by $3h$. For distinct axial centers the distance to the boundary
in the single-axis factor separates the balls at the last bad
radius. Points over the same axial center are separated by their
torus distance. Hence all the balls are pairwise disjoint.
The count is at least $c'R(R/h)^{q-1}=c'h\mathsf H^q$. Since $h$ in
$R=h\mathsf H$ is fixed, we obtain
\begin{equation}\label{cap:lower-rank}
 S^{\rank=q}_{n,q}(\mathsf H)\ge c\mathsf H^q\qquad(q<p).
\end{equation}
For fixed $n$ there are only finitely many choices of $q$.
Choose common lower thresholds $v_*,\sigma,\delta_0$ and, if
needed, $\eta_{\rm rank}$ below the corresponding positive bounds
in all the models, before fixing $\eta$ and $\nu_0$. We can take
$\Lambda=0$ in every lower example. We choose the cell to meet the
prescribed errors before varying $\mathsf H$. Increasing $\mathsf H$
alone need not reduce the errors of a fixed cell. Thus $h$, the
lower bound constant $c$ and $\mathsf H_0$ may all depend on
$\eta,\nu_0$. Take the minimum of the finitely many lower constants
and the maximum of the starting ratios.

The same examples work for a prescribed $\Lambda>0$ after rescaling.
Fix $0<\rho_0\le1$ with $\nu_0+\Lambda\rho_0^2\le c_*$ and
$C_n\Lambda\rho_0^2\le\nu_0/3$. Multiply all lengths by $\rho_0/R$.
This preserves $\mathsf H$, the normalized splitting errors, the last
bad radii relative to $R$, disjointness and \eqref{intro:scale-volume}.
For $t\le16\rho_0$ the new volume ratio is the old Euclidean ratio
at $Rt/\rho_0$ multiplied by
\[
 1-C_n\Lambda\rho_0^2\le
 \frac{\omega_n t^n}{V^n_{-\Lambda/(n-1)}(t)}\le1.
\]
The upper bound at the small end is preserved, and the drop increases
by at most $\nu_0/3$ since the old ratios are at most one. This fits
the margin in \eqref{cap:endpoint-transfer}. At a selected center
the unit ball has volume at least $v_*\rho_0^n$.
Equations \eqref{cap:upper-all}, \eqref{cap:upper-rank},
\eqref{cap:lower-all}, and \eqref{cap:lower-rank} prove
Theorem~\ref{theorem:D}.
% ----- end of sections/sec6_capacity -----
% ----- sections/sec7_open -----
\raggedbottom
\section{Open problems}\label{sec:open}

For $g(r)=r^p\log(1/r)$ the integral in \eqref{intro:gauge-zero}
diverges. The proof of Proposition~\ref{reg:gauge-zero} bounds the
Hausdorff $g$-sum for each group of scales, but the resulting bounds
are not summable over the groups. Theorem~\ref{theorem:D} allows the
space to vary with $R/h$, so sharpness at a single scale leaves open
whether the measure vanishes in a fixed space when infinitely many
scales are considered. The positive-measure
criterion \eqref{intro:construction-gauge} in
Remark~\ref{intro:budget-remark} was proved under the parameter
constraints \eqref{three:budget}.

Corollary~\ref{reg:all-rank-gauge} gives $\HH^g(M_q)=0$ for all
$1\le q\le p$ under the gauge hypotheses of
Proposition~\ref{reg:gauge-zero}. For $q\le\ell<p$, what is the
optimal gauge on $M_q\cap\{\ell(x)=\ell\}$, and how does it depend
on the transverse codimension $n-\ell$?

Under $|\Ric_{g_i}|\le\Lambda$ and $n\ge4$, the codimension-four
estimate \cite[Theorem~1.16]{CJN21} gives $\dimH M_q\le n-4$ after
rescaling, hence $\dimH M_q\le q-1$ for $n-3\le q\le n-2$.
In dimension three a singular point would give a circle of singular
points in $X\times S^1$, contradicting the four-dimensional estimate
since the product preserves noncollapsing and the two-sided Ricci bound.

In dimension five a tangent cone splitting a line is unique by
Huang and Ozuch \cite[Theorem~1.11]{HO26}. Indeed, a fixed dilation
gives the strict Ricci bound required there, with a uniform unit-ball
volume lower bound by volume comparison. Thus $M_1=\varnothing$.
For $n\ge6$, their Theorem~1.23 also gives $M_{n-4}\subseteq M_{n-5}$.
At a point of $M_{n-4}$ one tangent cone splits $\R^{n-4}$, so if
all tangent cones split $\R^{n-5}$, uniqueness would follow.

For $n\ge6$, does the same bound $\dimH M_q\le q-1$ hold for
$1\le q\le n-4$? Which local integral curvature bounds suffice?
% ----- end of sections/sec7_open -----
\appendix
\newcommand{\RR}{\mathbb R}
\newcommand{\V}{\mathcal V}
\newcommand{\dm}{\,\mathrm dm}
\newcommand{\av}{\fint}
\newcommand{\rankgap}{\mathcal D}
\newcommand{\Cset}{\mathcal C}
\newcommand{\matG}{\mathsf G}
\newcommand{\dt}{\frac{dt}{t}}

\section{Packing under a quantitative rank bound}\label{app:packing}

\subsection{Plan of the proof}\label{pack:s1}
We prove \eqref{pack:U}. Write $q=j$, $v=v_0$, $\eta=\gamma$,
and $\kappa=\kappa_j$. For now let $1\le q\le p=n-2$.
We use the notation
\[
 \rankgap(x,s)=d_{q+1}^{\mathrm{cone}}(x,s),\qquad
 \V_s(x)=\frac{\HH^n(B_s(x))}{V^n_{-\Lambda/(n-1)}(s)} .
\]
We use the curvature parameter of the current metric in the model
volume. In units of $r$ the lower Ricci bound is $-\lambda$
with $\lambda=\Lambda r^2$.

We first work on smooth manifolds. On an interval of small volume
drop, differences of radial potentials provide a common harmonic
map for a family of centers. As long as the centers span $q$
directions, the rank gap prevents an additional independent
direction. At the first scale where the spanning condition fails,
a lower-dimensional cover allows us to stop on that group.
Sections~\ref{pack:s2}--\ref{pack:s8} establish the result with
small volume drop. Sections~\ref{pack:s9}--\ref{pack:s10}
remove this restriction by induction on the volume ratio and
pass to noncollapsed limits. Section~\ref{pack:s11} treats rank zero
and the lower endpoint of the scale interval.

\subsection{The rank gap and independent harmonic functions}\label{pack:s2}

\par\smallskip\noindent\textit{Local estimates.}\enspace
We carry out all differential estimates on smooth manifolds.
In the original units, Bishop--Gromov comparison and
$B_1(o)\subset B_3(x)$ give
\[
 c t^n\le \Vol B_t(x)\le C t^n
 \qquad (x\in B_2(o),\ 0<t\le1),
\]
with constants depending only on $n,v,K_0$. We take the local unit
of length small enough for these estimates to apply on all fixed
enlargements used below. We can also find a point at distance $40$
from each working center in the new units. Indeed, the upper volume
bound and $\Vol B_1(o)\ge v$ give a positive lower bound for the
diameter. The supremum of the distances from any point is at least
half the diameter, and we may shorten a minimizing segment.

We use local doubling, the weak $L^2$ Poincar\'e inequality with the
gradient integral over the doubled ball, interior gradient estimates
for harmonic functions, the mean-value inequality for subsolutions,
and Bochner's identity. We use cutoffs on $B_s\subset B_{2s}$ with
$s|\nabla\chi|+s^2|\Delta\chi|\le C$ at the indicated scales
\cite[Theorem~6.33]{CC96}. In particular, if $\Ric\ge-\lambda g$, $\lambda s^2\le1$,
and $u$ is harmonic on $B_{2s}$, then
\[
 \int_{B_s}\bigl(|\nabla^2u|^2+
    (\Ric+\lambda g)(\nabla u,\nabla u)\bigr)\dm
 \le Cs^{-2}\int_{B_{2s}}|\nabla u|^2\dm,
\]
where $m$ denotes Riemannian volume in the current units. This also
follows by testing Bochner's identity against $\chi^2$ and absorbing
$2\chi|\nabla\chi|\,|\nabla^2u|\,|\nabla u|$ by Cauchy--Schwarz.

We use noncollapsed compactness, volume convergence, the cone
structure of tangent cones, and volume-cone rigidity
\cite{CC96,CC97,Colding97,DPG16}. Under pointed Gromov--Hausdorff
convergence, closed balls with converging centers and radii tending
to a positive number converge with their ambient distances. Indeed,
one can move points in a thin boundary annulus radially inward
along minimizing segments. Distance to a fixed family of pointed
balls is $1$-Lipschitz in the pointed Gromov--Hausdorff distance.
Thus $\rankgap$ is continuous under this convergence.

\par\smallskip\noindent\textit{A restriction on tangent cones.}\enspace
Suppose a sequence of rescaled manifolds with
$\Ric\ge-\lambda_jg_j$, $\lambda_j\to0$, satisfies the preceding
local volume bounds and converges at $x_j$ to $(X,x)$. Suppose also
that for some $\eta'>0$ and each sufficiently small fixed $t>0$,
\[
 \rankgap(x_j,t)\ge\eta'
 \qquad\text{for all sufficiently large }j.
\]
Then no tangent cone at $x$ splits $\RR^{q+1}$. To see this, recall
that if a metric cone with its vertex is isometric to
$(\RR^k\times Z,(0,z))$, the factor $Z$ is itself a cone with
vertex $z$. The Euclidean projection of every ray from the vertex
has constant velocity. If it vanishes at a positive time, it vanishes
identically. Thus the zero slice is invariant under cone dilations,
and the cone distance formula restricts to it. Properness and the
length property pass to the slice by the product metric.
Consequently a tangent cone splitting $\RR^{q+1}$ would give
$\rankgap(x,t)<\eta'/2$ at some fixed small $t$, contradicting
continuity. The same restriction excludes a product neighborhood of
$x$ with this Euclidean factor. Indeed, on blowing up such a neighborhood
the transverse slices admit a diagonal limit on bounded sets by the
covering bounds of the ambient balls, and the Euclidean factor persists.

\par\smallskip\noindent\textit{Excluding an additional harmonic direction.}\enspace
Under the same hypotheses, put $k=q+1$. For any fixed $a>0$ in the
range of the local estimates, there cannot exist harmonic maps
$u_j:B_{2a}(x_j)\to\RR^k$ satisfying
\[
 cI\le \fint_{B_a(x_j)}
   \bigl(\langle\nabla u_j^i,\nabla u_j^\ell\rangle\bigr)_{i,\ell=1}^k
     \dm_j\le CI,\qquad
 a^2\fint_{B_{2a}(x_j)}|\nabla^2u_j|^2\dm_j\longrightarrow0,
\]
with $c>0$ and $C<\infty$ independent of $j$.
Multiply each map by the inverse square root of its averaged Gram
matrix. After this bounded change of coordinates, for every unit
vector $e$ the function $v=e\cdot u_j$ has
$\fint_{B_a}|\nabla v|^2\dm_j=1$. The inequality
$|\nabla|\nabla v||\le|\nabla^2v|$ and Poincar\'e's inequality show
that $|\nabla v|$ has vanishing mean square oscillation on $B_a$.
Its mean therefore tends to one. By Cauchy--Schwarz,
$|\nabla v|^2\to1$ in averaged $L^1$, uniformly in $e$.
Polarization gives convergence of the Gram matrix to $I$ in the
same norm.

Bochner's inequality
$\Delta|\nabla v|^2\ge-2\lambda_j|\nabla v|^2$ and the mean-value
inequality give a uniform gradient bound on $B_{3a/4}$. There
$\Delta(|\nabla v|^2-1)_+\ge-C\lambda_j$ weakly. A second application
of the mean-value inequality gives
$\sup_{B_{a/2}}|\nabla v|\le1+o(1)$ uniformly in $e$.
Use $a/12$ as unit length, subtract the value at the center, divide
the map by $a/12$, and normalize the measure by a constant as in
\cite{BNS}. The resulting maps on $B_6$ are $\delta_j$-splitting
maps in the sense of \cite[Definition~3.1]{BNS} with $\delta_j\to0$.
We may increase $\delta_j$ to accommodate the rescaled lower Ricci
bound $-(n-1)\delta_j$. By \cite[Theorem~3.8(ii)]{BNS}, after passing
to a subsequence, the balls of radius $R_0=1/k$ have
Gromov--Hausdorff distance tending to zero from balls of the same
radius in $\RR^k\times Z_j$ centered at $(0,z_j)$.

Here the centers correspond up to $o(1)$. Indeed, a point in the
product ball at distance $d$ from its center has supremal distance
at least $\sqrt{R_0^2+d^2}$ from points of that ball, by taking an
opposite Euclidean direction. For the point paired with $x_j$ this
supremum is at most $R_0+o(1)$. The transverse slices of radius
$R_0/2$ have uniform covering numbers at each fixed resolution along
a tail of the sequence. Passing to a limit of these slices by finite
nets gives an exact product on the open ball of radius $R_0/4$ in
the limit. Indeed, all points in this smaller ball have transverse
coordinates in the retained slices, and conversely every limiting
product point strictly within this radius is approximated by points
of the product balls. This contradicts the restriction on tangent
cones. Here we used the two-sided bounds on the averaged Gram
matrix together with vanishing Hessian energy on the smooth
approximants.

\par\smallskip\noindent\textit{Points off the axis.}\enspace
At a point outside $\RR^\ell\times\{o_Y\}$ in a product
$\RR^\ell\times C(Y)$ of the above type, every tangent cone splits
$\RR^{\ell+1}$. In fact, write $r_*>0$ for the transverse radius of
the point. For two transverse points with radii $r,s=r_*+O(h)$
in a ball of radius $O(h)$, the cone formula gives
\[
 d_C^2=(r-s)^2+2rs(1-\cos\angle).
\]
Since $1-\cos\angle=O(h^2)$, replacing $rs$ by $r_*^2$ in
$h^{-2}d_C^2$ costs $O(h)$. Fix any sequence $h\downarrow0$
realizing the tangent cone in question. Along this sequence the
radius-$r_*$ slices with their rescaled ambient distances inherit
locally uniform covering bounds at each fixed resolution from
pointed convergence of the ambient spaces.
After diagonal extraction on bounded sets, the coordinate
$(r-r_*)/h$ ranges over a full line independently of the limiting
slice. This supplies the additional factor, including at singular
points off the axis.

\subsection{Harmonic functions from volume drop}\label{pack:s3}

\par\smallskip\noindent\textit{Scaling of the energy.}\enspace
For a working radius $r$ in the original metric set
\begin{equation}\label{pack:e1}
 \begin{aligned}
 A_z(r)&=\V_{16r}(z)-\V_{32r}(z)+\Lambda r^2,\\
 E(u)&=|\nabla^2u|^2+(\Ric+\Lambda g)(\nabla u,\nabla u),\\
 H_x(u,r)&=r^{-p}\int_{B_r(x)}E(u)\dm,\qquad p=n-2.
 \end{aligned}
\end{equation}
The working radius in Lemma~\ref{reg:common-ball} is $s=8r$,
so its $A_z(r)$ is $A_z(8r)$ in the notation of \eqref{pack:e1}.
The quadratic form $E$ is nonnegative. For vector-valued functions we
sum over the components. On replacing $g$ by $r^{-2}g$ and $u$ by
$u/r$, the lower curvature parameter becomes $\lambda=\Lambda r^2$.
The energy density is multiplied by $r^2$ and the volume measure by
$r^{-n}$. Thus $H_x(u,r)$ is the energy on the rescaled unit ball,
irrespective of the rank $q$. In what follows we work in these units,
write $g,m$ for the rescaled metric and volume, and use $\lambda$ in
the definitions of $E$ and $\V$. In particular,
$A_z(r)=\V_{16}(z)-\V_{32}(z)+\lambda$ in these units.

\par\smallskip\noindent\textit{A common Poisson equation.}\enspace
For $z\in B_{1/4}(x)$ write $d_z=d(z,\cdot)$ and $f_z=d_z^2/2$.
Take $c_0=n+C_n\lambda$ with the same dimensional constant at every
center. Laplacian comparison on $B_{32}(z)$ shows that the measure
$\zeta_z$ defined below is nonnegative. We set
\[
 \zeta_z=c_0\dm-\Delta f_z.
\]
Here we regard the distributional Laplacian as a measure.
The coarea formula and the flux of $\nabla f_z$ across distance
spheres give, for almost every $t$,
\[
 \zeta_z(B_t(z))=c_0 m(B_t(z))-t\,\partial_t m(B_t(z)).
\]
Consequently
\[
 \begin{aligned}
 c(n)\zeta_z(B_{16}(z))
 &\le\int_{16}^{32}\frac{\zeta_z(B_t(z))}{t^{n+1}}\,dt\\
 &\le16^{-n}m(B_{16}(z))-32^{-n}m(B_{32}(z))+C\lambda
 \le C A_z(r).
 \end{aligned}
\]
Indeed, $m(B_t(z))/t^n$ equals $\V_t(z)$ times
$V^n_{-\lambda/(n-1)}(t)/t^n$, and the latter factor is bounded and
nondecreasing on this interval for $\lambda\le1$.

Take a smooth domain $B_{12}(z)\Subset\Omega_z\Subset B_{16}(z)$
and solve
\[
 \Delta b_z=c_0\quad\text{in }\Omega_z,\qquad
 b_z=f_z\quad\text{on }\partial\Omega_z.
\]
Then $w=f_z-b_z$ has zero boundary values and $-\Delta w=\zeta_z$,
so $w\ge0$. Let $T$ solve $-\Delta T=1$ with zero boundary values.
For an exterior point $a$ at distance $40$ from $z$ we have
$24\le d_a\le56$ on $\Omega_z$. Laplacian comparison bounds
$\Delta d_a$ from above. Choosing $K$ large and then $L$ large
gives, in the sense of measures,
\[
 -\Delta\bigl[L(1-e^{-K d_a})\bigr]
 =LK e^{-K d_a}\bigl(K\dm-\Delta d_a\bigr)\ge\dm.
\]
Hence $0\le T\le L$. The harmonic function $b_z+c_0T$ has boundary
values $f_z$, which gives $|b_z|\le C$. Testing with $T$ and $w$ yields
\[
 \int_{\Omega_z}w\dm=\int_{\Omega_z}T\,d\zeta_z,\qquad
 \int_{\Omega_z}|\nabla w|^2\dm=\int_{\Omega_z}w\,d\zeta_z.
\]
These tests are valid for continuous $W^{1,2}_0$ functions vanishing
on the boundary. For the nonnegative functions here, first truncate
at a small positive level by replacing $h$ by $(h-\epsilon)_+$, then
smooth in the interior. The approximants can be taken to converge
both uniformly and in $W^{1,2}$. It follows that
\[
 0\le w\le C,\qquad
 \int_{\Omega_z}(w+|\nabla w|^2)\dm\le C A_z(r).
\]
The interior gradient estimate applied to the harmonic function
$b_z-c_0t^2/2$ on $\Omega_z\times\RR$ gives $|\nabla b_z|\le C$
on $B_8(z)$. In particular, as $A_z(r)\to0$, we have $w=o(1)$
uniformly on $B_6(z)$. A positive value bounded away from zero would
give a fixed positive integral on a small ball by the Lipschitz
bound and the volume lower bound.

\par\smallskip\noindent\textit{Control of the Ricci term.}\enspace
Choose a fixed smooth cutoff $0\le\chi\le1$ such that $\chi(f_z)$
is supported in $B_8(z)$ and equals one on $B_6(z)$. Put
\[
 F=|\nabla b_z|^2-2b_z,\qquad
 \psi(t)=c_0\chi'(t)+2t\chi''(t).
\]
Bochner's formula and the chain rule give
\begin{align*}
 \tfrac12\Delta F
 &=|\nabla^2 b_z-g|^2+c_0-n+\Ric(\nabla b_z,\nabla b_z),\\
 \Delta\chi(f_z)&=\psi(f_z)\dm-\chi'(f_z)\zeta_z .
\end{align*}
In the first identity the Laplacian is written as a function. Test
it with $\chi(f_z)$ and integrate by parts twice. In the resulting
pairing of $F$ with $\Delta\chi(f_z)$, the term containing $\zeta_z$
is $O(A_z(r))$ since $F$ is bounded on the support. In the remaining
term use $|\nabla f_z|^2=2f_z$ almost everywhere to write
\[
 F=|\nabla w|^2+2w-2\langle\nabla f_z,\nabla w\rangle
\]
and integrate the cross term by parts,
\begin{align*}
 -2\int\psi(f_z)\langle\nabla f_z,\nabla w\rangle\dm
 &=2\int w\psi(f_z)(c_0\dm-d\zeta_z)\\
 &\quad+4\int wf_z\psi'(f_z)\dm.
\end{align*}
Both terms are $O(A_z(r))$ by the bounds for $w$ and $\zeta_z$.
This retains linear dependence on the volume drop.
Since $c_0\ge n$ and $\lambda\le A_z(r)$, adding the integral of
$\lambda\chi(f_z)|\nabla b_z|^2$ gives
\begin{equation}\label{pack:e2}
 \int_{B_6(z)}\bigl(|\nabla^2 b_z-g|^2+
  (\Ric+\lambda g)(\nabla b_z,\nabla b_z)\bigr)\dm
 \le C A_z(r).
\end{equation}
The common right-hand side ensures that $b_z-b_{z'}$ is harmonic on
the overlap. For estimates integrated over arbitrarily many scales
we will instead use a Laplacian comparison error that vanishes
quadratically with distance.

\subsection{Distance matrices and variation of averaged inner products}\label{pack:s4}

\par\smallskip\noindent\textit{A Hilbert space realization of the distances.}\enspace
In the rescaled units of Section~\ref{pack:s3}, set
$\Phi(z)=\nabla b_z$ in the Hilbert space of square-integrable vector
fields on $B_{1/4}(x)$ with the averaged $L^2$ inner product. Uniformly
for $z,z'\in B_{1/6}(x)$, as $a=\max\{A_z(r),A_{z'}(r)\}\to0$,
\begin{equation}\label{pack:e3}
 \|\Phi(z)-\Phi(z')\|=d(z,z')+o(1).
\end{equation}
Indeed, the function $h=|\nabla(b_z-b_{z'})|$ has root mean square
oscillation at most $C\sqrt a$ on $B_{1/4}(x)$ by Poincar\'e's
inequality on the doubled ball and \eqref{pack:e2}, since the two
metric tensors cancel in the difference of Hessians. On
$B_\rho(z)\subset B_{1/4}(x)$, $0<\rho<1/16$, replacing the two
gradients by $\nabla f_z,\nabla f_{z'}$ costs at most
$C\rho^{-n/2}\sqrt a$ in root mean square by the estimate for
$\nabla w$ in Section~\ref{pack:s3}. Their lengths are $d_z\le\rho$
and $d_{z'}=d(z,z')+O(\rho)$ almost everywhere. Thus the root mean
square of $h-d(z,z')$ on $B_\rho(z)$ is bounded by
$C(\rho+\rho^{-n/2}\sqrt a)$. Restricting the oscillation estimate
about the mean on $B_{1/4}(x)$ to $B_\rho(z)$ costs a factor at most
$C\rho^{-n/2}$. This bounds the difference between that mean and
$d(z,z')$. Since the mean and root mean square of $h$ on the larger
ball differ by at most $C\sqrt a$, we obtain
\[
 \left|\|\Phi(z)-\Phi(z')\|-d(z,z')\right|
 \le C\bigl(\rho+\rho^{-n/2}\sqrt a\bigr).
\]
Letting $a$ tend to zero and then $\rho$ tend to zero proves
\eqref{pack:e3}.

Given $z_0,\ldots,z_q\in B_{1/6}(x)$, form the matrix
\[
 G_{ab}=\tfrac12(d_{a0}^2+d_{b0}^2-d_{ab}^2),\qquad
 d_{ab}=d(z_a,z_b),\qquad 1\le a,b\le q.
\]
Use $z_0$ only as the base point. Set
\[
 U^a=b_{z_a}-b_{z_0},\qquad
 \matG_{ab}=\fint_{B_{1/4}(x)}\langle\nabla U^a,\nabla U^b\rangle\dm .
\]
If $G\ge\alpha I$ and $\max_{0\le a\le q}A_{z_a}(r)\le\delta$
for sufficiently small $\delta=\delta(n,v,K_0,\alpha)$,
polarization of \eqref{pack:e3}
gives $\matG\ge(\alpha/2)I$. Thus $W=\matG^{-1/2}U$ is harmonic and
its gradients have averaged Gram matrix $I$ on $B_{1/4}(x)$. Moreover,
\begin{equation}\label{pack:e4}
 \sup_{B_2(x)}|\nabla W|\le C_\alpha,\qquad
 H_x(W,1)\le C_\alpha\sum_{a=0}^q A_{z_a}(r).
\end{equation}
In fact $\|\matG^{-1/2}\|\le\sqrt{2/\alpha}$, and \eqref{pack:e2}
controls each difference of Hessians and each gradient difference
in the nonnegative form $\Ric+\lambda g$. Since
$B_4(x)\subset B_6(z_a)$ for every $a$, the same right-hand side
bounds $\int_{B_4(x)}E(W)\dm$. The gradient bound follows from the
interior estimates for $b_{z_a}$.

\par\smallskip\noindent\textit{An error integrable in logarithmic scale.}\enspace
Write $f=d_x^2/2$ and $B_t=B_t(x)$. For $0<t\le1$ let
\[
 J_F(t)=t^{-n}\int_{B_t}F\dm,\quad
 \widehat\zeta=(n+C_n\lambda d_x^2)\dm-\Delta f,\quad
 D_*(t)=t^{-n}\widehat\zeta(B_t)+\lambda t^2.
\]
By Laplacian comparison $\widehat\zeta\ge0$. For smooth $F$, coarea
and the flux of $F\nabla f$ give
$t\,\partial_t\int_{B_t}F\dm=\int_{B_t}\divg(F\nabla f)$ for almost
every $t$, with the divergence read as a measure. Testing $\Delta F$
against $(t^2/2-f)_+$ gives
$\int_{B_t}\langle\nabla F,\nabla f\rangle\dm$.
Consequently
\begin{align*}
 t^{n+1}J'_F(t)
 &=\int_{B_t}(t^2/2-f)\Delta F\dm
    +C_n\lambda\int_{B_t}d_x^2F\dm
    -\int_{B_t}F\,d\widehat\zeta .
\end{align*}
For $F=1$, integration on $0<a<b\le1$ gives
\begin{equation}\label{pack:e5}
 \int_a^b D_*(t)\dt\le J_1(a)-J_1(b)+C\lambda b^2
 \le C\bigl(\V_a(x)-\V_b(x)+\lambda b^2\bigr).
\end{equation}
Here $J_1(t)=t^{-n}V^n_{-\lambda/(n-1)}(t)\V_t(x)$, and the factor
multiplying $\V_t$ is nondecreasing and bounded. The quadratic
dependence of the comparison error on $d_x$ is essential. A constant
error $C_n\lambda$ would contribute a term of order
$\lambda\log(b/a)$ even on Euclidean space with lower bound
$-\lambda g$.

For harmonic $u,v$ with gradients bounded by $L$, write
$J_{uv}=J_{\langle\nabla u,\nabla v\rangle}$ and let $E(u,v)$ be
the polarization of $E$. By Bochner's identity and positivity,
\[
 \tfrac12\Delta\langle\nabla u,\nabla v\rangle
 =E(u,v)-\lambda\langle\nabla u,\nabla v\rangle,\qquad
 |E(u,v)|\le\sqrt{E(u)E(v)}.
\]
The kernel $t^2/2-f$ lies between $0$ and $t^2/2$ on $B_t$ and is
at least $3t^2/8$ on $B_{t/2}$. Inserting these bounds in the
derivative formula and using Cauchy--Schwarz gives, almost everywhere,
\begin{equation}\label{pack:e6}
 \begin{aligned}
 cH_x(u,t/2)-CD_*(t)&\le tJ'_{uu}(t)
                    \le CH_x(u,t)+CD_*(t),\\
 |tJ'_{uv}(t)|&\le C\sqrt{H_x(u,t)H_x(v,t)}+CD_*(t).
 \end{aligned}
\end{equation}
The error constants may depend on $L$. Finally, $|tJ'_1|\le CD_*(t)$
and $J_1\ge c>0$. Since $|J_{uv}|\le L^2J_1$, the quotient rule
gives the same estimates, up to constants, for the true ball averages
$J_{uv}/J_1$.

\subsection{One-step decay and the normalized residual}\label{pack:s5}

\par\smallskip\noindent\textit{The decay estimate.}\enspace
Fix $L,\alpha,\eta'>0$. There are an integer $B\ge100$,
$\theta=B^{-1}$, $\epsilon_0>0$ and $C_0<\infty$ with the following
property. Work in units in which the scale is one, and suppose that
\[
 \rankgap(x,t)\ge\eta'\quad(\theta\le t\le1),\qquad
 \V_\theta(x)-\V_1(x)+\lambda\le\epsilon_0 .
\]
Suppose also that $z_0,\ldots,z_q\in B_{1/6}(x)$ have Gram matrix
$G\ge\alpha I$ in the sense of Section~\ref{pack:s4}. Then every
harmonic function $u$ on $B_2(x)$ with $|\nabla u|\le L$ satisfies
\begin{equation}\label{pack:e7}
 H_x(u,\theta)\le\tfrac12 H_x(u,1)+C_0\sum_{a=0}^q A_{z_a}(1).
\end{equation}

\par\smallskip\noindent\textit{Projection onto the harmonic frame.}\enspace
If the assertion fails, choose counterexamples with
$\theta\downarrow0$, $\epsilon_0\downarrow0$ and
$C_0\theta^{2p}\to\infty$. We suppress the sequence index and write
$B_t=B_t(x)$, $h=H_x(u,1)$ and $a=\sum_{i=0}^q A_{z_i}(1)$.
The failure of \eqref{pack:e7} and the bound
$H_x(u,\theta)\le\theta^{-p}h$ imply
\[
 h>0,\qquad \frac{a}{h}\le\frac{\theta^{-p}}{C_0}=o(\theta^p).
\]
Testing $E(u)=\tfrac12\Delta|\nabla u|^2+\lambda|\nabla u|^2$
against a cutoff supported in $B_2$ and equal to one on $B_1$
gives $h\le CL^2$. Thus $a\to0$, and we may use the map $W$
of \eqref{pack:e4}.

Project $\nabla u$ onto the span of $\nabla W_1,\ldots,\nabla W_q$
with constant coefficients in the averaged $L^2$ inner product on
$B_{1/4}$. The residual $v=u-b\cdot W$ satisfies
\[
 b_i=\fint_{B_{1/4}}\langle\nabla u,\nabla W_i\rangle\dm,\qquad
 |b|\le L,\qquad J_{vW_i}(1/4)=0.
\]
The square root of $H_x(\cdot,t)$ is a seminorm. Since
$H_x(W,\theta)\le C_\alpha\theta^{-p}a=o(h)$ and
$H_x(u,\theta)>h/2$, the triangle inequality at both scales gives
\[
 H_x(v,1)\le Ch,\qquad H_x(v,\theta)\ge ch .
\]

We claim that $M=\int_{B_{1/4}}|\nabla v|^2\dm\le Ch$ along this
sequence. Otherwise, after passing to a subsequence with $M/h\to\infty$,
the joint averaged Gram matrix of $(W,v/\sqrt M)$ on $B_{1/4}$ is
$\operatorname{diag}(I_q,m(B_{1/4})^{-1})$, uniformly bounded above
and below. Its energy on $B_1$ is at most $C_\alpha a+Ch/M=o(1)$.
Since $\lambda\to0$ and the rank gap persists at every fixed scale
in $(0,1]$, these $q+1$ harmonic functions contradict the rank
restriction of Section~\ref{pack:s2}.

Set $w=v/\sqrt h$. We have $H_x(w,1)\le C$ and
$\int_{B_{1/4}}|\nabla w|^2\dm\le C$. By the weak Poincar\'e inequality
on $B_{1/2}$ the mean square oscillation of $|\nabla w|$ is controlled by
the Hessian energy on $B_1$. The bound on $B_{1/4}$ controls the mean
on $B_{1/2}$ by volume comparison. Consequently
$\int_{B_{1/2}}|\nabla w|^2\dm\le C$, and the mean-value inequality
for $\Delta|\nabla w|^2\ge-2\lambda|\nabla w|^2$ gives
$\sup_{B_{1/3}}|\nabla w|\le C$.

\par\smallskip\noindent\textit{Orthogonality across scales.}\enspace
Bochner's formula with a cutoff on $B_{2\theta}$ now gives
\[
 0<c\le H_x(w,\theta)\le C J_{ww}(2\theta).
\]
By \eqref{pack:e5} the integral of $D_*(t)$ against $dt/t$ on
$[2\theta,1/4]$ tends to zero. Integrating the lower bound in
\eqref{pack:e6} from $2\theta$ to $t$ therefore gives
$J_{ww}(t)\ge c'>0$ throughout this interval. Moreover,
\[
 \int_{2\theta}^{1/4} H_x(w,t)\dt\le C,\qquad
 \int_{2\theta}^{1/4} H_x(W,t)\dt
 \le C_\alpha a\theta^{-p}=o(1).
\]
Indeed, the same lower bound controls the integral of $H_x(w,t)$ up to
$1/8$ by $J_{ww}(1/4)+o(1)$ times a constant. On $[1/8,1/4]$ use
$H_x(w,t)\le t^{-p}H_x(w,1)$. The second estimate follows from
\eqref{pack:e4} and $p=n-2>0$.

Since $J_{wW_i}(1/4)=0$, the mixed estimate in \eqref{pack:e6}
and Cauchy--Schwarz in $dt/t$ give $\sup_t|J_{wW_i}(t)|=o(1)$
on the entire interval. Applying the same estimate to pairs of
components of $W$ and using $|tJ'_1(t)|\le CD_*(t)$ gives
\[
 \left(J_{W_iW_j}(t)/J_1(t)\right)_{i,j=1}^q=I_q+o(1)
\]
uniformly there. The averaged Gram matrix of $(W,w)$ is thus uniformly
positive definite and bounded above.

The logarithmic length of $[\sqrt\theta,\theta^{1/4}]$ tends to
infinity. For small $\theta$ its fourfold dilate lies in
$[2\theta,1/4]$, so for some $s\in[\sqrt\theta,\theta^{1/4}]$ we have
$H_x(w,4s)+H_x(W,4s)=o(1)$. On rescaling lengths and the functions by
$s^{-1}$, we have a uniformly nondegenerate averaged Gram matrix on
the unit ball and vanishing energy on the ball of radius four.
The rank gap holds on $[\theta/s,1/s]$ with $\theta/s\to0$.
Section~\ref{pack:s2} again rules out these $q+1$ directions, proving
\eqref{pack:e7}. Both applications of the rank restriction use a
range of scales. The exponent $p=n-2$ here comes from scaling the
second-order energy, independently of the packing exponent $q$.

\subsection{Local packing under small volume drop}\label{pack:s6}

\par\smallskip\noindent\textit{The local estimate.}\enspace
Choose a unit of length small enough for the volume bounds, exterior
points and enlarged balls of Section~\ref{pack:s2} to be available.
Given $\eta'>0$, there exist $c,\varepsilon\in(0,1)$ and $A\ge1$
depending only on $\eta'$ and the fixed data of that section such that
the following holds. Let $\Cset\subset B_2(z_*)$ be finite and
$D\colon\Cset\to(0,1]$ be $c$-Lipschitz. Suppose that for every
$z\in\Cset$,
\begin{equation}\label{pack:e8}
 \begin{gathered}
 \Lambda\le\varepsilon,\qquad
 \V_{\varepsilon D(z)}(z)-\V_{32}(z)\le\varepsilon,\\
 \rankgap(z,t)\ge\eta'\qquad(\varepsilon D(z)\le t\le32).
 \end{gathered}
\end{equation}
If $x_0\in\Cset$, $0<r\le1/100$ and $d(x_0,z_*)+100r\le2$,
then for any pairwise disjoint open balls $B_{t_i}(x_i)$,
\begin{equation}\label{pack:e9}
 x_i\in\Cset\cap B_r(x_0),\qquad D(x_i)\le t_i\le r
 \quad\Longrightarrow\quad \sum_i t_i^q\le A r^q .
\end{equation}

The volume ratios at distinct centers may be close to different
values. Moreover, $\Cset$ may be sparse at some scales. We retain
the original centers throughout and record separately for each target
ball the first scale at which we cannot find a frame. We write
$C_{\rm u}$ for constants depending only on the fixed data, uniformly
in the small parameter $\tau$ below and all subsequent choices.

\par\smallskip\noindent\textit{A frame or a lower-dimensional cover.}\enspace
Fix $0<\tau<10^{-3}$. Let $x\in\Cset$, $D(x)\le s/K$,
$0<s\le16r$, with $K\ge2$ to be chosen. Every
$z\in\Cset\cap B_{s/8}(x)$ satisfies
$D(z)\le s/K+cs/8\le s$. As $s\le1$, \eqref{pack:e8} gives
$A_z(s)\le2\varepsilon$. In units of $s$, the map $\Phi$ of
\eqref{pack:e3} thus preserves distances up to an additive $o(1)$
as $\varepsilon\to0$, uniformly in the number of points.

Start with $x$. At each step choose a point whose image has distance
at least $\tau/20$ from the affine span of the preceding images.
If $q$ steps succeed, Gram--Schmidt gives a determinant of at least
$(\tau/20)^{2q}$ for the Gram matrix of the differences from $\Phi(x)$.
Its trace is bounded in terms of $n$, by the diameter bound on the image.
Choose $\alpha=\alpha(n,\tau)>0$ sufficiently small. For sufficiently
small $\varepsilon$, polarization in \eqref{pack:e3} gives $G\ge2\alpha I$
for the matrix formed from the rescaled distances of the chosen points.

If the selection stops earlier, all images lie within $\tau/20$ of
an affine plane of dimension at most $q-1$. Take a $\tau/10$-net
in their bounded projection onto that plane, using one point in
dimension zero. Assign each projected point to a nearest net point
and choose one original center from each nonempty class. Images in
a class are at distance at most $3\tau/10$ from one another.
Taking the error in \eqref{pack:e3} smaller than $\tau/10$ and
returning to the original metric gives
\begin{equation}\label{pack:e10}
 \Cset\cap B_{s/8}(x)\subset\bigcup_{\beta=1}^{N}B_{\tau s}(y_\beta),
 \qquad N\le C_{\rm u}\tau^{1-q},
\end{equation}
where $y_\beta\in\Cset\cap B_{s/8}(x)$. Only the dimension and
diameter of the projection enter the net bound, so its constant
is independent of $\alpha$ and $\tau$.

\par\smallskip\noindent\textit{The first radius of failure.}\enspace
Suppose \eqref{pack:e9} fails. With $\Cset$ and $D$ fixed, take the
infimum $r_*$ of the failure radii over all admissible centers and
packings. Since $r_*\ge\min_{\Cset}D>0$, we may fix a failing
configuration with $r<2r_*$. Call its balls the targets. The estimate
\eqref{pack:e9} holds at every center of $\Cset\cap B_{4r}(x_0)$
at every radius $s\le r/2$. Indeed, $s<r_*$ and
$4r+100s\le54r$ gives the required interior margin.

It follows that every disjoint family with centers
$y\in\Cset\cap B_{3r}(x_0)$ and radii $D(y)\le t\le r$ has
$\sum t^q\le C_{\rm u}Ar^q$. Doubling bounds the number of members
of radius greater than $r/4$. Cover the remaining centers by a bounded
number of balls of radius $r/2$ centered at such points, assign each
center to one ball and apply \eqref{pack:e9} in each ball.
In particular, for the target family,
\begin{equation}\label{pack:e11}
 \sum_{\substack{d(x_i,z)<s\\ t_i\le s}}t_i^q\le C_{\rm u}A s^q
 \qquad(z\in\Cset\cap B_{3r}(x_0),\ 0<s\le r).
\end{equation}
For $s\le r/2$ this follows directly from the choice of $r$.
For larger $s$ the preceding bound suffices since $r<2s$.
Thus at the failure radius we have used only a bound with the extra
factor $C_{\rm u}$. The uniformity in $\tau$ of the constants in
\eqref{pack:e10} and \eqref{pack:e12} below will be essential for
the absorption in \eqref{pack:e14}.

\subsection{A finite tree of nets, stopping scales and energy sums}\label{pack:s7}

\par\smallskip\noindent\textit{The initial map.}\enspace
The targets with $t_i>r/K$ contribute at most $C_Kr^q$ by doubling.
Call the remaining targets small. If there is a small target with
center $x_*$, perform the selection of Section~\ref{pack:s6} at $x_*$
with $s=16r$. If it fails, $B_{s/8}(x_*)$ contains all target centers.
Each covering center in \eqref{pack:e10} lies in $B_{3r}(x_0)$,
and $r/K<16\tau r<r/2$ once $K>1/\tau$. Assigning each small target
to one covering ball and using \eqref{pack:e9} at radius $16\tau r$
bounds their total contribution by
$C_{\rm u}\tau^{1-q}A(16\tau r)^q=C_{\rm u}16^q\tau Ar^q$.

Suppose the selection succeeds. Apply \eqref{pack:e4} at this scale
and restore the original units of length to obtain a harmonic map
$U$ into $\RR^q$. Its averaged Gram matrix on $B_{4r}(x_*)$ is $I_q$.
In particular,
\begin{equation}\label{pack:e12}
 \sup_{B_{2r}(x_*)}|\nabla U|\le C_{\rm u},\qquad
 U(B_r(x_0))\subset B_{C_{\rm u}r}(U(x_*)).
\end{equation}
Indeed, the average of $|\nabla U|^2$ on $B_{4r}(x_*)$ is $q$.
Bochner's formula and the interior mean-value inequality therefore
give the first bound independently of $\alpha$. Integrate along
minimizing segments from $x_*$ to obtain the second.

On larger balls we allow the gradient bound to depend on $\alpha$.
By \eqref{pack:e2} and \eqref{pack:e4},
\[
 \sup_{B_{16r}(x_*)}|\nabla U|\le C_\alpha,\qquad
 H_{x_*}(U,16r)\le C_\alpha\varepsilon .
\]
For every target, $B_{4r}(x_i)\subset B_{6r}(x_*)$. In particular
$H_{x_i}(U,r)\le C_\alpha\varepsilon$. Applying Poincar\'e on
$B_{6r}(x_*)$ to the entries of the pointwise Gram matrix, using
the energy on $B_{12r}(x_*)$, bounds their root mean square
oscillations by $C_\alpha\sqrt\varepsilon$. Comparison with the
averages on $B_{4r}(x_*)$ thus gives averaged Gram matrix
$I_q+O_\alpha(\sqrt\varepsilon)$ on $B_{ur}(x_i)$ for $1/4\le u\le4$.

\par\smallskip\noindent\textit{Stopping at the first failed selection.}\enspace
Use the larger gradient bound, $\alpha$ and $\eta'$ to fix $B$ in
\eqref{pack:e7}, and let $s_j=rB^{-j}$ for $j\ge0$. For each small
target perform the selection at $x_i$ at the successive scales
$s_j\ge Kt_i$, stopping at the first failure. Denote the failure
scale, when it exists, by $s_i^*$, and let $I_i$ consist of the
successful scales strictly before it. If no selection fails, $I_i$
contains every tested scale. Only scales in $I_i$ enter the energy sum.

\par\smallskip\noindent\textit{A measure on the tree.}\enspace
Write $\Cset'=\Cset\cap B_{3r}(x_0)$. For a small $a_0\in(0,1)$
take nested maximal $l_j$-separated nets in $\Cset'$, where
$l_j=a_0s_j$. Extend each net to the next and give each point of
the next net a nearest parent, breaking ties arbitrarily. Choose
the last level beyond all tests and fine enough that its net equals
$\Cset'$. A cell $Q$ at level $j$ consists of the terminal descendants
of its representative $x_Q$. We distinguish vertices at different
levels even if their sets of descendants coincide. Each representative
persists in all finer nets, so $x_Q\in Q$, and every point of $Q$
lies within $\sum_{k\ge j}l_k\le2l_j$ of $x_Q$.

The representatives of incomparable cells are separated by at least
one quarter of the larger net spacing. At the same level this follows
from separation. For levels $j<k$, the level-$(j+1)$ ancestor of the
finer representative has a parent other than the coarser representative.
It is at distance at least $l_j/2$ from the latter by the nearest-parent
rule. The remaining displacement is at most $l_j/(B-1)$.

Write $P\prec Q$ for immediate children and define recursively from
the leaves, with empty sums equal to zero,
\[
 \begin{gathered}
 d_Q=l_j^q\,\mathbf 1_{\{D(x_Q)\le l_j/16\}},\qquad
 L_Q=\max\Bigl\{d_Q,\sum_{P\prec Q}L_P\Bigr\},\\
 \mu=\sum_Q\Bigl(L_Q-\sum_{P\prec Q}L_P\Bigr)\delta_{x_Q}.
 \end{gathered}
\]
This is a nonnegative measure. Summing the coefficients in the
subtree of $Q$ gives $L_Q$, hence $\mu(Q)\ge L_Q$. The total mass
is the sum of $L_Q$ over the roots. By the recursion it is also
the maximum of $\sum_{Q\in\mathcal A}d_Q$ over antichains
$\mathcal A$. Indeed, in each subtree one may take the root alone
or combine antichains from its children. For cells with $d_Q>0$
in such an antichain the balls $B_{l_j/16}(x_Q)$ are disjoint and
have radii between $D(x_Q)$ and $r$. The coarse bound of
Section~\ref{pack:s6} yields $\mu(\Cset')\le C_{\rm u}Ar^q$.

\par\smallskip\noindent\textit{Minimizing the volume drop in each cell.}\enspace
Choose $a_0<1/100$ so small in terms of $n,\alpha$ that perturbing
each normalized distance by at most $8a_0$ preserves $G\ge\alpha I$
whenever initially $G\ge2\alpha I$. This follows from the formula
for $G$ on bounded distance arrays. Take $K>1/\tau$ with
$K\ge10^4/a_0$, and $c<a_0/10^4$. At a successful scale $s=s_j\in I_i$
each selected point belongs to $\Cset'$. Its level-$j$ cell satisfies
\[
 D(x_Q)\le t_i+c(s/8+2a_0s)<a_0s/16,
 \qquad \mu(Q)\ge(a_0s)^q.
\]
Every point of the cell lies within $4a_0s$ of the selected point,
hence in $B_{s/6}(x_i)$, with $D\le s$ by the Lipschitz bound.
Replace each selected point by a minimizer of $A_z(s)$ in its cell.
All normalized distances change by at most $8a_0$, so the new points
still form a frame. In particular the cells are distinct, since
otherwise the same minimizer could be used twice.

Let $a_i(s)$ be the sum of $A_z(s)$ at these $q+1$ minimizers.
Bounding each minimum by the $\mu$-average on its cell gives
\[
 a_i(s)\le C s^{-q}
 \sum_{\substack{z\in\Cset'\cap B_s(x_i)\\D(z)\le s}}
       \mu(\{z\}) A_z(s),
\]
where $C$ may now depend on $a_0$. Multiply by $t_i^q$ and sum
over $i$ and $s\in I_i$. At fixed $s,z$, every contributing target
has $d(x_i,z)<s$ and $t_i\le s$, so \eqref{pack:e11} bounds the
inner sum of $t_i^q$ by $C_{\rm u}As^q$. The resulting bound is
\[
 C A\sum_{z\in\Cset'}\mu(\{z\})
       \sum_{j:\,s_j\ge D(z)} A_z(s_j).
\]
For fixed $z$ the intervals $[16s_j,32s_j]$ in this sum are disjoint
and contained in $[\varepsilon D(z),32]$. By \eqref{pack:e8} their
volume drops sum to at most $\varepsilon$, and
$\Lambda\sum_{j\ge0}s_j^2=\Lambda r^2/(1-B^{-2})\le C\varepsilon$.
The bound on the mass of $\mu$ now gives
\begin{equation}\label{pack:e13}
 b_i=\sum_{s\in I_i}a_i(s),\qquad
 \sum_{i:\,t_i\le r/K} t_i^q b_i\le C A^2\varepsilon r^q .
\end{equation}

\subsection{Separation by the common map and the local packing bound}\label{pack:s8}

Call a small target $x_i$ good if $b_i\le d_0$, where $d_0>0$ will be
chosen below. By \eqref{pack:e13} the other small targets contribute at
most $CA^2\varepsilon r^q/d_0$. For a good target apply \eqref{pack:e7}
to each component of $U$ at each $s\in I_i$. Indeed, $\theta s\ge
\varepsilon D(x_i)$ if $\varepsilon<\theta$, and the volume drop
plus the rescaled curvature parameter is at most
$2\varepsilon\le\epsilon_0$ by \eqref{pack:e8}. Summing the resulting
geometric recursion from the initial bound at $r$ gives
\[
 \sum_{s\in I_i}H_{x_i}(U,s)
 \le 2H_{x_i}(U,r)+C\sum_{s\in I_i}a_i(s)
 \le C(\varepsilon+d_0).
\]
For $\theta s\le t\le s$ we have
$H_{x_i}(U,t)\le\theta^{-p}H_{x_i}(U,s)$. Thus the integral of
the energy against $dt/t$ over the union of these intervals is at
most $C\theta^{-p}\log(1/\theta)(\varepsilon+d_0)$.
The intervals are consecutive, so \eqref{pack:e5} bounds the
integral of $D_*$ over their union by $C\varepsilon$. Integrating
\eqref{pack:e6} and dividing by $J_1$, which is bounded below, shows
that the average gradient Gram matrix of $U$ is $I+o(1)$ on every
$B_{s/4}(x_i)$ with $s\in I_i$. The error tends to zero uniformly as
$d_0,\varepsilon\to0$ with the preceding parameters fixed.
For $s=16r$ the same conclusion and $H_{x_i}(U,s)\le
C_\alpha\varepsilon$ follow from \eqref{pack:e2} and \eqref{pack:e4}
by Poincar\'e and volume comparison, since $d(x_i,x_*)<2r$.

\par\smallskip\noindent\textit{Separation of pairs.}\enspace
Let $x,y$ be two distinct good centers at distance $d$. If $Kd\le r$,
take the smallest $s=s_j\ge Kd$ and suppose this scale belongs to
both sets of successful scales. If $Kd>r$, take $s=16r$ without
any further condition. In either case
\[
 \min\{\theta/K,1/(16K)\}\le d/s\le 1/8 .
\]
We claim that $|U(y)-U(x)|\ge d/2$. In units of $s$ write
$\rho=d/s$, $U'=U/s$ and $v=b_y-b_x$. The two potential errors
$A_x(s),A_y(s)$ are at most $2\varepsilon$ by disjointness and
\eqref{pack:e8}. By \eqref{pack:e2}, \eqref{pack:e3} and uniform
approximation of the squared distance potentials,
\[
 \left(\fint_{B_{1/4}(x)}|\nabla v|^2\dm\right)^{1/2}
 =\rho+o(1),\qquad |v(y)-v(x)|=\rho^2+o(1).
\]
Choose $\xi\in\RR^q$ so that the gradient of
$F=v-\xi\cdot U'$ is orthogonal to the gradients of the components
of $U'$ in this averaged inner product. The Gram bound gives
$|\xi|\le C$. The mean square of $|\nabla F|$ tends uniformly to
zero. Otherwise on a subsequence the joint Gram matrix of
$(U',F)$ would be uniformly positive definite, while the energy
on $B_1(x)$ tends to zero. This contradicts the rank restriction
of Section~\ref{pack:s2}, since
$\varepsilon D(x)/s\le\varepsilon\rho\to0$. It follows that
$|\xi|=\rho+o(1)$.

The ball of radius $3/32$ about a midpoint of $x,y$ contains both
points with a margin of at least $1/32$, and its double lies in
$B_{1/4}(x)$. Weak Poincar\'e gives vanishing mean oscillation of
$F$ on the smaller ball. The uniform Lipschitz bound and the volume
lower bound then give $|F(y)-F(x)|=o(1)$. Consequently
\[
 \rho^2\le (\rho+o(1))\,|U(y)-U(x)|/s+o(1).
\]
The positive lower bound for $\rho$ proves the claim.

\par\smallskip\noindent\textit{Centers at which the selection stops.}\enspace
For two good centers that never stop, disjointness gives
$d\ge t_i+t_j$, so the required scale was tested at both whenever
$Kd\le r$. The balls in $\RR^q$ of radii $t_i/3$ about their images
are therefore disjoint. By \eqref{pack:e12} this part contributes
at most $C_{\rm u}r^q$.

Among the good centers that stop, greedily select disjoint
$B_{s_i^*/100}(x_i)$ in order of nonincreasing $s_i^*$.
Two selected centers have $d\ge (s_i^*+s_j^*)/100$. Since
$K>200$, the comparison scale $s\ge Kd$, when needed, is strictly above both
stopping scales and hence successful at both centers. The image balls
of radii $s_i^*/300$ are disjoint, so \eqref{pack:e12} gives
$\sum_{\mathrm{selected}}(s_i^*)^q\le C_{\rm u}r^q$.

Assign each discarded center to a selected ball that blocked it.
The group of a selected $x_i$, including $x_i$ itself, lies in
$B_{s_i^*/50}(x_i)$ and has target radii at most
$s_i^*/K\le\tau s_i^*$. Apply \eqref{pack:e10} at the failed
selection of $x_i$. The covering centers lie within $2r$ of $x_0$
and the covering radii $\tau s_i^*$ are less than $r/2$.
Thus the first-failure argument of Section~\ref{pack:s6} applies
to each covering ball, bounding the group by
$C_{\rm u}\tau^{1-q}A(\tau s_i^*)^q$.

Combining these bounds, including the alternative in which the
initial selection already fails, gives
\begin{equation}\label{pack:e14}
 \sum_i t_i^q\le
 \bigl(C_K+C_{\rm u}+C_{\rm u}\tau A+CA^2\varepsilon/d_0\bigr)r^q .
\end{equation}
Here $C_{\rm u}$ is independent of $\tau$. Choose $\tau$ so that
$C_{\rm u}\tau<1/4$, then fix $\alpha,B,a_0,K,c$ as above.
Take $A>4(C_K+C_{\rm u}+1)$, then $d_0$ sufficiently small for
the separation argument, and finally $\varepsilon$ small enough
for all preceding estimates and $CA^2\varepsilon/d_0<A/4$.
This contradicts failure at $r$ and proves \eqref{pack:e9}.

\subsection{Localization by volume ratio}\label{pack:s9}

We now remove the small volume drop assumption. Work first with a
finite family in the smooth case of \eqref{pack:U}, and take
$\eta'=\eta$ in \eqref{pack:e8}. Fix the resulting $c,\varepsilon$
smaller than $1/100$. Choose
$L_0=64$, $H\ge100/c$ and $0<d_*<1/(100H)$.
We will take $L>L_0$, $\kappa<\varepsilon d_*$ and $8Lr_0\le1$,
decreasing $r_0$ so that in units of $8r$ for $r\le r_0$ the
curvature parameter is at most $\varepsilon$ and all the local
requirements of Section~\ref{pack:s2} hold.

For $0\le b\le1$ and any ball $B_r(a)$ with $0<r\le r_0$,
retain the indices satisfying
\[
 x_i\in B_r(a),\qquad t_i\le r,\qquad \V_{8Lr}(x_i)\ge b .
\]
In units of $8r$ set $u_i=t_i/(8r)$. Retaining the notation
$d,\V,\rankgap$ for the rescaled quantities, we have
\[
 \begin{gathered}
 u_i\le1/8,\qquad u_i+u_j\le d(x_i,x_j)<1/4\quad(i\ne j),\\
 \V_L(x_i)\ge b,\qquad
 \rankgap(x_i,t)\ge\eta\quad(\kappa u_i\le t\le1/(8r)).
 \end{gathered}
\]
Call $s\in[d_*u_i,L_0]$ bad at $x_i$ if
$\V_{\varepsilon s}(x_i)> b+\varepsilon/2$.

We record a bound for a subfamily of these centers, denoted by $w$,
with disjoint balls $B_{D_w}(w)$. Suppose $d_*u_w\le D_w<1/10$,
the radii are $c$-Lipschitz on this subfamily, and no scale in
$[D_w,L_0]$ is bad at $w$. Then
\[
 \sum_w D_w^q\le A'
\]
with $A'$ independent of $b,L,\kappa,r_0$. Indeed,
$\kappa u_w\le\varepsilon D_w$ and $32<L\le1/(8r)$.
Testing at $D_w$ and using monotonicity give
$b\le\V_t(w)\le b+\varepsilon/2$ for $\varepsilon D_w\le t\le32$.
Thus \eqref{pack:e8} holds on this subfamily. Count the radii
greater than $1/200$ by separation. Cover the remaining centers by
boundedly many balls of radius $1/100$ centered among them and apply
\eqref{pack:e9} in each, taking $z_*$ to be any one of the centers.
The diameter bound $1/4$ provides the required interior margin.

\subsection{A sparse covering and induction on the volume ratio}\label{pack:s10}

\par\smallskip\noindent\textit{Covering near a bad scale.}\enspace
Given $\zeta>0$, we can choose $0<\ell<1/(8L_0)$, then $L$ large
and $\lambda_0,\epsilon_1,\kappa,Lr_0$ sufficiently small and positive,
so that the following holds for every selection in
Section~\ref{pack:s9}. If $s$ is bad at $x_i$, the set
\[
 \bigl\{x_j\in B_{Hs}(x_i):\V_{\lambda_0s}(x_j)\le b+\epsilon_1\bigr\}
\]
can be covered by balls of radius $\ell s$ whose radii have
$q$th powers summing to at most $\zeta s^q$.

To see this, fix $\ell$ as specified below. If the assertion fails,
take counterexamples with $L\to\infty$ and
$\lambda_0,\epsilon_1,\kappa,Lr_0\to0$. Rescale by $s$ about the
bad center. The physical unit $8rs$ tends to zero since $s\le L_0$.
By pointed compactness and volume convergence, pass to a noncollapsed
limit $(Z,x)$ with $b\to b_\infty$ and with the sets to be covered
converging in the Hausdorff sense to a nonempty compact
$F\subset\overline B_H(x)$. The limit with $\HH^n$ is
$\mathrm{RCD}(0,n)$ by \cite[Theorem~1.2]{DPG18}, applied with any
fixed negative lower bound on a tail and then letting the bound
increase to zero.

For $y\in F$ choose corresponding centers $x_j$. At any fixed
$T>0$, eventually $\lambda_0<T<L/s$. In the preceding units,
\[
 b\le \V_L(x_j)\le \V_{Ts}(x_j)
 \le \V_{\lambda_0s}(x_j)\le b+\epsilon_1 .
\]
Hence $\HH^n(B_T(y))=b_\infty\omega_n T^n$ for every $T>0$.
By \cite[Theorem~1.1]{DPG16} the entire space is a cone with
vertex $y$. Indeed, noncollapse excludes the one-dimensional cases,
and the theorem gives cone balls with their ambient distances on
arbitrarily large inner half-balls. Each such ball of radius greater
than one determines the same link by the cone cosine law on the unit
sphere, so the isometries may be chosen compatibly.

At one vertex write $Z=\RR^m\times C(Y)$ with $m$ maximal.
Every vertex lies on the axis $\RR^m\times\{o_Y\}$. Otherwise its
tangent cone, isometric to $Z$ itself, would split off one more
line by Section~\ref{pack:s2}. At the bad center the rank gap holds
in the new units on
$[\kappa u_i/s,1/(8rs)]$. The lower endpoint is at most
$\kappa/d_*\to0$ and the upper endpoint tends to infinity.
Thus no tangent cone at $x$ splits $\RR^{q+1}$. If $m\ge q$,
this forces $x$ to be on the axis. Translation along the axis
then gives volume ratio $b_\infty$ at $x$ at radius $\varepsilon$,
whereas badness and volume convergence give at least
$b_\infty+\varepsilon/2$. Consequently $m\le q-1$.

The portion of the axis in $\overline B_H(x)$ can be covered by
$C(n,H)\ell^{1-q}$ balls of radius $\ell/3$. Transferring this
cover to the sequence and enlarging the radii to $\ell$ contradicts
failure, provided $\ell$ was chosen with $C(n,H)\ell<\zeta$.

\par\smallskip\noindent\textit{Induction.}\enspace
For the fixed original finite family let $M_b$ be the supremum of
$\sum_i(t_i/r)^q$ over the selections of Section~\ref{pack:s9},
allowing all centers $a$ and $0<r\le r_0$. It is bounded by the
cardinality of the family and vanishes for $b>1$. Assume that
$M_{b+\epsilon_1}$ has a bound independent of the family.
If $M_b>0$, take a selection with sum greater than $M_b/2$.
For a bad scale $s$ at $x_i$ we claim
\begin{equation}\label{pack:e15}
 \sum_{x_j\in B_{Hs}(x_i)}u_j^q\le(\zeta M_b+C_b)s^q .
\end{equation}
For the centers in the sparse cover, each covering ball has
original radius $r'=8r\ell s<r$. Thus $\V_{8Lr'}\ge b$ at its
assigned centers. Those with $t_j\le r'$ contribute at most
$M_b(\ell s)^q$ in the $8r$ units, hence at most $\zeta M_b s^q$
in total over the cover.

Cover the other centers by a bounded number of balls of radius
$\lambda_0s/(8L)$ in the same units. Now $r'=r\lambda_0s/L<r$
and $8Lr'=8r\lambda_0s$, precisely the radius at which their
original volume ratios exceed $b+\epsilon_1$. For $t_j\le r'$ we
can therefore use $M_{b+\epsilon_1}$ in each ball. In both covers,
the remaining indices with $t_j>r'$ are bounded in number per ball
by separation and doubling. For $j\ne i$ we have $u_j\le Hs$,
while $u_i\le s/d_*$. Their total contribution is thus bounded by
$C_b s^q$, proving \eqref{pack:e15}. Here $C_b$ may depend on the
fixed covering parameters and the bound at the next level, but is
independent of $M_b$ and the family.

\par\smallskip\noindent\textit{Choice of representatives.}\enspace
For each retained center put
\[
 D_i=\max\bigl\{d_*u_i,\ 2\sup\{s:s\text{ is bad at }x_i\}\bigr\},
 \qquad \sup\varnothing=0 .
\]
If some $D_i\ge1/10$, there is a bad $s>D_i/4$ at $x_i$.
Then $Hs>1/4$ and \eqref{pack:e15} covers the entire selection.

Otherwise assign each $i$ to a maximizer $j$ of $D_j-cd(x_i,x_j)$.
The triangle inequality gives
\[
 D_j\ge D_k-cd(x_j,x_k)\quad\text{for all }k,\qquad
 d(x_i,x_j)\le D_j/c .
\]
In particular $D$ is $c$-Lipschitz on the set of chosen indices.
From these choose disjoint $B_{D_w}(w)$ greedily in order of
nonincreasing radius, assigning each discarded ball to a retained
one that it meets. Each original index assigned in this way to $w$
lies within $(2+1/c)D_w$ of it. There is no bad scale in
$[D_w,L_0]$ at $w$, so Section~\ref{pack:s9} gives
$\sum_w D_w^q\le A'$.

If $D_w=d_*u_w$, the group contains at most $w$, since
$(2+1/c)d_*<1$ and the $u_i$-balls are disjoint. Its contribution
is at most $d_*^{-q}D_w^q$. Otherwise take a bad scale
$D_w/4<s\le D_w/2$ at $w$. Since $H/4>2+1/c$, we can apply
\eqref{pack:e15} to the entire group. Summing and including the
case of a large $D_i$, we find
\[
 \frac{M_b}{2\cdot8^q}
 \le \sum_i u_i^q
 \le \zeta\max\{L_0^q,A'\}M_b+C'_b .
\]
Since $A'$ was fixed before the sparse covering, choose
$\zeta\max\{L_0^q,A'\}<1/(4\cdot8^q)$ and only then fix the
covering parameters. Absorption bounds $M_b$ uniformly. Descending
through the finitely many levels $b=k\epsilon_1$ from the first
one above $1$ to zero gives the bound for $M_0$. A bounded cover
of $B_{2/3}(o)$ by $r_0$-balls handles all $t_i\le r_0$.
Separation bounds the number of larger balls, proving
\eqref{pack:U} in the smooth case.

\par\smallskip\noindent\textit{Passage to the limit.}\enspace
Take smooth constants $\kappa_0,C$ with volume lower bound $v/2$
and gap $\eta/2$, and set $\kappa=\kappa_0/2$.
For a finite family in the limit choose the centers simultaneously
on the approximating manifolds and use radii $t_i/2$.
The new balls are eventually disjoint and the centers remain in
$B_{2/3}(o)$ about the approximating base point. The rank gap
is eventually at least $\eta/2$ throughout
$[\kappa_0 t_i/2,1]=[\kappa t_i,1]$. Otherwise a subsequence
of failing radii for one index would converge to a positive
radius, contradicting the continuity in Section~\ref{pack:s2}.
The smooth bound therefore gives $\sum_i t_i^q\le2^q C$.
Taking the supremum over finite subfamilies completes the proof
for $1\le q\le p$.

\subsection{Rank zero and the lower endpoint of the scale interval}\label{pack:s11}

\par\smallskip\noindent\textit{Rank zero.}\enspace
For $q=0$ the local assertion \eqref{pack:e9} holds with $A=1$
for sufficiently small $\varepsilon$. Otherwise take two targets
$x,y$ in a sequence of counterexamples with $\varepsilon\downarrow0$.
Put $d=d(x,y)$ and $s=8d\le16r$. Disjointness gives
$D(x),D(y)\le d$, so \eqref{pack:e8} gives $A_x(s),A_y(s)\le
2\varepsilon$. In units of $s$ the harmonic function $b_y-b_x$
has energy tending to zero on $B_1(x)$ by \eqref{pack:e2},
while the root mean square of its gradient on $B_{1/4}(x)$
tends to $1/8$ by \eqref{pack:e3}. Since
$\varepsilon D(x)/s\to0$, this contradicts the exclusion of a
single splitting direction in Section~\ref{pack:s2}.
In the sparse covering argument of Section~\ref{pack:s10},
a nonempty limiting set $F$ would force $m\le-1$.
Thus for the chosen parameters the set to be covered is empty.
The same induction and limit argument prove \eqref{pack:U}
with the sum interpreted as cardinality.

\par\smallskip\noindent\textit{A density gap alone.}\enspace
For $q<p=n-2$ take the product of $\RR^p$ and a flat two-dimensional
cone of angle strictly less than $2\pi$. Every point of the axis
has density equal to the cone angle divided by $2\pi$. A maximal
$3t$-separated subset of the axial disk of radius $1/4$ has
cardinality comparable to $t^{-p}$ as $t\downarrow0$.
The $t$-balls are disjoint, so a density gap alone cannot yield
an $O(t^{-q})$ count. Each center splits $\RR^{q+1}$ at every scale.

\par\smallskip\noindent\textit{The choice $\kappa=1$.}\enspace
For every $0\le q\le n-2$ the assertion for varying radii can fail
with this choice. Let $m=n-q\ge2$ and choose $0<a<1$ so that
$3^m a^{m-1}\omega_m\omega_q<\omega_n$, with $\omega_0=1$.
Consider
\[
 X=\RR^q\times C(S^{m-1}(a)),\qquad o=(0,o_C).
\]
There is $\eta_a>0$ such that $\rankgap(x,1)\ge\eta_a$ whenever
the distance $u$ of $x$ from the axis lies in $[0,2]$. By symmetry
and continuity on this compact interval, it suffices to exclude
zero distance to the comparison family for each such $x$.

At $u=0$, an approximation with error tending to zero would give
$q+1$ antipodal pairs in the unit ball, by taking limits of the
positive and negative unit coordinate vectors of the comparison
spaces. In each pair both points are at distance one from the vertex and their distance
is two. Since the transverse link has diameter $\pi a<\pi$, the
cone cosine law forces both transverse radii to vanish.
The positive vectors would then form $q+1$ orthonormal vectors in
$\RR^q$, as distinct ones are at distance $\sqrt2$.

At $u>0$, zero distance to the comparison family would imply that
each concentric closed ball of radius $0<\rho<1$, rescaled by
$\rho^{-1}$, is pointed isometric to the original unit ball.
Indeed, the comparison cones are homogeneous about their vertices,
and restricting the approximations to radius $\rho$ and clipping
the endpoints gives normalized errors tending to zero for fixed
$\rho$. The center is smooth, so letting $\rho\downarrow0$ identifies
the original ball with a Euclidean unit ball. Yet it lies in the
product of an axial unit disk and the transverse ball of radius
three about $o_C$. Its volume is at most
$3^m a^{m-1}\omega_m\omega_q<\omega_n$, a contradiction.

For $j\ge1$ put $t_j=4^{-j}/20$. Fix a transverse ray. At transverse
radius $2t_j$ on this ray take as axial coordinates a maximal
$3t_j$-separated subset of the disk of radius $1/4$ in $\RR^q$,
using one point when $q=0$. All centers lie in $B_{2/3}(o)$.
The open $t_j$-balls within each layer are disjoint, and distinct
layers are disjoint since $2(t_i-t_j)>t_i+t_j$ for $i<j$.
Each layer contributes at least a fixed positive constant to the
sum of the $q$th powers of the radii. At every scale
$s\in[t_j,1]$ the rescaled distance to the axis is $2t_j/s\le2$,
so the gap is at least $\eta_a$. Arbitrarily many layers therefore
contradict \eqref{pack:U} with $\kappa=1$.

These examples are noncollapsed Ricci limits. In the transverse
factor use smooth rotational metrics with warping function
$f_\delta(0)=0$ and derivative decreasing smoothly from $1$
on $[0,\delta]$ to $a$ on $[2\delta,\infty)$. The resulting
complete metrics have nonnegative sectional curvature and
\[
 ar\le f_\delta(r)\le ar+2\delta .
\]
In radial coordinates distances dominate the cone distances.
Conversely, lifting a minimizing cone segment costs at most
$2\pi\delta$ extra, since its angular projection can be chosen
along a spherical arc of length at most $\pi$ in the unit sphere.
This gives pointed convergence, also after taking the Euclidean
product. The lower bound $f_\delta(r)\ge ar$ gives uniform
noncollapse at the base point. For each fixed finite collection of
layers the strict separations persist, and the rank gap remains at
least $\eta_a/2$ on all the prescribed compact scale intervals for
small $\delta$. Thus the obstruction already occurs for smooth
manifolds.

\section*{Use of artificial intelligence}
The authors formulated the problem and set the direction of the research.
GPT generated the remaining mathematical content, including proofs
and arguments.

% ----- References -----
% Use the amsart numbering of the original amsplain bibliography.
\makeatletter
\let\@biblabel\@defaultbiblabelstyle
\makeatother
\providecommand{\bysame}{\leavevmode\hbox to3em{\hrulefill}\thinspace}
\providecommand{\MR}{\relax\ifhmode\unskip\space\fi MR }
\providecommand{\MRhref}[2]{%
  \href{http://www.ams.org/mathscinet-getitem?mr=#1}{#2}
}
\providecommand{\href}[2]{#2}


\begin{thebibliography}{99}
\setlength{\itemsep}{.15\baselineskip}

\bibitem{Aubin70}
Thierry Aubin, \emph{M{\'e}triques riemanniennes et courbure}, J. Differential
  Geom. \textbf{4} (1970), 383--424.

\bibitem{BNS}
Elia Bru\`e, Aaron Naber, and Daniele Semola,
  \emph{Boundary regularity and stability for spaces with {Ricci} bounded below},
  Invent. Math. \textbf{228} (2022), no.~2, 777--891.

\bibitem{BPS26}
Elia Bru\`e, Alessandro Pigati, and Daniele Semola, \emph{Topological
  regularity and stability of noncollapsed spaces with {Ricci} curvature
  bounded below}, Duke Math. J. \textbf{175} (2026), no.~15, 2789--2912.

\bibitem{CC96}
Jeff Cheeger and Tobias~H. Colding, \emph{Lower bounds on {Ricci} curvature and
  the almost rigidity of warped products}, Ann. of Math. (2) \textbf{144}
  (1996), no.~1, 189--237.

\bibitem{CC97}
\bysame, \emph{On the structure of spaces with {Ricci} curvature bounded below.
  {I}}, J. Differential Geom. \textbf{46} (1997), no.~3, 406--480.

\bibitem{CJN21}
Jeff Cheeger, Wenshuai Jiang, and Aaron Naber, \emph{Rectifiability of singular
  sets of noncollapsed limit spaces with {Ricci} curvature bounded below}, Ann.
  of Math. (2) \textbf{193} (2021), no.~2, 407--538.

\bibitem{ChN13}
Jeff Cheeger and Aaron Naber, \emph{Lower bounds on {Ricci} curvature and
  quantitative behavior of singular sets}, Invent. Math. \textbf{191}
  (2013), no.~2, 321--339.

\bibitem{Colding97}
Tobias~H. Colding, \emph{{Ricci} curvature and volume convergence}, Ann. of
  Math. (2) \textbf{145} (1997), no.~3, 477--501.

\bibitem{CN12}
Tobias~Holck Colding and Aaron Naber, \emph{Sharp {H\"older} continuity of
  tangent cones for spaces with a lower {Ricci} curvature bound and
  applications}, Ann. of Math. (2) \textbf{176} (2012), no.~2, 1173--1229.

\bibitem{CN13}
\bysame, \emph{Characterization of tangent cones of noncollapsed limits with
  lower {Ricci} bounds and applications}, Geom. Funct. Anal. \textbf{23}
  (2013), no.~1, 134--148.

\bibitem{DPG16}
Guido De~Philippis and Nicola Gigli, \emph{From volume cone to metric cone in
  the nonsmooth setting}, Geom. Funct. Anal. \textbf{26} (2016), no.~6,
  1526--1587.

\bibitem{DPG18}
\bysame, \emph{Non-collapsed spaces with
  {Ricci} curvature bounded from below}, J. \'Ec. polytech. Math.
  \textbf{5} (2018), 613--650.

\bibitem{Ehrlich76}
Paul~E. Ehrlich, \emph{Metric deformations of curvature. {I}. {Local} convex
  deformations}, Geom. Dedicata \textbf{5} (1976), no.~1, 1--23.

\bibitem{Hamilton82}
Richard~S. Hamilton, \emph{Three-manifolds with positive {Ricci} curvature},
  J. Differential Geom. \textbf{17} (1982), no.~2, 255--306.

\bibitem{Hamilton86}
\bysame, \emph{Four-manifolds with positive curvature operator}, J.
  Differential Geom. \textbf{24} (1986), no.~2, 153--179.

\bibitem{HHL}
Xin Hu, Zhelei Huang, and Yutong Liu, \emph{Counterexamples to {Naber}'s
  conjecture on dimension estimates for sets of mixed tangent cones},
  \href{https://arxiv.org/abs/2612.10589}{arXiv:2612.10589}, 2026.

\bibitem{HO26}
Yiqi Huang and Tristan Ozuch, \emph{Regularity of {Einstein} 5-manifolds
  via 4-dimensional gap theorems},
  \href{https://arxiv.org/abs/2512.21317v2}{arXiv:2512.21317v2}, 2026.

\bibitem{KM21}
Vitali Kapovitch and Andrea Mondino, \emph{On the topology and the
  boundary of $N$-dimensional $\mathrm{RCD}(K,N)$ spaces},
  Geom. Topol. \textbf{25} (2021), no.~1, 445--495,
  \href{https://arxiv.org/abs/1907.02614v3}{arXiv:1907.02614v3}.

\bibitem{Kirchheim94}
Bernd Kirchheim, \emph{Rectifiable metric spaces: local structure and
  regularity of the {Hausdorff} measure}, Proc. Amer. Math. Soc. \textbf{121}
  (1994), no.~1, 113--123.

\bibitem{MRS26}
Davi Maximo, Philipp Reiser, and Daniele Semola, \emph{{Ricci} curvature and
  minimal hypersurfaces with large {Betti} numbers}, Calc. Var. Partial
  Differential Equations \textbf{65} (2026), Paper No. 120.

\bibitem{Naber20}
Aaron Naber, \emph{Conjectures and open questions on the structure and
  regularity of spaces with lower {Ricci} curvature bounds}, SIGMA \textbf{16}
  (2020), Paper No. 104, 8 pp.

\end{thebibliography}
\end{document}